\documentclass[a4paper,11pt]{article}
\usepackage[a4paper,margin=2.7cm]{geometry}
\usepackage{amsmath, amssymb, amsfonts}
\usepackage{amsthm}
\usepackage{physics}
\usepackage{color}
\usepackage{booktabs}
\usepackage{tikz}
\usetikzlibrary{spy}
\usepackage{graphicx,pgfplots}
\usepgfplotslibrary{groupplots}
\usetikzlibrary{fit,backgrounds}
\usepackage{algorithm,algpseudocode}
\newcommand{\mtsbox}[3]{%
  \tikz[baseline=(eq.base)]{
    \node[
      fill=#1,
      draw=#2,
      rounded corners=4pt,
      inner xsep=8pt,
      inner ysep=6pt,
      line width=0.7pt
    ] (eq) {$\displaystyle #3$};
  }%
}

\usetikzlibrary{decorations.markings,arrows.meta}

\pgfplotsset{
	phase arrow/.style={
		postaction={
			decorate,
			decoration={
				markings,
				mark=at position #1 with {
					\arrow{Triangle[length=2.2mm,width=1.6mm]}
				}
			}
		}
	}
}

\usepackage{subcaption}
\usepackage{float}   
\usepackage{caption} 

\numberwithin{equation}{section}

\usepackage[most]{tcolorbox}       
\usepackage[hidelinks]{hyperref}
\usepackage[capitalise,nameinlink]{cleveref}

\newtheorem{theorem}{Theorem}[section]
\newtheorem{proposition}[theorem]{Proposition}
\newtheorem{lemma}[theorem]{Lemma}
\newtheorem{corollary}[theorem]{Corollary}

\theoremstyle{definition}
\newtheorem{definition}[theorem]{Definition}
\newtheorem{assumption}[theorem]{Assumption}

\theoremstyle{remark}
\newtheorem{remark}[theorem]{Remark}

\newtheoremstyle{examplestyle}
{}{}{\normalfont}{}{\normalfont}{.}{.5em}
{\bfseries #1~#2\thmnote{\normalfont\ (#3)}}

\theoremstyle{examplestyle}
\newtheorem{example}[theorem]{Example}

\crefname{assumption}{assumption}{assumptions}
\Crefname{assumption}{Assumption}{Assumptions}

\tcolorboxenvironment{example}{
    enhanced, breakable,
    colback=gray!4, colframe=gray!45,
    boxrule=0.4pt, arc=2pt,
    left=6pt, right=6pt, top=4pt, bottom=4pt,
    before skip=10pt, after skip=10pt
}

\newenvironment{rayleighexample}[1]
{\begin{example}[Rayleigh oscillator: #1]}
	{\end{example}}

\usetikzlibrary{
	arrows.meta,
	positioning,
	shapes.geometric,
	calc,
	fit
}

\newcommand{\bs}{\boldsymbol}
\newcommand{\ba}{\boldsymbol{a}}
\newcommand{\bj}{\boldsymbol{j}}

\newcommand{\bc}{\boldsymbol{c}}
\newcommand{\bv}{\boldsymbol{v}}
\newcommand{\by}{\boldsymbol{y}}
\newcommand{\bx}{\boldsymbol{x}}
\newcommand{\bz}{\boldsymbol{z}}
\newcommand{\bu}{\boldsymbol{u}}
\newcommand{\bK}{\boldsymbol{K}}
\newcommand{\bw}{\boldsymbol{w}}
\newcommand{\bwo}{\boldsymbol{w}_0}
\newcommand{\bwi}{\boldsymbol{w}_1}
\newcommand{\bdi}{\boldsymbol{\delta}_1}
\newcommand{\f}{\boldsymbol{f}}
\newcommand{\bg}{\boldsymbol{g}}
\newcommand{\be}{\boldsymbol{e}}

\newcommand{\bphi}{\boldsymbol{\phi}}
\newcommand{\bth}{\boldsymbol{\theta}}

\newcommand{\bPhi}{\boldsymbol{\Phi}}
\newcommand{\bpsi}{\boldsymbol{\psi}}
\newcommand{\bPsi}{\boldsymbol{\Psi}}
\newcommand{\br}{\boldsymbol{r}}
\newcommand{\bR}{\boldsymbol{R}}
\newcommand{\bl}{\boldsymbol{l}}
\newcommand{\bL}{\boldsymbol{L}}
\newcommand{\bLm}{\boldsymbol{\Lambda}}
\newcommand{\bM}{\boldsymbol{M}}
\newcommand{\M}{\mathcal{M}}

\newcommand{\bXi}{\boldsymbol{\Xi}}

\newcommand{\bh}{\boldsymbol{h}}
\newcommand{\bp}{\boldsymbol{p}}
\newcommand{\bI}{\boldsymbol{I}}
\newcommand{\bA}{\boldsymbol{A}}
\newcommand{\bB}{\boldsymbol{B}}
\newcommand{\bC}{\boldsymbol{C}}
\newcommand{\bD}{\boldsymbol{D}}

\newcommand{\bF}{\boldsymbol{F}}
\newcommand{\bP}{\boldsymbol{P}}
\newcommand{\bO}{\boldsymbol{0}}
\newcommand{\bG}{\boldsymbol{G}}

\newcommand{\bSg}{\boldsymbol{Z}}

\newcommand{\cc}{\widehat{\boldsymbol{c}}}

\newcommand{\cPhi}{\widehat{\boldsymbol{\Phi}}}
\newcommand{\cPsi}{\widehat{\boldsymbol{\Psi}}}
\newcommand{\cR}{\widehat{\boldsymbol{R}}}
\newcommand{\cL}{\widehat{\boldsymbol{L}}}
\newcommand{\cLm}{\widehat{\boldsymbol{\Lambda}}}
\newcommand{\cM}{\widehat{\boldsymbol{M}}}
\newcommand{\cMm}{\widehat{\boldsymbol{M}}_-}
\newcommand{\cMp}{\widehat{\boldsymbol{M}}_+}

\newcommand{\cD}{\widehat{\boldsymbol{D}}}

\newcommand{\cF}{\widehat{\boldsymbol{F}}}

\newcommand{\cS}{\widehat{\boldsymbol{S}}}

\newcommand{\eps}{\varepsilon}
\newcommand{\as}{\alpha}
\newcommand{\LL}{\mathcal{L}}
\newcommand{\Ts}{\mathcal{T}^{(s)}}
\newcommand{\ordone}{\mathcal{O}\qty(1)}
\newcommand{\ordeps}{\mathcal{O}\qty(\eps)}
\newcommand{\ordepsq}{\mathcal{O}\qty(\eps^2)}
\newcommand{\ordoneeps}{\mathcal{O}\qty(\tfrac{ 1}{ \eps})}
\newcommand{\Rn}{\mathbb{R}}
\newcommand{\Cn}{\mathbb{C}}
\newcommand{\Nn}{\mathbb{N}}
\newcommand{\Zn}{\mathbb{Z}}
\newcommand{\Rs}{\mathcal{R}}
\newcommand{\Ps}{\mathcal{P}}
\newcommand{\Ds}{\mathcal{D}}

\newcommand{\Ns}{\mathcal{N}}
\newcommand{\Proj}{\mathbb{P}_\Rs}

\newcommand{\Pm}{\widehat{\bP}} 
\newcommand{\dt}{\partial_{t}}
\newcommand{\dx}{\partial_{x}}
\newcommand{\dto}{\partial_{t_0}}
\newcommand{\dti}{\partial_{t_1}}

\newcommand{\lm}{\lambda}

\newcommand{\om}{\omega}
\newcommand{\wom}{\widetilde\omega}

\newcommand{\ub}{\underbrace}
  
\newcommand{\bmat}[1]{\begin{bmatrix} #1 \end{bmatrix}}
\newcommand{\eqn}[1]{\begin{align} #1 \end{align}}
\newcommand{\eqns}[2]{\begin{subequations}\label{#2} \begin{align} #1 \end{align} \end{subequations}}
\newcommand{\seqn}[1]{\begin{align}\begin{split} #1 \end{split}\end{align}}

\newcommand{\Dx}{\Delta x}
\newcommand{\Dt}{\Delta t}
\newcommand{\Dn}{\Delta}

\newcommand{\Dno}{\Delta_{0}}
\newcommand{\Dni}{\Delta_{1}}
\newcommand{\En}{\mathcal{E}}
\newcommand{\Eno}{\mathcal{E}_{0}}
\newcommand{\Eni}{\mathcal{E}_{1}}

\newcommand{\I}{\mathcal{ I}}
\newcommand{\ode}{$\text{O$\Delta$E}$}
\newcommand{\pde}{$\text{P$\Delta$E}$}

\title{A Computable Multiple Time Scales Framework for Large Systems of Differential and Difference Equations}
\author{Ege Koroglu, Shobhit Jain}
\date{December 2026}
\begin{document}
\maketitle
\begin{abstract}
We develop an algorithmic multiple time scales (MTS) framework for large finite-dimensional oscillatory systems of weakly nonlinear differential and difference equations. The framework extends MTS to large-scale systems where closed-form eigenpairs are unavailable and deriving resonant modal interactions by hand becomes impractical. We identify exact and near-resonant interactions from the linear spectrum and the polynomial nonlinearities. We construct the set of retained modes (\textit{master set}) from the initially excited modes and those that can be excited through resonant interactions. We express the leading-order approximation in terms of fast modal oscillations and slowly varying amplitudes. We obtain fast modal solutions from the linear $\ordone$ problem and derive slow modal amplitude equations from the $\ordeps$ problem using a general formulation of the secularity conditions. The construction requires the full spectrum but only the eigenvectors associated with the retained modes, which can reduce the computational cost. We develop the continuous and discrete formulations in parallel and illustrate the framework with Rayleigh oscillators, a discretized Klein-Gordon equation, and a power network on a nontrivial lattice.
\end{abstract}

\paragraph{Lead Paragraph}
Oscillatory systems are abundant in science and engineering, arising in problems such as mechanical vibrations and wave propagation. The method of multiple time scales (MTS) is one of the main analytical tools for such systems. It approximates solutions as fast oscillations with slowly varying modal amplitudes, and the equations for these modal amplitudes reveal modal interactions, energy exchange between modes and frequency drift over long times. So far, the method has been carried out by hand, which restricts it to problems whose natural frequencies and mode shapes are known in closed form, typically on simple domains with simple boundary conditions. In this study, we make the method computable for large systems whose modes are available only numerically, such as models discretized in space, or in space and time, keeping only the modes that are initially excited or become excited through modal interactions. We apply the framework to a Rayleigh oscillator in continuous and discrete time, a discretized Klein-Gordon equation with Rayleigh nonlinearity, and a power network, where the amplitude equations agree with direct simulations.

\section{Introduction}\label{sec:intro}
Large weakly nonlinear oscillatory systems arise in many areas of science and engineering, including spatially discretized or Galerkin-truncated partial differential equations (PDEs) that describe structural and mechanical vibrations, power and coupled oscillator networks, lattice systems and wave-type equations. Spatial discretization or modal truncation leads to large systems of ordinary differential equations (ODEs). Additional time discretization, or a model posed on a temporal lattice, leads to partial difference equations (\pde s) or, equivalently, large systems of ordinary difference equations (\ode s).

Weakly nonlinear oscillatory problems are commonly analyzed with the MTS method \cite{nayfehPerturbationMethods2000,kevorkianMultipleScaleSingular1996,holmesIntroductionPerturbationMethods2013}, which approximates solutions by fast oscillations whose amplitudes evolve slowly and is closely related to the method of averaging \cite{kryloffIntroductionNonLinearMechanics1943,sandersAveragingMethodsNonlinear2007}. Classical MTS analysis is effective for low-dimensional ODEs and \ode s, and for PDEs and \pde s when closed-form eigenpairs are available. In the literature, it is often demonstrated on small examples worked out analytically, term by term.

For large ODE/\ode~systems or PDEs/\pde s on domains where closed-form eigenpairs are not available, this analysis becomes impractical. Explicit modal calculations are feasible for PDEs on simple domains with simple boundary conditions, whereas general discretized systems involve many modes, and the number of candidate nonlinear interactions grows combinatorially with the dimension and the polynomial degree. A full modal transformation also requires all eigenvectors, even when only a subset of modes contributes to the leading-order dynamics. The aim of this paper is a formalization of MTS that applies directly to large systems of ODEs and of \ode s or \pde s.

While MTS for ODEs and PDEs is classical \cite{nayfehPerturbationMethods2000,kevorkianMultipleScaleSingular1996,verhulstMethodsApplicationsSingular2005,holmesIntroductionPerturbationMethods2013}, its development for difference equations dates back to Torng (1960) \cite{torngSecondorderNonlinearDifference1960} and Huston (1970) \cite{hustonKrylovBogoljubovMethod1970}. Hoppensteadt and Miranker (1977) \cite{hoppensteadtMultitimeMethodsSystems1977} were the first to introduce fast and slow iteration scales explicitly, taking the fast iteration variable $n$ and a continuous slow variable $s=\eps n$. With the expansion
\eqn{x_n=x(n,s)=x_0(n,s)+\eps x_1(n,s)+\ordepsq,\nonumber}
the shifted quantity $x_{n+1}=x(n+1,s+\eps)$ is expanded with respect to the slow variable,
\eqn{x(n+1,s+\eps)=x(n+1,s)+\eps\partial_s x(n+1,s)+\ordepsq.\nonumber}
Through the term $\eps\partial_s x(n+1,s)$, the slow evolution is then governed by secularity conditions in the form of differential equations in $s$, although the original problem is discrete. This separation of scales remains widely used. Recently, Hyatt et al.\ (2025) \cite{hyattMultipleScalesAnalysis2025} used a related approach for a time-semidiscretized Korteweg-de Vries equation and obtained continuous modulation equations for solitons.

Subramanian and Krishnan (1979) \cite{subramanianNonlinearDiscreteTime1979} used fast and slow iteration scales corresponding to $n$ and $\eps n$ at leading order. They approximated the iteration shift at first order as
\eqn{x(n+1)\simeq x(n+1,\eps n)+\eps\qty[x(n,\eps n+1)-x(n,\eps n)],\nonumber}
yielding discrete secularity conditions for the slowly varying amplitudes. Van Horssen and ter Brake (2009) \cite{vanhorssenMultipleScalesPerturbation2009} derived the partial operators directly from the shift and difference operators. Defining $\Dno x(n,\eps n)=x(n+1,\eps n)-x(n,\eps n)$ and $\Dni x(n,\eps n)=x(n,\eps n+\eps)-x(n,\eps n)$, they obtained
\eqn{\Dn=\Dno+\Dni+\Dno\Dni,\nonumber}
so that the mixed term $\Dno\Dni$ contributes to the expansion and to the secularity conditions. They also proved the asymptotic validity of the method for finite-dimensional weakly nonlinear systems over long iteration scales. Binatari et al. (2024) \cite{binatariMultipleTimescalesPerturbation2024} also applied the MTS method to differential-delay equations using differential and difference operators. Recently, Koroglu and van Horssen (2026) \cite{korogluMultipleScalesPerturbation2026} applied this fully discrete framework to \pde s. They derived slow difference equations for the modal amplitudes by discrete modal projection, compared the resulting approximations with their continuous PDE counterparts and proved their asymptotic validity.

A parallel and independent line of research originates with Leon and Manna (1999) \cite{leonMultiscaleAnalysisDiscrete1999}, who considered semidiscrete nonlinear lattice equations with discrete space and continuous time. Their construction introduces coarse spatial lattices together with the usual continuous slow time variables. Carrier-wave expansions in $\exp(\mathrm{i}\ell(kn-\om t))$, $\ell\in\Zn$, with slowly varying envelopes yield reduced modulation equations from compatibility conditions (the secularity conditions) at successive orders. Levi and Hern\'andez Heredero (2005) \cite{leviMultiscaleAnalysisDiscrete2005} applied a related multiple-lattice construction to semidiscrete lattice equations, and Levi (2005) \cite{leviMultiplescaleAnalysisDiscrete2005} extended it to completely discrete equations on two-dimensional lattices, with the lattice potential KdV equation as application. Localized vibrations in anharmonic chains are treated in \cite{kosevichSelflocalizationVibrationsOnedimensional1975,kosevichCrystalLatticePhonons2005}.

Related ideas appear in modulated Fourier expansions, developed by Cohen, Hairer and Lubich (2003) \cite{cohenModulatedFourierExpansions2003} for highly oscillatory differential equations and reviewed by Hairer and Lubich (2012) \cite{hairerModulatedFourierExpansions2012a} for continuous and discrete oscillatory systems. A numerical solution is represented as
\eqn{x^n\simeq\sum_k z^k(t_n)e^{\mathrm{i}(k\cdot\om)t_n},\nonumber}
with slowly varying modulation functions $z^k$. After substitution into the recurrence relation, terms with the same fast dependence are matched (the identification of secular terms). Nonresonant components are determined algebraically order by order, while resonant components satisfy evolution equations analogous to the secularity conditions and slow amplitude equations of MTS.

A computational approach similar in spirit to the present framework appears in nonlinear model reduction using spectral submanifolds (SSMs). Jain and Haller (2022) \cite{jainHowComputeInvariant2022} computed invariant manifolds and their reduced dynamics for large finite element models using only the eigenvectors associated with selected master modes. Related developments address internal resonances \cite{liNonlinearAnalysisForced2022} and parameter-dependent manifolds \cite{jainComputingParameterdependentInvariant2026}. Here, initial excitation and resonant interactions determine the master set, and only its eigenvectors are required to construct the slow amplitude equations.

Even when the natural frequencies are known in closed form, identifying the modes that enter the secularity conditions can require a separate analysis of the resonance relations, as for weakly nonlinear beams \cite{boertjensAsymptoticTheoryWeakly2000}, pipes conveying pulsating fluid \cite{korogluInternalResonancesPipes2025a} and a discrete Klein-Gordon equation \cite[Appx.~A-B]{korogluMultipleScalesPerturbation2026}. These studies concentrate on pure resonant interactions, which already require an extensive analysis. Explicit conditions on near-resonant interactions remain even more cumbersome.

The present paper addresses these difficulties through an algorithmic MTS framework for differential and difference equations. Candidate resonant interactions are identified from the linear eigenvalues, and the slow amplitude equations require eigenvectors only for the modes retained in the master set. This allows problems with numerically obtained eigenpairs to be treated and can reduce the computational cost. The resulting slow systems also provide a starting point for analyzing fixed points, stability and bifurcations of the slow modal systems. For the discrete branch of this paper, the aim is to develop the MTS framework for discrete problems, rather than to study discretization methods. In the examples, simple discretizations are used to obtain these problems.

\Cref{sec:setting} states the setting and the assumptions. \Cref{sec:algorithm} outlines the MTS procedure. \Cref{sec:ode,sec:de} derive the amplitude equations for differential and difference equations, respectively. \Cref{sec:master_set} constructs the master set, gives the computational procedure, and compares its cost with that of the full spectral form. \Cref{sec:applications} presents the applications, and \cref{sec:conclusion} concludes. \Cref{app:eigenpairs,app:slow_term,app:proofs} contain the eigenpairs of second-order systems, the slow-term matrices and the proofs, and \cref{app:examples} the time discretization, the classical derivations for the Rayleigh oscillator and their comparison with the algorithm.

\section{Setting and assumptions}\label{sec:setting}\label{sec:problem_formulation}

We consider weakly nonlinear oscillatory systems in continuous and in discrete time. This section states the class of systems and the standing assumptions, introduces the second-order systems from which most of the applications arise, and defines the fast and slow scales together with the corresponding evolution operators.

\subsection{Notation}
Throughout the paper, scalar quantities are written in nonbold notation, while vectors and matrices are written in bold. $\bI$ and $\bO$ denote identity matrices and zero vectors or matrices of dimensions determined by context. In particular, $\bI$ may denote identity matrices of different sizes, while $\bO$ may denote a zero vector or a zero matrix of compatible dimension. We denote the $j^{\mathrm{th}}$ Cartesian basis vector by $\be_j$, whose dimension is likewise determined by the context in which it appears.

\subsection{First-order systems}\label{sec:first_order_systems}
In continuous time we consider
\eqn{\frac{d\bw}{dt}=\bA\bw+\eps\bg\qty[\bw],\qquad t\in\Rn^{\geq0},\qquad \bw(t)\in\Rn^d,\qquad 0<\eps\ll1,\label{continuous_ord_one_general_eqn}}
and in discrete time
\eqn{\bw(n+1)=\bA\bw(n)+\eps\bg\qty[\bw(n)],\qquad n\in\Nn_0,\qquad \bw(n)\in\Rn^d,\qquad 0<\eps\ll1,\label{discrete_first_order_system}}
with $\bA\in\Rn^{d\times d}$.
\begin{assumption}[Spectral structure of $\bA$]\label{ass_A_spectrum}
	$\bA$ is diagonalizable over $\Cn$, and its eigenvalues $\mu_1,\dots,\mu_d$ are known, with
	\begin{itemize}
		\item \emph{continuous time} \eqref{continuous_ord_one_general_eqn}: $\mu_j\in\mathrm{i}\Rn$, $j=1,\dots,d$,
		\item \emph{discrete time} \eqref{discrete_first_order_system}: $\abs{\mu_j}=1$, $j=1,\dots,d$.
	\end{itemize}
\end{assumption}
\Cref{ass_A_spectrum} describes bounded oscillatory linear dynamics, as in conservative mechanical systems, discretized wave equations and oscillator networks, and in their time discretizations by symmetric schemes. All eigenvalues of $\bA$ are needed, whereas eigenvectors are needed only for some of the modes (\cref{sec:ode,sec:master_set}). The eigenvalues can be computed with a standard eigensolver, e.g.\ the QR algorithm. The eigenvectors of the required modes then follow by inverse iteration with the computed eigenvalues as shifts. The choice of eigensolver is outside the scope of this paper.

\begin{remark}[Defective linear part]\label{rem:defective}
	If $\bA$ is not semisimple, a Jordan block with eigenvalue on $\mathrm{i}\Rn$, respectively on the unit circle, makes $e^{\bA t_0}$, respectively $\bA^{n_0}$, grow polynomially, and the leading-order solution is already unbounded. Such a direction must be removed beforehand, for instance by restricting to the complement of the generalized null space when this complement is invariant under the full dynamics, as for the network in \cref{sec:app_network}.
\end{remark}

\subsection{Nonlinearity}\label{sec:nonlinearity}
\begin{assumption}[Multilinear nonlinearity]\label{ass:multilinear}
	The nonlinearity admits the finite expansion
	\eqn{\bg\qty[\bw]=\sum_{s=1}^{r}\bg_s(\ub{\bw,\dots,\bw}_{s\ \text{times}}),\label{definitin_bg_bwo}}
	where $r$ is the maximum polynomial degree and each $\bg_s:(\Cn^d)^s\to\Cn^d$ is $s$-linear and symmetric in its arguments.
\end{assumption}
Representations of $\bg_s$ are available directly from some finite element packages \cite[\S2]{jainComputingParameterdependentInvariant2026}.
\begin{remark}[Hadamard-type nonlinearities]\label{rem:hadamard}
	Nonlinearities with Hadamard (entrywise) products are special cases of \eqref{definitin_bg_bwo}. Examples are those of \cref{rayleigh_example_1} and, for a network with incidence matrix $\bC$, the term $\bC^\top(\bC\bu)^{\circ3}$ (\cref{sec:app_network}).
\end{remark}
\begin{example}[Multilinear representation of nonlinear terms]\label{multilinear_example}
A general vector-valued trilinear map has components
\eqn{[\bg_3(\bx,\by,\bz)]_i=\sum_{j,k,\ell=1}^{d}b_{ijk\ell}x_jy_kz_\ell,\quad i=1,\dots,d.
}
For example, for the Rayleigh oscillator
$\ddot u+\pi^2u=\eps(\dot u-\dot u^3/3)$,
the state $\bw=(u,\dot u)^\top$ gives
$\bg[\bw]=\bg_1(\bw)+\bg_3(\bw,\bw,\bw)$, where
\eqn{
    \bg_1(\bx)=\bC\bx,\qquad
    \bg_3(\bx,\by,\bz)
    =-\frac13\bmat{0\\x_2y_2z_2}
    =-\frac13(\bC\bx)\circ(\bC\by)\circ(\bC\bz). \label{rayleigh_nonlinearity_multilinear_example}
}
Here $\bC=\operatorname{diag}(0,1)$,
$\bx,\by,\bz\in\Rn^2$, and $\circ$ denotes the
Hadamard (entrywise) product.
\end{example}
\begin{remark}[Stencil nonlinearities in discrete time]\label{rem:stencil}
	In the one-step formulation \eqref{discrete_first_order_system}, $\bg$ may depend on the current and next states. For a stencil index set $J\subseteq\{0,1\}$ we write
	\eqn{\bg\qty[\bw(n)]:=\bg\qty(\qty(\bw(n+j))_{j\in J}).\label{index_notation_j}}
	If $1\in J$, the nonlinear term depends on $\bw(n+1)$ and \eqref{discrete_first_order_system} is implicit. We assume that the equation uniquely determines $\bw(n+1)$ from $\bw(n)$.
\end{remark}

\subsection{Second-order systems}\label{sec:second_order_setting}
\paragraph{Continuous time.} The principal class of applications is
\eqn{\bG\ddot\bu+\bK\bu=\eps\f(\bu,\dot\bu),\qquad \bu(t)\in\Rn^N,\qquad \bG,\bK\in\Rn^{N\times N},\qquad 0<\eps\ll1,\label{discrete_second_order_problem_1}}
where dots denote differentiation with respect to time $t$, $\bG$ is the Gram/mass matrix, $\bK$ is the stiffness matrix, and $\f$ is a polynomial-type nonlinear mapping.
\begin{assumption}[Spectral structure of $\bG$ and $\bK$]\label{ass_KG_spectrum}
	$\bG$ is invertible, and the generalized eigenvalue problem \cref{eq:generalized_evp} is diagonalizable with real positive eigenvalues $\lm_j$.
\end{assumption}
\Cref{ass_KG_spectrum} makes the linear part of \eqref{discrete_second_order_problem_1} oscillatory: the generalized eigenvalue problems
\eqn{\bK\bphi_j=\lm_j\bG\bphi_j,\qquad \bpsi_j^\top\bK=\lm_j\bpsi_j^\top\bG,\qquad j=1,\dots,N,\label{eq:generalized_evp}}
have real positive eigenvalues $\lm_j$, and every mode oscillates with a real frequency. Defining
\eqn{\bLm:=\operatorname{diag}(\lm_1,\dots,\lm_N),\qquad \bPhi:=\bmat{\bphi_1&\dots&\bphi_N},\qquad \bPsi:=\bmat{\bpsi_1&\dots&\bpsi_N},}
and imposing the generalized biorthonormality condition $\bPsi^\top\bG\bPhi=\bI$, we obtain
\eqn{\bK\bPhi=\bG\bPhi\bLm,\qquad \bPsi^\top\bK=\bLm\bPsi^\top\bG.}
When $\bG$ and $\bK$ are symmetric positive definite, \cref{ass_KG_spectrum} holds and one can take $\bPsi=\bPhi$.
The eigenpairs of the corresponding first-order matrices $\bA$ are constructed from $(\bLm,\bPhi,\bPsi)$ in \cref{sec:ode_second_order,sec:de_second_order}.

The state $\bw:=\bmat{\bu&\dot\bu}^\top\in\Rn^{2N}$ brings \eqref{discrete_second_order_problem_1} to the form \eqref{continuous_ord_one_general_eqn} with
\eqn{\bA=\bmat{\bO&\bI\\-\bG^{-1}\bK&\bO},\qquad \bg\qty[\bw]=\bmat{\bO\\\bG^{-1}\f(\bu,\dot\bu)},\qquad d=2N.\label{eq:second_order_first_order_ode}}
\paragraph{Discrete time.} On the uniform grid $t_n:=n\Dt$ with $\bv(n):=\bu(t_n)$, central differences give the second-order difference equation
\eqn{\bG \frac{\Dn^2\bv({n})}{(\Dt)^2}+\bK\En\bv({n})=\eps \f(\bv)(n),\label{general_form_secon_ord_difference_eq}}
where $\En\bv(n)=\bv(n+1)$, $\Dn=\En-\I$, and hence $\Dn^2\bv(n)=\bv(n+2)-2\bv(n+1)+\bv(n)$. Here, $\f(\bv)(n)$ denotes the discretized nonlinearity, which may depend on finitely many iterates (\cref{rem:stencil}). The state
\eqn{\bw(n):=\bmat{\bv(n)\\\bv(n+1)}\in\Rn^{2N}\label{state_vector_form}}
brings \eqref{general_form_secon_ord_difference_eq} to the form \eqref{discrete_first_order_system} with
\eqn{\bA=\bmat{\bO&\bI\\-\bI&2\bI-(\Dt)^2\bG^{-1}\bK},\qquad \bg\qty[\bw(n)]=\bmat{\bO\\(\Dt)^2\bG^{-1}\f(\bv)(n)}.\label{general_form_first_ord_difference_eq}}
The derivation is given in \cref{app:discretisation}. Under \cref{ass_KG_spectrum} and $0<\lm_j<4/(\Dt)^2$, this $\bA$ satisfies \cref{ass_A_spectrum} (\cref{app:eigenpairs_de}).

\subsection{Fast and slow scales}\label{sec:fast_slow_scales}
\paragraph{Continuous time.} With the fast and slow time scales $t_0=t$ and $t_1=\eps t$, the chain rule gives
\eqn{\frac{d}{dt}\mapsto \dto+\eps\dti,}
and we seek $\bw=\bwo(t_0,t_1)+\eps\bwi(t_0,t_1)+\ordepsq$.

\paragraph{Discrete time.} Let $\by:\Nn_0\to\Rn^N$ be a sequence, where $n$ denotes the discrete time or iteration variable. The identity, shift and difference operators are
\eqn{\I\by(n) = \by(n), \qquad \En \by(n)=\by(n+1), \qquad \Dn \by(n) = \by(n+1)-\by(n),\label{discrete_operators_simple}}
so that $\Dn=\En-\I$. We introduce the fast and slow iteration scales $n_0:=n$ and $n_1:=\eps n$, and write $\by(n)\mapsto\by(n_0,n_1)=\by(n,\eps n)$ for functions on the lattice $(n_0,n_1)\in\Nn_0\times\eps\Nn_0$. The partial shift and difference operators are
\seqn{\Eno \by(n_0,n_1)= &\by(n_0+1,n_1),\qquad \Eni \by(n_0,n_1)= \by(n_0,n_1+\eps),\\
	\Dno= &\Eno-\I,\qquad\qquad\qquad\ \ \Dni= \Eni-\I.}
\begin{lemma}[Partial shift and difference operators]\label{lem:operators}
	\begin{enumerate}
		\item[(i)] $\Eno\Eni=\Eni\Eno$ and $\Dno\Dni=\Dni\Dno$.
		\item[(ii)] On sequences of the form $\by(n)=\by(n,\eps n)$, $\En=\Eno\Eni$.
		\item[(iii)] Consequently, $\Dn=\Dno+\Dni+\Dno\Dni$.
		\item[(iv)] If $\by$ is Lipschitz in the slow variable $n_1\in[0,T]$, uniformly in $\eps$ and $n_0$, then $\Dni\by=\ordeps$ for $0\leq n_1\leq T-\eps$.
	\end{enumerate}
\end{lemma}
\begin{proof}
	Items (i)-(iii) are derived in \cite{vanhorssenMultipleScalesPerturbation2009}. See also \cite{korogluMultipleScalesPerturbation2026}. For (iv), $\norm{\by(n_0,n_1+\eps)-\by(n_0,n_1)}$ is bounded by the Lipschitz constant times $\eps$.
\end{proof}
\begin{assumption}[Two-scale ansatz on discrete functions]\label{ass:two_scale}
	The solution of \eqref{discrete_first_order_system} is sought in the form
	\eqn{\bw(n)=\bwo(n_0,n_1)+\eps\bwi(n_0,n_1)+\ordepsq,\qquad n_0=n,\quad n_1=\eps n,}
	where $\bwo,\bwi:\Nn_0\times\eps\Nn_0\to\Rn^d$ are bounded and slowly varying (\cref{lem:operators}(iv)), with $\Dni^2\bwo=\ordepsq$.
\end{assumption}

\begin{rayleighexample}{setting}\label{rayleigh_example_1}
	Throughout the paper we use the oscillator with weak Rayleigh nonlinearity
	\eqn{\ddot u +\pi^2 u = \eps \qty(\dot u - \frac{1}{3} \dot u^3).\label{rayleigh_ode}}
	\emph{Continuous time.} With $\bw=\bmat{u&\dot u}^\top$, \eqref{rayleigh_ode} has the form \eqref{continuous_ord_one_general_eqn} with
	\eqn{\bA=\bmat{0&1\\-\pi^2&0},}
	and $\bg_1$ and $\bg_3$ as in \cref{rayleigh_nonlinearity_multilinear_example}.
	
	\emph{Discrete time.} Although other discretizations are possible, we choose central differences as an illustrative example. Centering them at $t_{n+1}$ gives
	\eqn{\tfrac{\Dn^2 u(n)}{\qty(\Dt)^2} +\pi^2 \En u(n) = \eps \qty(\tfrac{\qty(\Dn^2+2 \Dn)u(n)}{2\Dt} - \frac{1}{3} \qty(\tfrac{\qty(\Dn^2+2 \Dn)u(n)}{2\Dt})^3),\label{rayleigh_odte}}
	where $\Dn^2+2\Dn=\En^2-\I$. With $\bw(n)=\bmat{u(n)&u(n+1)}^\top$, $\bG=1$ and $\bK=\pi^2$ in \eqref{general_form_first_ord_difference_eq},
	\eqn{\bA=\bmat{0 & 1 \\ -1 & 2-\qty(\Dt)^2 \pi^2 }.\label{A_example}}
	The centered velocity depends on $\bw(n)$ and $\bw(n+1)$, so $J=\{0,1\}$ and the scheme is implicit. The nonlinearity is
    \eqn{\bg\qty[\bw]=\bg_1(\bw)+\bg_3(\bw,\bw,\bw),}
    with
	\eqn{\bg_1(\bx)=\as_1\bC^{[1,1]}\bx,\qquad \bg_3(\bx,\by,\bz)=\as_3\qty(\bC^{[3,1]}\bx)\circ\qty(\bC^{[3,2]}\by)\circ\qty(\bC^{[3,3]}\bz),}
	where $\as_s$ is the coefficient of the degree-$s$ contribution, and each $\bC^{[s,q]}$, the discrete counterpart of $\bC$ in \cref{multilinear_example}, defines its $q^{\mathrm{th}}$ linear factor, $\as_1= \qty(\Dt)^2$, $\as_3 = -\tfrac{(\Dt)^2}{3}$ and
	\seqn{\bC^{[1,1]}=  \bC^{[3,1]}=\bC^{[3,2]}=\bC^{[3,3]}=& \tfrac{1}{2\Dt}\bmat{0& 0 \\ 1& 0}\qty(\En^2-\I)\\
		=& \tfrac{1}{2\Dt}\qty(\bmat{0&0\\0&1}\En-\bmat{0&0\\1&0}),}
	where the second form uses only $\bw(n)$ and $\bw(n+1)$, since the first component of $\En^2\bw(n)$ is the second component of $\En\bw(n)$.
\end{rayleighexample}
\section{Overview of the algorithm}\label{sec:algorithm}
We outline the MTS procedure, which determines the fast modal oscillations and their slow amplitude evolution. \Cref{sec:ode,sec:de} give the continuous and discrete derivations respectively.

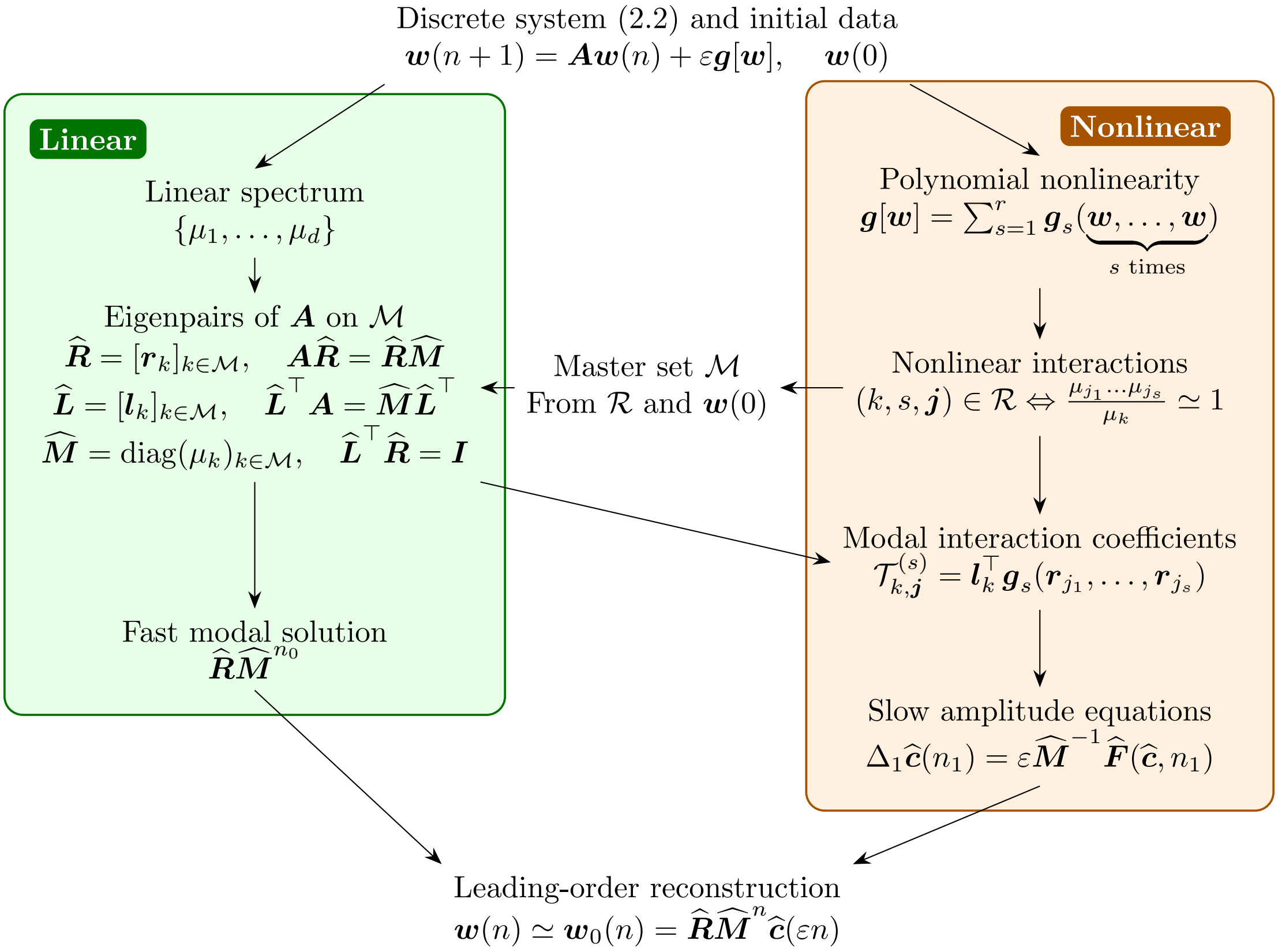
\begin{figure}[H]
	\centering
\begin{tikzpicture}[every node/.style={align=center, font=\small},>={Stealth[length=2mm]}]
    \node (0_parent) at (0,0) {	Discrete system \eqref{discrete_first_order_system} and initial data\\$\bw(n+1)=\bA \bw(n)+\eps \bg[\bw]$, $\quad \bw(0)$};

    \node (1_linear) at (-4.5,-2) {Linear spectrum\\$\{\mu_1,\dots,\mu_d\}$};
    \node (1_nonlinear) at (4.5,-2.1) {Polynomial nonlinearity\\$\bg[\bw]=\sum_{s=1}^r \bg_s(\ub{\bw,\dots,\bw}_{s\text{ times}})$};

    \node (2_nonlinear) at (4.5,-4) {Nonlinear interactions \\$(k,s,\bj)\in\Rs \Leftrightarrow \frac{\mu_{j_1}\dots \mu_{j_s}}{\mu_k}\simeq 1$};
    \node (3_nonlinear) at (0,-4) {Master set $\M$ \\From $\Rs$ and $\bw(0)$};

    \node (2_linear) at (-4.5,-4) {Eigenpairs of $\bA$ on $\M$\\
    $\cR=[\br_k]_{k\in\M},\quad \bA\cR=\cR\cM$\\
    $\cL=[\bl_k]_{k\in\M},\quad \cL^\top\bA=\cM\cL^\top$\\
    $\cM=\operatorname{diag}(\mu_k)_{k\in\M},\quad \cL^\top\cR=\bI$};

    \node (3_linear) at (-4.5,-7) {Fast modal solution\\
    $\cR \cM^{n_0}$};

    \node (4_nonlinear) at (4.5,-6) {Modal interaction coefficients\\
			$\Ts_{k,\bj}=\bl_k^\top\bg_s\qty(\br_{j_1},\dots,\br_{j_s})$};

    \node (5_nonlinear) at (4.5,-8) {Slow amplitude equations\\
             $\Dni\cc(n_1)=\eps\cM^{-1}\cF(\cc,n_1)$};

    \node (6_approximation) at (0,-10) {Leading-order reconstruction\\
             $\bw(n)\simeq \bwo(n)=\cR \cM^{n}\cc(\eps n)$};

    \draw[->] (0_parent.south west) -- (1_linear.north);
    \draw[->] (0_parent.south east) -- (1_nonlinear.north);
    \draw[->] (1_nonlinear.south) -- (2_nonlinear.north);
    \draw[->] (2_nonlinear.west) -- (3_nonlinear.east);
    \draw[->] (3_nonlinear.west) -- (2_linear.east);
    \draw[->] (1_linear.south) -- (2_linear.north);
    \draw[->] (2_linear.south) -- (3_linear.north);
    
    \draw[->] (2_nonlinear.south) -- (4_nonlinear.north);
    
    \draw[->] (2_linear.south east) -- (4_nonlinear.west);

    \draw[->] (4_nonlinear.south) -- (5_nonlinear.north);

    \draw[->] (3_linear.south) -- (6_approximation.north west);
    \draw[->] (5_nonlinear.south) -- (6_approximation.north east);

    \node[anchor=south west, yshift=3pt,
          font=\small\bfseries, text=white,
          fill=green!45!black, rounded corners=3pt, inner sep=3pt]
          (linear_title) at (2_linear.west |- 1_linear.north) {Linear};

    \node[anchor=south east, yshift=3pt,
          font=\small\bfseries, text=white,
          fill=orange!65!black, rounded corners=3pt, inner sep=3pt]
          (nonlinear_title) at (1_nonlinear.east |- 1_nonlinear.north) {Nonlinear};

    \begin{scope}[on background layer]
    \node[
        fit=(linear_title)(1_linear)(2_linear)(3_linear),
        fill=green!10,
        draw=green!45!black,
        rounded corners=6pt,
        inner sep=8pt,
        line width=0.7pt
    ] (linear_group) {};

    \node[
        fit=(nonlinear_title)(1_nonlinear)(2_nonlinear)
            (4_nonlinear)(5_nonlinear),
        fill=orange!12,
        draw=orange!65!black,
        rounded corners=6pt,
        inner sep=8pt,
        line width=0.7pt
    ] (nonlinear_group) {};
    \end{scope}
\end{tikzpicture}
	\caption{Conceptual illustration of the multiple time scales framework for \ode s.}
	\label{fig:MTS_algorithm}
\end{figure}

We write \eqref{continuous_ord_one_general_eqn} and \eqref{discrete_first_order_system} in the operator form 
\eqn{\LL\bw=\eps\bg[\bw],\label{abstract_unperturbed_problem}}
where $\LL=d/dt-\bA$ in continuous time and $\LL=\En-\bA$ in discrete
time. Introducing fast and slow variables, we expand $\LL \mapsto \LL_0+\LL_1$, with 
  \eqn{
    \begin{array}{l|cc}
        & \LL_0 & \LL_1 \\ \hline
        \text{Continuous time} & \dto-\bA & \eps\dti \\
        \text{Discrete time}   & \Eno-\bA & \Eno\Dni
    \end{array}
}
In both (continuous or discrete) settings, $\LL_1\bwo=\ordeps$ (for second-order systems, $\LL_1$ is modified by a coefficient matrix $\bB$; see \cref{sec:ode_second_order,sec:de_second_order}). Substituting
$\bw=\bwo+\eps\bwi+\ordepsq$ and collecting terms of the same asymptotic order gives  
\eqns{
    \ordone:\quad &
    \mtsbox{green!10}{green!45!black}{
        \mathcal L_0\bwo=\bO,
    }\label{ordone_operator}
    \\
    \ordeps:\quad &
    \mtsbox{orange!12}{orange!65!black}{
        \eps\mathcal L_0\bwi
        =-\mathcal L_1\bwo+\eps\bg[\bwo].
    }\label{ordeps_operator}
}{leading_order_problems_colored}
\Cref{fig:MTS_algorithm} illustrates the discrete case; the continuous case follows the same steps. The $\ordone$ problem determines the fast oscillations (green), leaving the amplitudes as unknown functions of the slow time variable $n_1$. The secularity condition imposed at $\ordeps$ determines how these amplitudes evolve in slow time (orange).

\section{Differential equations}\label{sec:ode}
This section derives the amplitude equations for \eqref{continuous_ord_one_general_eqn}, following the MTS procedure outlined in \cref{sec:algorithm}. We begin with first-order systems and treat second-order systems in \cref{sec:ode_second_order}.
Proofs are collected in \cref{app:proofs}.

\subsection{Multiple time scales expansion}\label{sec:ode_expansion}
Substituting the expansion of \cref{sec:fast_slow_scales} into \eqref{continuous_ord_one_general_eqn}, using $\bg\qty[\bwo+\eps\bwi]=\bg\qty[\bwo]+\ordeps$ and collecting equal powers of $\eps$ gives
\eqns{\ordone:&\quad(\dto-\bA)\bwo=\bO,\label{ode_ord_one}\\
	\ordeps:&\quad(\dto-\bA)\bwi=\bh,\qquad \bh:=-\bB\dti\bwo+\bg\qty[\bwo].\label{ode_ord_eps}}{ode_expansion}
For a first-order system of the form \eqref{continuous_ord_one_general_eqn},
the slow evolution coefficient matrix is $\bB=\bI$. For second-order
systems, \cref{ode_ord_eps} has the same form, with $\bB$ given in
\cref{sec:ode_second_order}. By \cref{ass:multilinear}, $\bg\qty[\bwo]=\sum_{s=1}^{r}\bg_s(\bwo,\dots,\bwo)$.

\subsection{Leading-order solution and the master set}\label{sec:ode_leading}
For fixed $t_1$, the general solution of \eqref{ode_ord_one} is $\bwo(t_0,t_1)=e^{\bA t_0}\ba(t_1)$ with $\ba(t_1):=\bwo(0,t_1)$. Since $\bw(0)=\bwo(0,0)+\ordeps$, the initial condition gives $\ba(0)=\bw(0)+\ordeps$.

By \cref{ass_A_spectrum}, $\bA=\bR\bM\bL^\top$ with the eigenvalue matrix $\bM:=\operatorname{diag}(\mu_1,\dots,\mu_d)$ and the right and left eigenvector matrices $\bR:=\bmat{\br_1&\dots&\br_d}$, $\bL:=\bmat{\bl_1&\dots&\bl_d}$, $\bL^\top\bR=\bI$. Writing $\bwo$ in all $d$ modes would require this full eigendecomposition. This is often unnecessary. A mode that is not excited initially and is not forced through nonlinear modal interactions, such as internal resonances, remains $\ordeps$ (\cref{lem:outside_master_set_ode}). It is therefore sufficient to represent a subset of the modes, and to compute only their eigenpairs. This subset is the master set. Its construction from the eigenvalues is given in \cref{sec:master_set}.
\begin{definition}[Master set]\label{def:master_set}
	A master set is an index set $\mathcal{M}\subseteq\{1,\dots,d\}$ of modes of $\bA$. Its eigenpairs are collected in
	\eqn{\cM:=\operatorname{diag}\qty(\mu_k)_{k\in\mathcal{M}},\qquad \cR:=\bmat{\br_k}_{k\in\mathcal{M}}\in\Cn^{d\times\abs{\mathcal{M}}},\qquad \cL:=\bmat{\bl_k}_{k\in\mathcal{M}}\in\Cn^{d\times\abs{\mathcal{M}}},\label{master_set_matrices}}
	with
	\eqn{\bA\cR=\cR\cM,\qquad \cL^\top\bA=\cM\cL^\top,\qquad \cL^\top\cR=\bI.\label{master_set_eigenpairs}}
\end{definition}
Columns of $\cR$ and $\cL$, diagonal entries of $\cM$ and components of vectors on $\mathcal{M}$ are indexed by $k\in\mathcal{M}$. In this section, $\mathcal{M}$ is fixed. By \eqref{master_set_eigenpairs}, the master-set projection matrix
\eqn{\Pm:=\cR\cL^\top\in\Cn^{d\times d}\label{projection_master_set}}
satisfies $\Pm^2=\Pm$ and $\bA\Pm=\cR\cM\cL^\top=\Pm\bA$: it projects onto the span of the eigenvectors in $\mathcal{M}$ and commutes with $\bA$.
\begin{assumption}[Initial data on the master set]\label{ass:initial_data}
	$(\bI-\Pm)\bw(0)=\ordeps$.
\end{assumption}
The slow modal amplitude vector $\cc(t_1):=\cL^\top\ba(t_1)=\qty(c_k(t_1))_{k\in\mathcal{M}}$ collects the components of $\ba$ on the master set. Since modes outside $\mathcal{M}$ are absent at leading order, $e^{\bA t_0}\cR=\cR e^{\cM t_0}$ gives the leading-order solution
\eqn{\bwo(t_0,t_1)=\cR e^{\cM t_0}\cc(t_1).\label{ode_leading_order}}
The fast dependence is known, and the slow amplitudes $\cc(t_1)$ are determined from the $\ordeps$ problem \cref{ode_ord_eps}. The absence of modes outside $\mathcal{M}$ at leading order is ensured by the initial data (\cref{ass:initial_data}) and preserved by excluding resonant excitation of these modes (\cref{lem:outside_master_set_ode}). For the full spectrum, $\mathcal{M}=\{1,\dots,d\}$, we have $\cR=\bR$, $\cL=\bL$, $\cM=\bM$, $\cc=\bc:=\bL^\top\ba$, and \eqref{ode_leading_order} reads $\bwo=\bXi(t_0)\bc(t_1)$ with the fast modal fundamental solution matrix $\bXi(t_0):=\bR e^{\bM t_0}$.

\subsection{Variation of constants on the master set}\label{sec:ode_voc}
Multiplying \eqref{ode_ord_eps} by $\cL^\top$ and using $\cL^\top\bA=\cM\cL^\top$ gives $(\dto-\cM)\cL^\top\bwi=\cL^\top\bh$, and variation of constants for fixed $t_1$ gives (\cref{app:proofs_voc})
\eqn{\cL^\top\bwi(t_0,t_1)=e^{\cM t_0}\qty[\cL^\top\bwi(0,t_1)+\int_0^{t_0}e^{-\cM\tau}\cL^\top\bh(\tau,t_1)\,d\tau].\label{voc_ode}}
Since $\mu_k\in\mathrm{i}\Rn$, the diagonal matrices $e^{\pm\cM t_0}$ have entries of unit modulus, and $\cL^\top\bwi$ is bounded if and only if the integral in \eqref{voc_ode} is bounded. Only eigenpairs in $\mathcal{M}$ enter \eqref{voc_ode}. The components of $\bwi$ outside the span of $\cR$ are treated in \cref{lem:outside_master_set_ode}.

\subsection{Identification of secular terms}\label{sec:ode_harmonic}
Inserting \eqref{ode_leading_order} into $\bh$, the slow evolution term is $-\bB\cR e^{\cM t_0}d\cc/dt_1$, and by multilinearity
\eqn{\bg_s(\bwo,\dots,\bwo)=\sum_{\bj\in\mathcal{M}^s}e^{(\mu_{j_1}+\dots+\mu_{j_s})t_0}c_{j_1}\cdots c_{j_s}\,\bg_s\qty(\br_{j_1},\dots,\br_{j_s}),\qquad \bj=(j_1,\dots,j_s).\nonumber}
Each term is an interaction $(k,s,\bj)\in\mathcal{M}\times\Nn\times\mathcal{M}^s$, $1\leq s\leq r$, with output mode $k$, degree $s$ and input modes $\bj$, and with exponent and coefficient
\eqn{\rho^{(s)}_{k,\bj}:=\mu_{j_1}+\dots+\mu_{j_s}-\mu_k\in\mathrm{i}\Rn,\qquad \Ts_{k,\bj}:=\bl_k^\top\bg_s\qty(\br_{j_1},\dots,\br_{j_s}).\label{interaction_data_ode}}
Multiplying by $e^{-\mu_k t_0}\bl_k^\top$ gives the modal forcing, for $k\in\mathcal{M}$,
\eqn{e^{-\mu_k t_0}\bl_k^\top\bh(t_0,t_1)=-e^{-\mu_k t_0}\bl_k^\top\bB\cR e^{\cM t_0}\frac{d\cc}{dt_1}+\sum_{s=1}^{r}\sum_{\bj\in\mathcal{M}^s}\Ts_{k,\bj}\,e^{\rho^{(s)}_{k,\bj}t_0}\,c_{j_1}(t_1)\cdots c_{j_s}(t_1).\label{harmonic_expansion_ode}}
In matrix form, the slow evolution term in \eqref{harmonic_expansion_ode} is the $k^{\mathrm{th}}$ row of $-e^{-\cM t_0}\cL^\top\bB\cR e^{\cM t_0}\,d\cc/dt_1$. Its $(k,j)$ entry carries the factor $e^{(\mu_j-\mu_k)t_0}=e^{\rho^{(1)}_{k,j}t_0}$. Hence every term of $e^{-\cM t_0}\cL^\top\bh$ carries the fast factor $e^{\rho t_0}$ of an interaction.

\subsection{Accumulation and classification of interactions}\label{sec:ode_classification}
In \eqref{voc_ode}, each interaction contributes the integral
\eqn{\int_0^{t_0}e^{\rho\tau}\,d\tau=\begin{cases}t_0,&\rho=0,\\[1mm]\dfrac{e^{\rho t_0}-1}{\rho},&\rho\neq0,\end{cases}\qquad\text{with}\qquad\abs{\int_0^{t_0}e^{\rho\tau}\,d\tau}\leq\frac{2}{\abs{\rho}}\quad(\rho\neq0),\label{accumulation_ode}}
since $\abs{e^{\rho t_0}}=1$ for $\rho\in\mathrm{i}\Rn$. On $0\leq t_0\leq T/\eps$, an interaction therefore accumulates to $\ordoneeps$ if $\rho=0$ or $\rho=\order{\eps}$, and remains bounded if $\abs{\rho}$ is bounded away from zero (see \cref{def:classes_ode}).
\begin{definition}[Interaction classes]\label{def:classes_ode}
	Let $\kappa,\gamma>0$ be independent of $\eps$, with $\kappa\eps<\gamma$. The pure-resonant ($\Ps$), detuned-resonant ($\Ds$) and nonresonant ($\Ns$) interactions, and the resonant interactions ($\Rs$), are
	\seqn{\Ps:=&\qty{(k,s,\bj):\rho^{(s)}_{k,\bj}=0},\qquad \Ds:=\qty{(k,s,\bj):0<\abs{\rho^{(s)}_{k,\bj}}\leq\kappa\eps},\\
		\Ns:=&\qty{(k,s,\bj):\abs{\rho^{(s)}_{k,\bj}}\geq\gamma},\qquad\ \ \Rs:=\Ps\cup\Ds.\label{classes_ode}}
	For $(k,s,\bj)\in\Ds$, we write $\rho^{(s)}_{k,\bj}=\eps\theta^{(s)}_{k,\bj}$. The classification is made at the given value of $\eps$, and in the asymptotic statements a detuned interaction has $\theta^{(s)}_{k,\bj}=\ordone$ as $\eps\to0$, as in classical detuning analyses. Since the expansion is required only on $t_1=\eps t_0$, the factor $e^{\rho^{(s)}_{k,\bj}t_0}$ of a detuned interaction is written as $e^{\theta^{(s)}_{k,\bj}t_1}$ in \eqref{harmonic_expansion_ode} before the $\ordeps$ problem is solved in $t_0$ with $t_1$ fixed.
\end{definition}
\begin{assumption}[Resonance-nonresonance gap]\label{ass:gap}
	Every interaction, including those with a candidate output mode outside the master set, belongs to $\Rs$ or to $\Ns$, that is, no interaction satisfies $\kappa\eps<\abs{\rho^{(s)}_{k,\bj}}<\gamma$.
\end{assumption}
\begin{remark}[Choice of $\kappa$]\label{rem:kappa}
	The inclusion threshold is $\kappa\eps$, with $\kappa>0$ and $\kappa\eps<\gamma$, where $\gamma$ bounds the nonresonant residuals away from zero. The exponents $\abs{\rho^{(s)}_{k,\bj}}$ of all interactions follow from the eigenvalues alone. In practice, their distribution is computed and $\kappa\eps$ is placed in a gap of it.
\end{remark}
The classes concern output modes in $\mathcal{M}$. Output modes outside $\mathcal{M}$ are controlled by the following condition.
\begin{definition}[Resonant excitation outside the master set]\label{def:admissible}
	Let $\mathcal{Q}:=\{1\}\cup\{s\in\{1,\dots,r\}:\bg_s\not\equiv0\}$, including degree one for the slow evolution term. To exclude pure or detuned resonant excitation of modes outside $\mathcal{M}$, we require
	\eqn{\abs{\mu_{j_1}+\dots+\mu_{j_s}-\mu_m}\geq\gamma\qquad\text{for every } m\notin\mathcal{M},\ s\in\mathcal{Q},\ \bj\in\mathcal{M}^s.\label{admissibility}}
	Thus, no mode outside $\mathcal{M}$ can be excited through resonant interactions among the retained modes.
\end{definition}
This condition is checked using the eigenvalues and the polynomial degrees of the nonlinearities.
\begin{lemma}[Components outside $\mathcal{M}$]\label{lem:outside_master_set_ode}
	Let $\mathcal{M}$ satisfy \eqref{admissibility}. For fixed $t_1$, write $\bh(t_0,t_1)=\sum_\nu\bp_\nu(t_1)e^{\nu t_0}$, where $\nu$ runs over the finitely many exponents $\mu_{j_1}+\dots+\mu_{j_s}$, $s\in\mathcal{Q}$, $\bj\in\mathcal{M}^s$. Then, for $t_0\geq0$,
	\eqn{\norm{(\bI-\Pm)\bwi(t_0,t_1)}\leq\norm{\bR}\norm{\bL^\top}\qty(\norm{(\bI-\Pm)\bwi(0,t_1)}+\frac{2}{\gamma}\sum_\nu\norm{(\bI-\Pm)\bp_\nu(t_1)}),\label{outside_bound_ode}}
	where $\bR,\bL$ are chosen such that their columns in $\mathcal{M}$ are those of $\cR,\cL$.
\end{lemma}
The slow evolution term of $\bh$ contributes the exponents $\nu=\mu_j$, $j\in\mathcal{M}$ ($s=1$). The proof is given in \cref{app:proofs_outside}. The constant $\norm{\bR}\norm{\bL^\top}$ is the condition number of the eigenvectors of $\bA$. It is fixed and independent of $\eps$.

\subsection{Secularity condition and amplitude equations}\label{sec:ode_amplitude}
We now define the resonant projection $\Proj$, which extracts from the modal forcing the interactions responsible for secular accumulation. By \eqref{harmonic_expansion_ode}, each row $k\in\mathcal{M}$ of $e^{-\cM t_0}\cL^\top\bh$ is a finite sum of interaction terms with fast dependence $e^{\rho^{(s)}_{k,\bj}t_0}$ and coefficients that depend on $t_1$ only. The resonant projection $\Proj\qty[e^{-\cM t_0}\cL^\top\bh]$ is the collection of those terms whose interactions belong to the resonant set $\Rs=\Ps\cup\Ds$. By \cref{ass:gap}, these are the terms with $\abs{\rho}\leq\kappa\eps$. By \eqref{voc_ode} and \eqref{accumulation_ode}, the interactions in $\Ps$ accumulate linearly in $t_0$, and those in $\Ds$ vary on the slow time scale and may also produce an $\ordoneeps$ contribution over $0\leq t_0\leq T/\eps$. The interactions in $\Ns$ remain bounded. To prevent the resonant accumulation, the dependence of $\cc$ on $t_1$ is chosen such that the resonant part of the modal forcing vanishes. This secularity condition reads
\eqn{\Proj\qty[e^{-\cM t_0}\cL^\top\bh(t_0,t_1)]=\bO.\label{secularity_ode}}
Since $d\cc/dt_1$ does not depend on $t_0$, the resonant projection of the slow evolution term of \eqref{harmonic_expansion_ode} is $-\cD\,d\cc/dt_1$, with
\eqn{\cD:=\Proj\qty[e^{-\cM t_0}\cL^\top\bB\cR e^{\cM t_0}].\label{slow_term_condition_ode}}
If $\bB=\bI$, then $\cD=\cL^\top\cR=\bI$. For second-order systems, also $\cD=\bI$ (\cref{lem:slow_term_ode}).
\begin{theorem}[Continuous amplitude equations]\label{thm:amplitude_ode}
	Let \cref{ass_A_spectrum}, \cref{ass:multilinear} and \cref{ass:gap} hold, and let $\mathcal{M}$ satisfy \eqref{admissibility}. Then the secularity condition \eqref{secularity_ode} is equivalent to the slow system
	\eqn{\cD\frac{d\cc}{dt_1}=\cF(\cc,t_1),\qquad \cF:=\qty(F_k)_{k\in\mathcal{M}},\label{amplitude_equations_ode}}
	with $\cD$ of \eqref{slow_term_condition_ode} and
	\eqn{F_k(\cc,t_1):=\sum_{s=1}^{r}\Bigg[\sum_{\bj:(k,s,\bj)\in\Ps}\Ts_{k,\bj}\,c_{j_1}\cdots c_{j_s}+\sum_{\bj:(k,s,\bj)\in\Ds}\Ts_{k,\bj}\,e^{\theta^{(s)}_{k,\bj}t_1}\,c_{j_1}\cdots c_{j_s}\Bigg].\label{slow_vector_field_ode}}
	If $\cc$ is a continuously differentiable solution of \eqref{amplitude_equations_ode} on $0\leq t_1\leq T$ with $\cc(0)=\cL^\top\bw(0)$, and the initial data satisfy \cref{ass:initial_data}, then $\bwi$ is bounded uniformly for $0\leq t_0\leq T/\eps$, and the leading-order approximation is
	\eqn{\bw(t)\approx\cR e^{\cM t}\cc(\eps t).\label{reconstruction_ode}}
\end{theorem}
The proof is given in \cref{app:proofs_theorem_ode}. For $\cD=\bI$, \eqref{amplitude_equations_ode} reads $d\cc/dt_1=\cF(\cc,t_1)$.
\begin{corollary}[Continuous full spectral form]\label{cor:full_spectral_ode}
	For $\mathcal{M}=\{1,\dots,d\}$, the condition \eqref{admissibility} and the initial-data condition hold trivially, and $\Pm=\bI$. \Cref{thm:amplitude_ode} then gives
	\eqn{\bD\frac{d\bc}{dt_1}=\bF(\bc,t_1),\qquad \bD:=\Proj\qty[\bXi^{-1}(t_0)\bB\bXi(t_0)],\nonumber}
	with the secularity condition $\Proj\qty[\bXi^{-1}(t_0)\bh]=\bO$, $\bXi^{-1}(t_0)=e^{-\bM t_0}\bL^\top$, and $\bw(t)\approx\bXi(t)\bc(\eps t)$.
\end{corollary}
\begin{remark}[Relation to classical multiple time scales]\label{rem:classical_ode}
	In the classical MTS method, secular terms are identified directly in the $\ordeps$ problem by comparing the fast dependence of each forcing term with that of the homogeneous solutions, and the slowly modulating coefficients of matching terms are set to zero. This relies on analytical information on the modal interactions. In the present formulation, the forcing is transformed by $e^{-\cM t_0}\cL^\top$, which removes the homogeneous modal evolution from each output component. An exact resonant interaction then becomes independent of $t_0$, and a detuned interaction varies only on the slow time scale. $\Proj$ extracts these interactions. Taking the component along $\bl_k$ is the Fredholm alternative for the term with fast dependence $e^{\mu_k t_0}$. For pure resonances, $\Proj$ agrees with averaging over $t_0$ with $t_1$ fixed. The time dependence of detuned resonant interactions is written in terms of the slow time $t_1$. This is the link with the method of averaging. Classical identification of resonant terms and the resonant projection therefore identify the same resonances (\cref{rayleigh_example_ode}) in different representations, and the projection selects them from the eigenvalues without deriving the modal interactions explicitly.
\end{remark}
\begin{proposition}[Asymptotic validity]\label{rem:validity_ode}
	Under the hypotheses of \cref{thm:amplitude_ode}, let $\cc$ be a twice continuously differentiable solution of \eqref{amplitude_equations_ode} on $0\leq t_1\leq T$. Then
	\eqn{\sup_{0\leq t\leq T/\eps}\norm{\bw(t)-\cR e^{\cM t}\cc(\eps t)}=\ordeps.\label{validity_ode}}
\end{proposition}
The proof is given in \cref{app:proofs_theorem_ode}. It is the continuous counterpart of the argument of van Horssen and ter Brake \cite{vanhorssenMultipleScalesPerturbation2009}. For $\mathcal{M}=\{1,\dots,d\}$ and without detuned interactions, \eqref{validity_ode} corresponds to the classical first-order averaging result for quasilinear systems in standard form, to which MTS is closely related \cite{sandersAveragingMethodsNonlinear2007}.
\subsection{Second-order systems}\label{sec:ode_second_order}
We consider the second-order system
\eqn{\bG\ddot\bu+\bK\bu=\eps\f(\bu,\dot\bu),\qquad \bu(t)\in\Rn^N,\label{second_order_unperturbed_ode}}
of \cref{sec:second_order_setting}. With the state $\bw=\bmat{\bu&\dot\bu}^\top\in\Rn^{2N}$, it is the first-order system
\eqn{\frac{d\bw}{dt}=\bA\bw+\eps\bg\qty[\bw],\qquad \bA=\bmat{\bO&\bI\\-\bG^{-1}\bK&\bO},\qquad \bg\qty[\bw]=\bmat{\bO\\\bG^{-1}\f(\bu,\dot\bu)},\label{second_order_first_order_ode_perturbed}}
which is \eqref{continuous_ord_one_general_eqn} with $d=2N$. Since the second component of $\bw$ is the time derivative of the first, the expansion of the state carries a correction (\cref{app:slow_term_ode}),
\eqn{\bw=\bwo+\eps\bwi+\bdi+\ordepsq,\qquad \bwo:=\bmat{\bu_0\\\dto\bu_0},\quad \bwi:=\bmat{\bu_1\\\dto\bu_1},\quad \bdi:=\eps\bmat{\bO\\\dti\bu_0}.\nonumber}
Matching orders gives
\eqns{\ordone:&\quad(\dto-\bA)\bwo=\bO,\\
	\ordeps:&\quad(\dto-\bA)\bwi=-\bB\dti\bwo+\bg\qty[\bwo],}{ode_expansion_second_order}
with
\eqn{\bB=\bmat{\bO&\bO\\2\bI&\bO}\bA=\bmat{\bO&\bO\\\bO&2\bI}.\label{B_ode_second_order}}
Compared with the first-order case ($\bB=\bI$), the structure of the state modifies the slow evolution coefficient matrix. \Cref{B_ode_second_order} is the continuous counterpart of the discrete $\bB$ in \cref{sec:de_second_order}.

Since $\bA$ is real, the eigenvalues of $\bA$ come in complex-conjugate pairs, and $\mathcal{M}$ contains, with each mode, the mode with the conjugate eigenvalue. We write $\cLm$, $\cPhi$, $\cPsi$ for the generalized eigenvalues and eigenvectors \eqref{eq:generalized_evp} of the generalized modes whose first-order modes belong to $\mathcal{M}$, and $\cMp:=\mathrm{i}\cLm^{1/2}$, $\cMm:=-\mathrm{i}\cLm^{1/2}$.
\begin{proposition}[Continuous eigenpairs on $\mathcal{M}$]\label{prop:eigenpairs_ode}
	The modes in $\mathcal{M}$ have eigenvalues $\mu_j^\pm=\pm\mathrm{i}\sqrt{\lm_j}$, and, ordering $\mathcal{M}$ as ($+$ modes, $-$ modes),
	\eqn{\cM=\bmat{\cMp&\bO\\\bO&\cMm},\qquad \cR=\bmat{\cPhi&\cPhi\\\cPhi\cMp&\cPhi\cMm},\qquad \cL^\top=\frac12\bmat{\cPsi^\top\bG&\cMp^{-1}\cPsi^\top\bG\\\cPsi^\top\bG&\cMm^{-1}\cPsi^\top\bG}\label{eigenpairs_ode_second_order}}
	satisfy \eqref{master_set_eigenpairs}.
\end{proposition}
The proof is given in \cref{app:eigenpairs_ode}.
\begin{lemma}[Continuous slow evolution coefficient matrix of second-order systems]\label{lem:slow_term_ode}
	Under \cref{ass:gap}, $\bB$ in \eqref{B_ode_second_order} gives $\cD=\bI$ in \eqref{slow_term_condition_ode}. More precisely,
	\eqn{\cL^\top\bB\cR=\bmat{\bI&-\bI\\-\bI&\bI},\label{slow_term_matrix_ode_second_order}}
	and the off-diagonal blocks are nonresonant.
\end{lemma}
The proof is given in \cref{app:slow_term_lemma}.
\begin{remark}[Continuous modal force]\label{rem:modal_force_ode}
	For $\bg$ as in \eqref{second_order_first_order_ode_perturbed}, $\cL^\top\bg\qty[\bw]=\frac12\bmat{\cMp^{-1}\\\cMm^{-1}}\cPsi^\top\f(\bu,\dot\bu)$. The coefficients $\Ts_{k,\bj}$ therefore require only the modal force $\cPsi^\top\f$ of classical modal analysis, evaluated on the modes in $\mathcal{M}$.
\end{remark}

\begin{rayleighexample}{continuous amplitude equations}\label{rayleigh_example_ode}
	The algorithm reproduces the amplitude equations of classical multiple time scales (\cref{app:classical_continuous}). For \eqref{rayleigh_ode}, $N=1$, $\bG=1$, $\bK=\pi^2$, $\lm_1=\pi^2$ and $\phi_1=\psi_1=1$. Both modes interact, so $\mathcal{M}=\{1,2\}$ with $\mu_1=\mathrm{i}\pi$, $\mu_2=-\mathrm{i}\pi$, and \eqref{eigenpairs_ode_second_order} gives
	\eqn{\cR=\bmat{1&1\\\mathrm{i}\pi&-\mathrm{i}\pi},\qquad \cL^\top=\frac12\bmat{1&-\mathrm{i}/\pi\\1&\mathrm{i}/\pi}.}
	\emph{Classification} (\cref{def:classes_ode}, with $\bg_1,\bg_3$ of \cref{rayleigh_example_1}). For $s=1$, $\rho^{(1)}_{k,j}=\mu_j-\mu_k=0$ if and only if $j=k$, so $(1,1,1),(2,1,2)\in\Ps$, and otherwise $\abs{\rho}=2\pi$. For $s=3$, $\rho^{(3)}_{k,\bj}\in\{0,\pm2\mathrm{i}\pi,\pm4\mathrm{i}\pi\}$, and $\rho^{(3)}_{k,\bj}=0$ if and only if $\bj$ is a permutation of $(1,1,2)$ for $k=1$, or of $(1,2,2)$ for $k=2$. Hence $\Ds=\emptyset$, and \cref{ass:gap} holds with $\gamma=2\pi$.\\
	\emph{Coefficients} \eqref{interaction_data_ode}. With $\br_1=\bmat{1&\mathrm{i}\pi}^\top$, $\br_2=\bmat{1&-\mathrm{i}\pi}^\top$: $\bg_1(\br_1)=\bmat{0&\mathrm{i}\pi}^\top$ and $\bg_3(\br_1,\br_1,\br_2)=\bmat{0&-\mathrm{i}\pi^3/3}^\top$, so $\mathcal{T}^{(1)}_{1,1}=\tfrac12$ and $\mathcal{T}^{(3)}_{1,(1,1,2)}=-\pi^2/6$ for each of the three permutations.\\
	\emph{Amplitude equation} \eqref{amplitude_equations_ode}. $\tfrac{dc_1}{dt_1}=\tfrac12c_1-\tfrac{\pi^2}{2}c_1^2c_2$, with $c_2=\overline{c_1}$ for real solutions. Writing $c_1=\tfrac12{\sigma}e^{\mathrm{i}\beta}$, so that the first row of \eqref{ode_leading_order} is $u_0={\sigma}\cos(\pi t_0+\beta)$, gives
	\eqn{\frac{d\sigma}{dt_1}=\frac{\sigma}{2}-\frac{\pi^2{\sigma}^3}{8},\qquad \frac{d\beta}{dt_1}=0,}
	with the stable limit-cycle amplitude ${\sigma}=2/\pi$, as obtained by the classical MTS method.
\end{rayleighexample}

\section{Difference equations}\label{sec:de}
Following the procedure outlined in \cref{sec:algorithm} and the steps of \cref{sec:ode}, we now derive the amplitude equations for difference equations \eqref{discrete_first_order_system}. We refer to \cref{sec:ode} for definitions and arguments that carry over unchanged. The points specific to the discrete setting are the slow evolution term, the shift in the variation-of-constants formula, and the multiplicative resonance condition. \Cref{sec:correspondence} summarizes the correspondence.

\subsection{Multiple time scales expansion}\label{sec:de_expansion}
By \cref{lem:operators}, $\En=\Eno\Eni=\Eno(\I+\Dni)$. Substituting the expansion of \cref{ass:two_scale} into \eqref{discrete_first_order_system} and collecting equal orders (\cref{lem:operators}(iv)) gives
\eqns{\ordone:&\quad(\Eno-\bA)\bwo=\bO,\label{de_ord_one}\\
	\ordeps:&\quad\eps(\Eno-\bA)\bwi=-\Eno\Dni\bwo+\eps\bg\qty[\bwo].}{de_expansion_raw}
By \cref{lem:operators}(i) and \eqref{de_ord_one}, $\Eno\Dni\bwo=\Dni\Eno\bwo=\bA\Dni\bwo$. Hence
\eqn{(\Eno-\bA)\bwi=\bh,\qquad \bh:=-\eps^{-1}\bB\Dni\bwo+\bg\qty[\bwo],\qquad \bB=\bA,\label{de_ord_eps}}
where $\eps^{-1}\Dni\bwo=\order{1}$ by \cref{lem:operators}(iv). For a stencil nonlinearity (\cref{rem:stencil}), every shift acting on $\bwo$ can be replaced by $\bA$ at leading order, since $\En\bwo=\Eno(\I+\Dni)\bwo=\bA\bwo+\ordeps$. Then $\bg\qty[\bwo]$ has the form \eqref{definitin_bg_bwo} at leading order, with coefficients depending on $\bA$ (\cref{rayleigh_example_de}).

\subsection{Leading-order solution}\label{sec:de_leading}
For fixed $n_1$, the solution of \eqref{de_ord_one} is $\bwo(n_0,n_1)=\bA^{n_0}\ba(n_1)$ with $\ba(n_1):=\bwo(0,n_1)$. As in \cref{sec:ode_leading}, $\ba(0)=\bw(0)+\ordeps$. With a master set $\mathcal{M}$ as in \cref{def:master_set}, the slow modal amplitude vector is $\cc(n_1):=\cL^\top\ba(n_1)$. If $\ba$ lies in the span of $\cR$, then $\ba=\cR\cc$, and $\bA^{n_0}\cR=\cR\cM^{n_0}$ gives
\eqn{\bwo(n_0,n_1)=\cR\cM^{n_0}\cc(n_1).\label{de_leading_order}}
Since $\abs{\mu_k}=1$, all powers $\cM^{\pm n_0}$ are bounded. For the full spectrum, $\cc=\bc$ and $\bwo(n_0,n_1)=\bXi(n_0)\bc(n_1)$ with the fast modal fundamental solution matrix $\bXi(n_0):=\bR\bM^{n_0}$.

\subsection{Variation of constants on the master set}\label{sec:de_voc}
Multiplying \eqref{de_ord_eps} by $\cL^\top$ gives $\cL^\top\bwi(n_0+1,n_1)=\cM\cL^\top\bwi(n_0,n_1)+\cL^\top\bh(n_0,n_1)$, and the discrete variation of constants for fixed $n_1$ gives (\cref{app:proofs_voc})
\eqn{\cL^\top\bwi(n_0,n_1)=\cM^{n_0}\qty[\cL^\top\bwi(0,n_1)+\sum_{m=0}^{n_0-1}\cM^{-(m+1)}\cL^\top\bh(m,n_1)].\label{voc_de}}
Compared with \eqref{voc_ode}, the forcing at step $m$ is transformed by $\cM^{-(m+1)}$. This shift is the origin of the factor $\mu_k^{-1}$ in the amplitude equations.

\subsection{Identification of secular terms}\label{sec:de_harmonic}
With $\bwo$ from \eqref{de_leading_order}, multilinearity gives
\eqn{\bg_s(\bwo,\dots,\bwo)=\sum_{\bj\in\mathcal{M}^s}(\mu_{j_1}\cdots\mu_{j_s})^{n_0}c_{j_1}\cdots c_{j_s}\,\bg_s\qty(\br_{j_1},\dots,\br_{j_s}).\nonumber}
The interactions $(k,s,\bj)$ and their coefficients $\Ts_{k,\bj}$ are those of \eqref{interaction_data_ode}, and the exponent is replaced by the ratio
\eqn{\rho^{(s)}_{k,\bj}:=\frac{\mu_{j_1}\cdots\mu_{j_s}}{\mu_k},\qquad \abs{\rho^{(s)}_{k,\bj}}=1,\label{interaction_data_de}}
since \cref{ass_A_spectrum} and $\mu_k^{-(n_0+1)}(\mu_{j_1}\cdots\mu_{j_s})^{n_0}=\mu_k^{-1}\qty(\rho^{(s)}_{k,\bj})^{n_0}$. The modal forcing is, for $k\in\mathcal{M}$,
\seqn{\mu_k^{-(n_0+1)}\bl_k^\top\bh(n_0,n_1)=&-\eps^{-1}\mu_k^{-(n_0+1)}\bl_k^\top\bB\cR\cM^{n_0}\Dni\cc\\&+\mu_k^{-1}\sum_{s=1}^{r}\sum_{\bj\in\mathcal{M}^s}\Ts_{k,\bj}\qty(\rho^{(s)}_{k,\bj})^{n_0}c_{j_1}(n_1)\cdots c_{j_s}(n_1).\label{harmonic_expansion_de}}
In matrix form, the slow evolution term is row $k$ of $-\eps^{-1}\cM^{-(n_0+1)}\cL^\top\bB\cR\cM^{n_0}\Dni\cc$, whose $(k,j)$ entry carries $(\mu_j/\mu_k)^{n_0}=\qty(\rho^{(1)}_{k,j})^{n_0}$.

\subsection{Accumulation and classification of interactions}\label{sec:de_classification}
In \eqref{voc_de}, each interaction contributes the geometric sum
\eqn{\sum_{m=0}^{n_0-1}\rho^m=\begin{cases}n_0,&\rho=1,\\[1mm]\dfrac{\rho^{n_0}-1}{\rho-1},&\rho\neq1,\end{cases}\qquad\text{with}\qquad\abs{\sum_{m=0}^{n_0-1}\rho^m}\leq\frac{2}{\abs{1-\rho}}\quad(\rho\neq1),\label{accumulation_de}}
since $\abs{\rho}=1$ (see \cref{interaction_data_de}). The classification follows \cref{def:classes_ode}, with $\abs{1-\rho}$ rather than $\abs{\rho}$.
\begin{definition}[Discrete interaction classes]\label{def:classes_de}
	With $\kappa,\gamma$ as in \cref{def:classes_ode}, the pure-resonant ($\Ps$), detuned-resonant ($\Ds$) and nonresonant ($\Ns$) interactions, and the resonant interactions ($\Rs$), are
	\seqn{\Ps:=&\qty{(k,s,\bj):\rho^{(s)}_{k,\bj}=1},\qquad \Ds:=\qty{(k,s,\bj):0<\abs{1-\rho^{(s)}_{k,\bj}}\leq\kappa\eps},\\
		\Ns:=&\qty{(k,s,\bj):\abs{1-\rho^{(s)}_{k,\bj}}\geq\gamma},\qquad\ \Rs:=\Ps\cup\Ds.\label{classes_de}}
	For $(k,s,\bj)\in\Ds$, we write $\rho^{(s)}_{k,\bj}=1+\eps\theta^{(s)}_{k,\bj}$. As in \cref{def:classes_ode}, the factor $\qty(\rho^{(s)}_{k,\bj})^{n_0}$ of a detuned interaction is written as $e^{\theta^{(s)}_{k,\bj}n_1}$ in \eqref{harmonic_expansion_de}. On $n_1=\eps n_0$, the two differ by $\ordeps$ for $n_1=\ordone$ (\cref{app:proofs_accumulation}), and the sum \eqref{accumulation_de} is $\ordoneeps$.
\end{definition}
\Cref{ass:gap} and \cref{rem:kappa} apply with the same replacement. To exclude pure or detuned resonant excitation of modes outside the master set, we require
\eqn{\abs{\mu_{j_1}\cdots\mu_{j_s}-\mu_m}\geq\gamma\qquad\text{for every } m\notin\mathcal{M},\ s\in\mathcal{Q},\ \bj\in\mathcal{M}^s,\label{admissibility_de}}
equivalently $\abs{1-\mu_{j_1}\cdots\mu_{j_s}/\mu_m}\geq\gamma$, since $\abs{\mu_m}=1$. As in \cref{def:admissible}, no mode outside $\mathcal{M}$ can then be excited through resonant interactions among the retained modes.
\begin{lemma}[Discrete components outside $\mathcal{M}$]\label{lem:outside_master_set_de}
	Let $\mathcal{M}$ satisfy \eqref{admissibility_de}, and write $\bh(n_0,n_1)=\sum_\nu\bp_\nu(n_1)\nu^{n_0}$, where $\nu$ runs over the products $\mu_{j_1}\cdots\mu_{j_s}$, $s\in\mathcal{Q}$, $\bj\in\mathcal{M}^s$. Then \eqref{outside_bound_ode} holds with $t_0$ replaced by $n_0$.
\end{lemma}
The proof is given in \cref{app:proofs_outside}.

\subsection{Secularity condition and amplitude equations}\label{sec:de_amplitude}
By \eqref{voc_de}, \eqref{harmonic_expansion_de} and \eqref{accumulation_de}, the interactions in $\Rs$ accumulate to $\ordoneeps$ on $0\leq n_0\leq T/\eps$, whereas those in $\Ns$ remain bounded. With $\Proj$ as in \cref{sec:ode_amplitude}, acting on terms $\qty(\rho^{(s)}_{k,\bj})^{n_0}$ in place of $e^{\rho^{(s)}_{k,\bj}t_0}$, the secularity condition reads
\eqn{\Proj\qty[\cM^{-(n_0+1)}\cL^\top\bh(n_0,n_1)]=\bO,\label{secularity_de}}
and the resonant projection of the slow evolution term is $-\eps^{-1}\cD\Dni\cc$, with
\eqn{\cD:=\Proj\qty[\cM^{-(n_0+1)}\cL^\top\bB\cR\cM^{n_0}].\label{slow_term_condition_de}}
For $\bB=\bA$, $\cL^\top\bA\cR=\cM$ by \eqref{master_set_eigenpairs}, and the shift gives $\cD=\cM^{-1}\cM=\bI$ (for second-order systems, see \cref{lem:slow_term_de}).
\begin{theorem}[Discrete amplitude equations]\label{thm:amplitude_de}
	Let \cref{ass_A_spectrum}, \cref{ass:multilinear}, \cref{ass:two_scale} and \cref{ass:gap} hold, and let $\mathcal{M}$ satisfy \eqref{admissibility_de}. Then the secularity condition \eqref{secularity_de} is equivalent to the slow system
	\eqn{\cD\qty(\cc(n_1+\eps)-\cc(n_1))=\eps\cM^{-1}\cF(\cc,n_1),\label{amplitude_equations_de}}
	with $\cD$ of \eqref{slow_term_condition_de}, $\cF=(F_k)_{k\in\mathcal{M}}$, $F_k$ as in \eqref{slow_vector_field_ode}, the classes of \cref{def:classes_de} and the detuning $e^{\theta n_1}$. If $\cc$ solves \eqref{amplitude_equations_de} on $0\leq n_1\leq T$ with $\cc(0)=\cL^\top\bw(0)$, and the initial data satisfy \cref{ass:initial_data}, then $\bwi$ is bounded uniformly for $0\leq n_0\leq T/\eps$, and
	\eqn{\bw(n)\approx\cR\cM^{n}\cc(\eps n).\label{reconstruction_de}}
\end{theorem}
The proof is given in \cref{app:proofs_theorem_de}. For $\cD=\bI$, \eqref{amplitude_equations_de} reads $\cc(n_1+\eps)=\cc(n_1)+\eps\cM^{-1}\cF(\cc,n_1)$, an explicit forward iteration. The factor $\cM^{-1}$ comes from the shift in \eqref{voc_de}.
\begin{corollary}[Discrete full spectral form]\label{cor:full_spectral_de}
	For $\mathcal{M}=\{1,\dots,d\}$, \cref{thm:amplitude_de} gives
	\eqn{\bD\qty(\bc(n_1+\eps)-\bc(n_1))=\eps\bM^{-1}\bF(\bc,n_1),\qquad \bD:=\Proj\qty[\bXi^{-1}(n_0+1)\bB\bXi(n_0)],\nonumber}
	with the secularity condition $\Proj\qty[\bXi^{-1}(n_0+1)\bh]=\bO$, $\bXi^{-1}(n_0+1)=\bM^{-(n_0+1)}\bL^\top$, and $\bw(n)\approx\bXi(n)\bc(\eps n)$.
\end{corollary}
\begin{remark}[Asymptotic validity]\label{rem:validity_de}
Under the hypotheses of \cref{thm:amplitude_de}, with uniformly bounded slow amplitudes, the corrected approximation $\bwo+\eps\bwi$ (including $\bdi$ for second-order systems) has an $\ordepsq$ residual and an $\ordeps$ initial error. Since $\bA$ is diagonalizable with $\abs{\mu_j}=1$ and the perturbation is locally Lipschitz, Theorem~4.1 of van Horssen and ter Brake \cite{vanhorssenMultipleScalesPerturbation2009} gives
\eqn{\sup_{0\leq n\leq T/\eps}\norm{\bw(n)-\bwo(n,\eps n)}=\ordeps.}
For the implicit Rayleigh stencils \eqref{rayleigh_odte} and \eqref{initial_form_discrete_eqn}, the required locally Lipschitz explicit update follows from the implicit function theorem for sufficiently small $\eps$. 
\end{remark}
\subsection{Second-order systems}\label{sec:de_second_order}
We consider the second-order difference equation
\eqn{\bG\frac{\Dn^2\bv(n)}{(\Dt)^2}+\bK\En\bv(n)=\eps\f(\bv)(n)\label{second_order_unperturbed_de}}
of \cref{sec:second_order_setting}. With the state $\bw(n)=\bmat{\bv(n)&\bv(n+1)}^\top\in\Rn^{2N}$, it is the first-order system
\eqn{\bw(n+1)=\bA\bw(n)+\eps\bg\qty[\bw(n)],\qquad \bg\qty[\bw(n)]=\bmat{\bO\\(\Dt)^2\bG^{-1}\f(\bv)(n)},\label{second_order_first_order_de_perturbed}}
with $\bA$ of \eqref{general_form_first_ord_difference_eq}, which is \eqref{discrete_first_order_system} with $d=2N$. Since the second component of $\bw$ is the shift of the first, the expansion of the state carries a correction (\cref{app:slow_term_de}),
\eqn{\bw(n)=\bwo+\eps\bwi+\bdi+\ordepsq,\nonumber}
with
\eqn{\bwo:=\bmat{\bv_0(n_0,n_1)\\\bv_0(n_0+1,n_1)},\qquad \bwi:=\bmat{\bv_1(n_0,n_1)\\\bv_1(n_0+1,n_1)},\qquad \bdi:=\bmat{\bO\\\Dni\bv_0(n_0+1,n_1)}.\nonumber}
Matching orders gives \eqref{de_ord_one} and \eqref{de_ord_eps} with
\eqn{\bB=\bmat{\bO&\bO\\\bI&\bO}\qty(\bA^2-\bI)=\bmat{\bO&\bO\\-2\bI&2\bI-(\Dt)^2\bG^{-1}\bK}.\label{B_de_second_order}}

As in \cref{sec:ode_second_order}, $\mathcal{M}$ contains the conjugate of each of its modes, and $\cLm,\cPhi,\cPsi$ collect the generalized eigenpairs of the generalized modes in $\mathcal{M}$.
\begin{proposition}[Discrete eigenpairs on $\mathcal{M}$]\label{prop:eigenpairs_de}
	Let $0<\lm_j<4/(\Dt)^2$. The modes in $\mathcal{M}$ have eigenvalues
	\eqn{\mu_j^\pm=1-\tfrac{(\Dt)^2\lm_j}{2}\pm\mathrm{i}\sqrt{(\Dt)^2\lm_j-\tfrac{(\Dt)^4\lm_j^2}{4}},\qquad \abs{\mu_j^\pm}=1,\qquad \mu_j^+\mu_j^-=1,\qquad \mu_j^\pm\neq\pm1,}
	the roots of $\mu^2-(2-(\Dt)^2\lm_j)\mu+1=0$. With $\cMp,\cMm$ collecting $\mu_j^+,\mu_j^-$ and $\cS:=\cMp-\cMm$,
	\eqn{\cR=\bmat{\cPhi&\cPhi\\\cPhi\cMp&\cPhi\cMm},\qquad \cL^\top=\bmat{\cS^{-1}&\bO\\\bO&\cS^{-1}}\bmat{-\cMm\cPsi^\top\bG&\cPsi^\top\bG\\\cMp\cPsi^\top\bG&-\cPsi^\top\bG}\label{eigenpairs_de_second_order}}
	satisfy \eqref{master_set_eigenpairs}. For $\mathcal{M}=\{1,\dots,2N\}$, $\bA$ satisfies \cref{ass_A_spectrum}.
\end{proposition}
The proof is given in \cref{app:eigenpairs_de}.
\begin{lemma}[Discrete slow evolution coefficient matrix of second-order systems]\label{lem:slow_term_de}
	Under \cref{ass:gap}, $\bB$ in \eqref{B_de_second_order} gives $\cD=\bI$ in \eqref{slow_term_condition_de}. More precisely,
	\eqn{\cL^\top\bB\cR=\bmat{\cMp&-\cMm\\-\cMp&\cMm},\label{slow_term_matrix_de_second_order}}
	the shift in \eqref{slow_term_condition_de} turns the diagonal blocks into $\bI$, and the off-diagonal blocks are nonresonant.
\end{lemma}
The proof is given in \cref{app:slow_term_lemma}.
\begin{remark}[Discrete modal force]\label{rem:modal_force_de}
	For $\bg$ as in \eqref{second_order_first_order_de_perturbed}, $\cL^\top\bg\qty[\bw]=(\Dt)^2\bmat{\cS^{-1}\\-\cS^{-1}}\cPsi^\top\f(\bv)(n)$. As $\Dt\to0$, $\cS\approx2\mathrm{i}\Dt\cLm^{1/2}$, and this tends to $\Dt$ times the continuous modal force of \cref{rem:modal_force_ode}.
\end{remark}

\begin{rayleighexample}{discrete amplitude equations}\label{rayleigh_example_de}
	The algorithm reproduces the classical discrete MTS result (\cref{app:classical_discrete,app:comparison}). For \eqref{rayleigh_odte}, $\mu_1=e^{\mathrm{i}\wom\Dt}$ and $\mu_2=e^{-\mathrm{i}\wom\Dt}$ with $\cos(\wom\Dt)=1-\pi^2(\Dt)^2/2$, and $\mathcal{M}=\{1,2\}$.\\
	\emph{Classification} (\cref{def:classes_de}). For $s=1$, $\rho^{(1)}_{k,j}=\mu_j/\mu_k=1$ if and only if $j=k$, and otherwise $\rho=\mu_1^{\pm2}$. For $s=3$, $\rho^{(3)}_{k,\bj}\in\{1,\mu_1^{\pm2},\mu_1^{\pm4}\}$, and $\rho^{(3)}_{k,\bj}=1$ for the same permutations as in \cref{rayleigh_example_ode}, provided $\mu_1^2\neq1$ and $\mu_1^4\neq1$. Both hold for $0<\Dt<\sqrt2/\pi$, since then $\cos(\wom\Dt)>0$ and $0<\wom\Dt<\pi/2$. Hence $\Ds=\emptyset$, and \cref{ass:gap} holds with $\gamma=\min\{\abs{1-\mu_1^2},\abs{1-\mu_1^4}\}$, independent of $\eps$.\\
	\emph{Coefficients.} At leading order, $\En$ is replaced by $\bA$ (\cref{sec:de_expansion,app:discretisation}), so that $\bC^{[1,1]}=\tfrac{1}{2\Dt}\bmat{0&0\\1&0}\qty(\bA^2-\bI)$.  With $\bg_1,\bg_3$ of \cref{rayleigh_example_1} and \eqref{eigenpairs_de_second_order}, $\bC^{[1,1]}\br_j=\bmat{0\\(\mu_j^2-1)/(2\Dt)}$, which gives $\mu_1^{-1}\mathcal{T}^{(1)}_{1,1}=\Dt/2$ and $\mu_1^{-1}\mathcal{T}^{(3)}_{1,(1,1,2)}=-\sin^2(\wom\Dt)/(6\Dt)$ for each of the three permutations.\\
	\emph{Amplitude equation} \eqref{amplitude_equations_de}. $c_1(n_1+\eps)=c_1+\eps\qty(\tfrac{\Dt}{2}c_1-\tfrac{\sin^2(\wom\Dt)}{2\Dt}c_1^2c_2)$, with $c_2=\overline{c_1}$. Writing $c_1=\tfrac12{\sigma}e^{\mathrm{i}\beta}$, so that $u_0={\sigma}\cos(\wom\Dt\,n_0+\beta)$, the factor multiplying $c_1$ is real, and
	\eqn{\Dni {\sigma}=\eps\qty(\frac{\Dt}{2}{\sigma}-\frac{\sin^2(\wom\Dt)}{8\Dt}{\sigma}^3),\qquad \Dni\beta=0, }
	with the stable amplitude ${\sigma}=2\Dt/\sin(\wom\Dt)\to2/\pi$ as $\Dt\downarrow0$, in agreement with the classical discrete result and with \cref{rayleigh_example_ode}.
\end{rayleighexample}

\subsection{Correspondence between differential and difference equations}\label{sec:correspondence}
\Cref{tab:correspondence} lists the corresponding quantities of \cref{sec:ode,sec:de}. The constructions differ on three points. The slow evolution term enters through $\bB\Dni$, with $\bB=\bA$ for first-order systems because $\Eno\Dni\bwo=\bA\Dni\bwo$. The forcing is transformed by $\cM^{-(n_0+1)}$, and the shift produces the factor $\cM^{-1}$ in the amplitude equations. Resonance is multiplicative, $\rho=1$, rather than additive, $\rho=0$.
\begin{table}[H]
	\centering
	\small
	\renewcommand{\arraystretch}{1.35}
	\begin{tabular}{lll}
		\hline
		& Differential equations & Difference equations\\
		\hline
		Scales & $t_0=t$, $t_1=\eps t$ & $n_0=n$, $n_1=\eps n$\\
		Evolution & $d/dt\mapsto\dto+\eps\dti$ & $\En=\Eno(\I+\Dni)$\\
		Spectrum & $\mu_j\in\mathrm{i}\Rn$ & $\abs{\mu_j}=1$\\
		Leading order & $\cR e^{\cM t_0}\cc(t_1)$ & $\cR\cM^{n_0}\cc(n_1)$\\
		Slow evolution term in $\bh$ & $-\bB\dti\bwo$ & $-\eps^{-1}\bB\Dni\bwo$\\
		$\bB$, first order & $\bI$ & $\bA$\\
		$\bB$, second order & $\bmat{\bO&\bO\\2\bI&\bO}\bA$ & $\bmat{\bO&\bO\\\bI&\bO}(\bA^2-\bI)$\\
		Modal forcing & $e^{-\cM t_0}\cL^\top\bh$ & $\cM^{-(n_0+1)}\cL^\top\bh$\\
		$\rho^{(s)}_{k,\bj}$ & $\mu_{j_1}+\dots+\mu_{j_s}-\mu_k$ & $\mu_{j_1}\cdots\mu_{j_s}/\mu_k$\\
		Pure resonance & $\rho=0$ & $\rho=1$\\
		Detuning $\theta$ & $\rho=\eps\theta$ & $\rho=1+\eps\theta$\\
		Slow system & $\cD\,d\cc/dt_1=\cF$ & $\cD\,\Dni\cc=\eps\cM^{-1}\cF$\\
		\hline
	\end{tabular}
	\caption{Correspondence between the constructions for differential equations (\cref{sec:ode}) and difference equations (\cref{sec:de}).}
	\label{tab:correspondence}
\end{table}

\begin{remark}[$\ordeps$ correction]\label{rem:order_eps_correction}
	\Cref{thm:amplitude_ode,thm:amplitude_de} determine $\bwo$. Computing $\bwi$ requires, for each nonresonant term associated with $\nu$, a linear solve with $\nu\bI-\bA$ on the nonresonant subspace in the original coordinates. This is not pursued in this study.
\end{remark}
\section{The MTS algorithm on the master set}\label{sec:master_set}
This section constructs the master set from all eigenvalues of $\bA$, shows how initial data satisfy \cref{ass:initial_data}, and compares the computational cost with that of the full spectral form. The master set is not chosen in advance but is derived from the initially excited modes $\M_0$ and the threshold $\kappa$. Starting from $\M_0$, an iterative procedure adds every mode that is reached through resonant interactions. Modes outside $\M$ are initially unexcited to leading order and are not resonantly forced by the retained modes. If every mode interacts, $\M=\{1,\dots,d\}$ and the full spectral form is recovered (\cref{cor:full_spectral_ode,cor:full_spectral_de}).
\subsection{Construction of the master set}\label{sec:master_set_construction}
The master set is determined by the initially excited modes and resonant modal interactions. Initially, it consists of the excited modes and is successively enlarged by adding initially unexcited modes that can be excited through these interactions. The iteration stops when no new modes are added ($\M_{i+1}=\M_i$). Since the spectral test compares only combinations of eigenvalues, the procedure requires only the full spectrum and the polynomial degrees present in the nonlinearity. 
\begin{definition}[Construction of the master set]\label{def:master_set_construction}
	Let $\mathcal{M}_0$ contain the initially excited modes. Let $\Rs_m^{(s)}(\mathcal{M}_i)$ contain the input tuples $\bj\in\mathcal{M}_i^s$ satisfying
	\eqn{\abs{\mu_{j_1}+\dots+\mu_{j_s}-\mu_m}\leq\kappa\eps,\qquad\text{respectively}\qquad \abs{\mu_{j_1}\cdots\mu_{j_s}-\mu_m}\leq\kappa\eps,\label{master_set_test}}
	for differential, respectively difference, equations. For $i=0,1,\dots$, define
	\eqn{\mathcal{M}_{i+1}=\mathcal{M}_i\cup\qty{m\in\{1,\dots,d\}\setminus\mathcal{M}_i:\exists s\in\mathcal{Q},\ \Rs_m^{(s)}(\mathcal{M}_i)\neq\emptyset}.\label{master_set_update}}
	The master set is $\mathcal{M}:=\mathcal{M}_i$ at the first stage where $\mathcal{M}_{i+1}=\mathcal{M}_i$.
\end{definition}
The full spectral index set is $\{1,\dots,d\}$. Each $s\in\mathcal{Q}$ gives the number of indices in an input tuple. For the Rayleigh nonlinearity, $\mathcal{Q}=\{1,3\}$. 
\begin{algorithm}[htbp]
	\caption{Construction of the master set}
	\label{alg:master_set}
	\begin{algorithmic}[1]
		\Require Eigenvalues $\mu_1,\ldots,\mu_d$, initial set $\M_0$,
		set of degrees $\mathcal{Q}$, and threshold $\kappa\eps$.
		\Ensure Master set $\M$.
		\State $i\gets 0$
		\Repeat
		\State $\M_{i+1}\gets\M_i$
		\ForAll{$s\in\mathcal{Q}$}
		\ForAll{new tuples $\bj\in\M_i^s$}
		\State Add to $\M_{i+1}$ every $m\in\{1,\ldots,d\}\setminus\M_i$
		satisfying \eqref{master_set_test} for $\bj$.
		\EndFor
		\EndFor
		\State $i\gets i+1$
		\Until{$\M_i=\M_{i-1}$}
		\State $\M\gets\M_i$
	\end{algorithmic}
\end{algorithm}
The spectral test identifies candidate interactions, and their coefficients are evaluated afterwards. The Klein-Gordon example in \cref{sec:app_kg} illustrates this construction.
At fixed $\eps$, the choice of $\kappa$ involves a trade-off. A larger $\kappa$ can admit modes whose contribution is small and enlarges the slow system. A smaller $\kappa$ can exclude detuned interactions that appreciably influence the response.
\begin{proposition}[No resonant excitation outside the master set]\label{prop:master_set_admissible}
	The master set of \cref{def:master_set_construction} satisfies \eqref{admissibility}, respectively \eqref{admissibility_de}, and is contained in every set satisfying the same condition and containing $\mathcal{M}_0$.
\end{proposition}
\begin{proof}
	When the construction stops, every residual in \eqref{master_set_test} with $m\notin\mathcal{M}$, $s\in\mathcal{Q}$ and $\bj\in\mathcal{M}^s$ exceeds $\kappa\eps$. By \cref{ass:gap}, it is therefore at least $\gamma$, which gives \eqref{admissibility}, respectively \eqref{admissibility_de}. Let $\mathcal{M}'\supseteq\mathcal{M}_0$ satisfy this condition and assume $\mathcal{M}_i\subseteq\mathcal{M}'$. If $m$ is added to $\mathcal{M}_{i+1}$ with $s\in\mathcal{Q}$ and $\bj\in\mathcal{M}_i^s\subseteq\mathcal{M}'^s$, then $m\in\mathcal{M}'$, since otherwise $\mathcal{M}'$ violates this condition. By induction, $\mathcal{M}\subseteq\mathcal{M}'$.
\end{proof}
\begin{remark}[Cost of the construction]\label{rem:construction_cost}
	The eigenvalues lie on $\mathrm{i}\Rn$, respectively on the unit circle, and are sorted once by imaginary part, respectively argument, at cost $\order{d\log d}$. Each combination $\mu_{j_1}+\dots+\mu_{j_s}$, respectively $\mu_{j_1}\cdots\mu_{j_s}$, is then located among the sorted eigenvalues by binary search, at cost $\order{\log d}$, plus the cost of listing the matches. In later passes, only combinations containing a newly added mode are tested. For a bounded number of matches per combination, the construction costs $\order{\abs{\mathcal{M}}^r\log d+d\log d}$, compared with $\order{d^r\log d}$ for a search over the interactions on $\{1,\dots,d\}$ with the same sorting.
\end{remark}

\subsection{Initial data}\label{sec:master_set_initial}
The initial data are prescribed on the modes of $\mathcal{M}_0$,
\eqn{\bw(0)=\sum_{k\in\mathcal{M}_0}c_k(0)\,\br_k+\ordeps.\label{initial_data}}
Since $\mathcal{M}\supseteq\mathcal{M}_0$, this gives \cref{ass:initial_data} and $\cc(0)=\cL^\top\bw(0)+\ordeps$. This is the situation of single-mode excitation, as in the computation of backbone curves (\cref{sec:app_network}).
\begin{remark}[Initial-data check]\label{rem:initial_data_check}
	For initial data in physical coordinates, check \cref{ass:initial_data}. If $\norm{\bw(0)-\cR\cL^\top\bw(0)}$ is not $\ordeps$, enlarge $\mathcal{M}_0$.
\end{remark}
\subsection{Computational procedure}\label{sec:mts_pseudocode}
We collect the continuous and discrete constructions in
\cref{alg:mts} using the following choices and assumptions.
\begin{itemize}
	\item Retained modes: use $\M$ from \cref{alg:master_set}, or take
	$\M=\{1,\ldots,d\}$ for the full spectral formulation.
	
	\item Resonant interactions: use $\Rs=\Ps\cup\Ds$ as defined in
	\cref{def:classes_ode,def:classes_de}. In continuous time,
	exact resonance corresponds to $\rho^{(s)}_{k,\bj}=0$ and
	detuned resonance to $0<|\rho^{(s)}_{k,\bj}|\leq\kappa\eps$.
	In discrete time, the corresponding conditions are
	$\rho^{(s)}_{k,\bj}=1$ and
	$0<|\rho^{(s)}_{k,\bj}-1|\leq\kappa\eps$.
	Set $\theta^{(s)}_{k,\bj}=0$ for exact resonances.
	
	\item Spectral gap and initial data: assume \cref{ass:gap} and
	take initial data supported on $\M_0$ to leading order,
	as in \cref{initial_data}.
	
	\item Discrete stencils: use the leading-order multilinear maps
	of \cref{sec:de_expansion}.
\end{itemize}

\begin{algorithm}[htbp]
	\caption{MTS approximation on the retained set $\M$}
	\label{alg:mts}
	\begin{algorithmic}[1]
		\Require Continuous or discrete system with linear operator $\bA$, 
		multilinear maps $\bg_1,\ldots,\bg_r$, retained set $\M$,
		parameters $\eps,\kappa$, initial state $\bw(0)$ satisfying
		\cref{ass:initial_data}, and slow-time horizon $T$. 
		\Ensure Slow amplitude equations and leading-order reconstruction.
		
		\State Compute the eigenpairs of $\bA$ on $\M$ and form
		$\cR,\cL,\cM$ with $\cL^\top\cR=\bI$.
		\State Initialize $\cc(0)=\cL^\top\bw(0)$.
		
		\ForAll{$k\in\M$}
		\State Initialize $F_k=0$.
		\ForAll{$s\in\{1,\ldots,r\}$ with $\bg_s\not\equiv0$}
		\ForAll{ordered tuples $\bj=(j_1,\ldots,j_s)\in\M^s$}
		\If{$(k,s,\bj)\in\Rs$}
		\State Compute $\Ts_{k,\bj}
		=\bl_k^\top\bg_s(\br_{j_1},\ldots,\br_{j_s})$.
		\State Add to $F_k$
		$\begin{cases}
			\Ts_{k,\bj}e^{\theta^{(s)}_{k,\bj}t_1}c_{j_1}\cdots c_{j_s}, & \text{(Continuous)}\\
			\Ts_{k,\bj}e^{\theta^{(s)}_{k,\bj}n_1}c_{j_1}\cdots c_{j_s}. & \text{(Discrete)}
		\end{cases}$
		\EndIf
		\EndFor
		\EndFor
		\EndFor
		
		\State Set $\cF=(F_k)_{k\in\M}$.
						\State Solve
		$\begin{cases}
			d\cc/dt_1=\cF(\cc,t_1), \quad 0\leq t_1\leq T, & \text{(Continuous)}\\
			\cc(n_1+\eps)=\cc(n_1)+\eps\cM^{-1}\cF(\cc(n_1),n_1), \quad n_1\in\{0,\eps,\ldots,T-\eps\}, & \text{(Discrete)}
		\end{cases}$
		\State Reconstruct
		$\begin{cases}
			\bwo(t,\eps t)=\cR e^{\cM t}\cc(\eps t), & \text{(Continuous)}\\
			\bwo(n,\eps n)=\cR\cM^n\cc(\eps n). & \text{(Discrete)}
		\end{cases}$
	\end{algorithmic}
\end{algorithm}
\subsection{Computational cost}\label{sec:master_set_cost}
\begin{remark}[Symmetry]\label{rem:symmetry}
		Since $\bg_s$ is symmetric (\cref{ass:multilinear}), permuting $\bj$ changes neither $\Ts_{k,\bj}$ nor $\rho^{(s)}_{k,\bj}$. Each unordered tuple is therefore evaluated once and counted with its number of permutations, which reduces the evaluations of $\bg_s$ from $\abs{\mathcal{M}}^s$ to $\binom{\abs{\mathcal{M}}+s-1}{s}$.
\end{remark}
\Cref{tab:cost} compares the full spectral form with the master-set form.
\begin{table}[H]
	\centering
	\small
	\renewcommand{\arraystretch}{1.35}
	\begin{tabular}{lll}
		\hline
		& Full spectral form & Master-set form\\
		\hline
		Eigenvalues & all $d$ & all $d$\\
		Eigenvectors & all $d$ ($\bR$, $\bL$) & $\abs{\mathcal{M}}$ pairs ($\cR$, $\cL$)\\
		Generalized eigenpairs & all $N$ & those of the modes in $\mathcal{M}$\\
		Search & $\order{d^r\log d}$ & $\order{\abs{\mathcal{M}}^r\log d+d\log d}$\\
		Evaluations of $\bg_s$ & at most $\binom{d+s-1}{s}$ & at most $\binom{\abs{\mathcal{M}}+s-1}{s}$\\
		Slow system & dimension $d$ & dimension $\abs{\mathcal{M}}$\\
		\hline
	\end{tabular}
	\caption{Cost of the full spectral form and the master-set form. Search: over the interactions on $\{1,\dots,d\}$, respectively construction of $\mathcal{M}$, both with the sorting and bounded-match assumption of \cref{rem:construction_cost}. Generalized eigenpairs: second-order systems.}
	\label{tab:cost}
\end{table}
The reduction in modal calculations depends on $\abs{\mathcal{M}}/d$. Both forms require the full spectrum, whose computation costs $\order{d^3}$ for a dense $\bA$.

\begin{remark}[Truncated spectrum]\label{rem:truncated_spectrum}
	The construction uses all eigenvalues of $\bA$. Restricting the eigenvalue computation itself to part of the spectrum is a model-reduction question and is not pursued in this study.
\end{remark}
\section{Applications}\label{sec:applications}
We illustrate the framework on the Rayleigh oscillator (\cref{sec:app_rayleigh}), a discretized Klein-Gordon equation with Rayleigh nonlinearity (\cref{sec:app_kg}) and a power network on an L-shaped lattice (\cref{sec:app_network}). The first two have closed-form eigenpairs, whereas those of the network are available only numerically. The Rayleigh oscillator is two-dimensional, so its master set is trivial, while the other two have nontrivial master sets. Each application is self-contained, and symbols introduced in a subsection are local to it.
\subsection{Rayleigh oscillator}\label{sec:app_rayleigh}
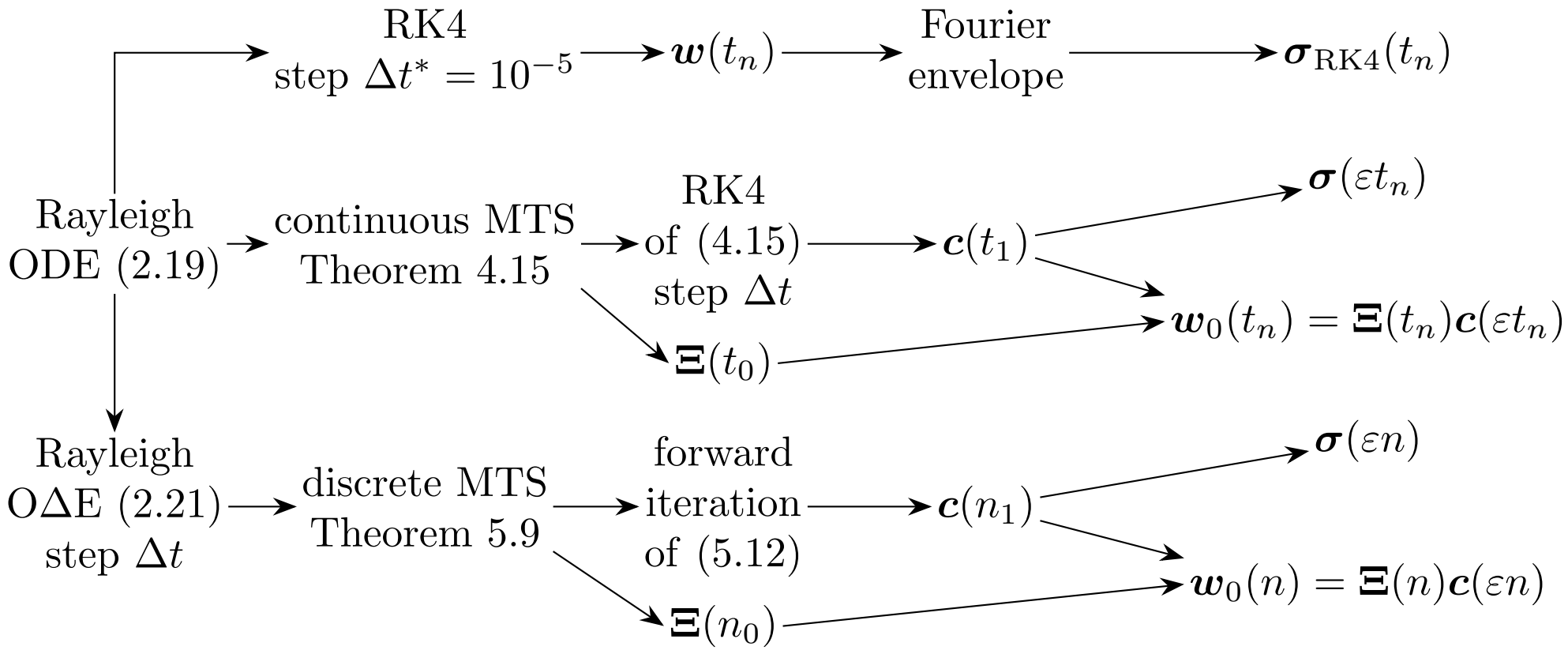
\begin{figure}[H]
	\centering
	\begin{tikzpicture}[
		lbl/.style={align=center,font=\small,inner sep=1pt},
		res/.style={align=center,font=\small,inner sep=1pt},
		>={Stealth[length=2mm]}
		]
		\def\xA{0}
		\def\gapAB{2.6}
		\def\gapBC{2.5}
		\def\gapCD{2.2}
		\def\gapDE{3.2}
		
		\pgfmathsetmacro{\xB}{\xA+\gapAB}
		\pgfmathsetmacro{\xC}{\xB+\gapBC}
		\pgfmathsetmacro{\xD}{\xC+\gapCD}
		\pgfmathsetmacro{\xE}{\xD+\gapDE}
		
		\def\yTop{1.6}
		\def\yMid{0}
		\def\yBot{-2.2}
		
		\node[lbl] (ode) at (\xA,\yMid)
		{Rayleigh\\ODE \eqref{rayleigh_ode}};
		\node[lbl] (odte) at (\xA,\yBot)
		{Rayleigh\\\ode\ \eqref{rayleigh_odte}\\step $\Dt$};
		
		\node[lbl] (rk4ref) at (\xB,\yTop)
		{RK4\\step $\Dt^{*}=10^{-5}$};
		\node[lbl] (cmts) at (\xB,\yMid)
		{continuous MTS\\\cref{rayleigh_example_ode}};
		\node[lbl] (dmts) at (\xB,\yBot)
		{discrete MTS\\\cref{rayleigh_example_de}};
		
		\node[lbl] (wref) at (\xC,\yTop) {$\bw(t_n)$};
		\node[lbl] (rk4con) at (\xC,\yMid)
		{RK4 \\of \eqref{amplitude_equations_ode}\\step $\Dt$};
		\node[lbl] (iter) at (\xC,\yBot)
		{forward\\iteration\\of \eqref{amplitude_equations_de}};
		\node[lbl] (xicon) at (\xC,-1)
		{$\bXi(t_0)$};
		\node[lbl] (xidis) at (\xC,-3.2)
		{$\bXi(n_0)$};
		
		\node[lbl] (env) at (\xD,\yTop)
		{Fourier\\envelope};
		\node[lbl] (mcon) at (\xD,\yMid) {$\bc(t_1)$};
		\node[lbl] (mdis) at (\xD,\yBot) {$\bc(n_1)$};
		
		\node[lbl] (wcon) at (\xE,-0.65)
		{$\bwo(t_n)=\bXi(t_n)\bc(\eps t_n)$};
		\node[lbl] (wdis) at (\xE,-2.85)
		{$\bwo(n)=\bXi(n)\bc(\eps n)$};
		\node[res] (sref) at (\xE,\yTop)
		{$\bs \sigma_{\mathrm{RK4}}(t_n)$};
		\node[res] (scon) at (\xE,0.55)
		{$\bs \sigma(\eps t_n)$};
		\node[res] (sdis) at (\xE,-1.65)
		{$\bs \sigma(\eps n)$};
		
		\draw[->] (ode.north) |- (rk4ref);
		\draw[->] (rk4ref) -- (wref);
		\draw[->] (wref) -- (env);
		\draw[->] (env) -- (sref);
		
		\draw[->] (ode) -- (cmts);
		\draw[->] (cmts) -- (rk4con);
		\draw[->] (cmts.south east) -- (xicon.west);
		\draw[->] (rk4con) -- (mcon);
		\draw[->] (xicon.east) -- (wcon.west);
		\draw[->] (mcon) -- (wcon.north west);
		\draw[->] (mcon) -- (scon);
		
		\draw[->] (ode.south) -- (odte);
		\draw[->] (odte) -- (dmts);
		\draw[->] (dmts) -- (iter);
		\draw[->] (dmts.south east) -- (xidis.west);
		\draw[->] (iter) -- (mdis);
		\draw[->] (xidis.east) -- (wdis.west);
		\draw[->] (mdis) -- (wdis.north west);
		\draw[->] (mdis) -- (sdis);
	\end{tikzpicture}
	\caption{Computational routes for the Rayleigh oscillator.}
	\label{fig:rayleigh_computations}
\end{figure}

We compare the continuous and discrete MTS approximations of the Rayleigh oscillator with RK4 integration of \eqref{rayleigh_ode}. Their amplitude equations (\cref{rayleigh_example_ode,rayleigh_example_de}) agree with classical MTS (\cref{app:classical_continuous,app:classical_discrete}). \Cref{fig:rayleigh_computations} shows the three computational routes.
The reference amplitude $\sigma_{\mathrm{RK4}}$ is the Fourier envelope of the solution of \eqref{rayleigh_ode}, integrated with RK4 using the finer step $\Dt^{*}=10^{-5}$. The continuous MTS amplitude equation is integrated with RK4 using step $\Dt$, while the discrete MTS amplitude equation is advanced by an explicit iteration, although the original scheme is implicit.

The initial data are
\eqn{({\sigma}(0),\beta(0))\in\qty{(0.1,\pi/4),(0.5,\pi/4),(1,\pi/4),(1.5,\pi/4)},\nonumber}
with $c_1(0)=\tfrac12{\sigma}(0)e^{\mathrm{i}\beta(0)}$, $c_2(0)=\overline{c_1(0)}$ and ${\sigma}=2\abs{c_1}$, and $\eps=0.01$, $\Dt=0.01$.

\begin{figure}[H]
	\centering
\begin{tikzpicture}
	\begin{axis}[
		width=0.6\textwidth,
		height=0.4\textwidth,
		xlabel={$t_n$},
		xlabel style={yshift=0mm},
		ylabel={${\sigma}(\eps n)$},
		ylabel style={
			rotate=-90, 
			at={(axis description cs:0.00,0.92)},
			anchor=south west,
		},
		xmin=0,
		xmax=800,
		ymin=0,
		ymax=1.7,
		ytick={0,0.5,0.63662,1,1.5},
		yticklabels={$0$,$0.5$,${2}/{\pi}$,$1$,$1.5$},
		grid=both,
		axis background/.style={fill=white},
		line width=1pt,
		]
		
		\addplot[line width=1.4pt,color=orange,line join=round]
		table [x index=0,y index=1]{figures/rayleigh_ode/Rayleigh_ode_amp_1.dat};
		\label{r_1_ODE}
		\addplot[line width=1.6pt,color=black,dashed,line join=round]
		table [x index=0,y index=1]{figures/rayleigh_ode/Rayleigh_ode_RK4_u_1.dat};
		\addplot[line width=1.2pt,color=yellow,line join=round]
		table [x index=0,y index=1]{figures/rayleigh_ode/Rayleigh_ode_amp_2.dat};
		\label{r_2_ODE}	
		\addplot[line width=1.6pt,color=black,dashed,line join=round]
		table [x index=0,y index=1]{figures/rayleigh_ode/Rayleigh_ode_RK4_u_2.dat};
		\addplot[line width=1.2pt,color=teal,line join=round]
		table [x index=0,y index=1]{figures/rayleigh_ode/Rayleigh_ode_amp_3.dat};
		\label{r_3_ODE}
		\addplot[line width=1.6pt,color=black,dashed,line join=round]
		table [x index=0,y index=1]{figures/rayleigh_ode/Rayleigh_ode_RK4_u_3.dat};
		\addplot[line width=1.2pt,color=blue,line join=round]
		table [x index=0,y index=1]{figures/rayleigh_ode/Rayleigh_ode_amp_4.dat};
		\label{r_4_ODE}
		\addplot[line width=1.6pt,color=black,dashed,line join=round]
		table [x index=0,y index=1]{figures/rayleigh_ode/Rayleigh_ode_RK4_u_4.dat};
		\label{RK4_ODE}
	\end{axis}
\end{tikzpicture}
\caption{Slow amplitude ${\sigma}(n_1)$ for initial amplitudes $0.1$ \ref{r_1_ODE}, $0.5$ \ref{r_2_ODE}, $1$ \ref{r_3_ODE}, and $1.5$ \ref{r_4_ODE}, with $\beta(0)=\pi/4$ in each case. The solid curves show the discrete MTS approximation (\cref{rayleigh_example_de}), and the black dashed curves \ref{RK4_ODE} show the Fourier envelopes of the full-ODE RK4 reference ($\Dt^{*}=10^{-5}$).
}
\label{fig:rayleigh_amplitude_evolution_odte}
\end{figure}
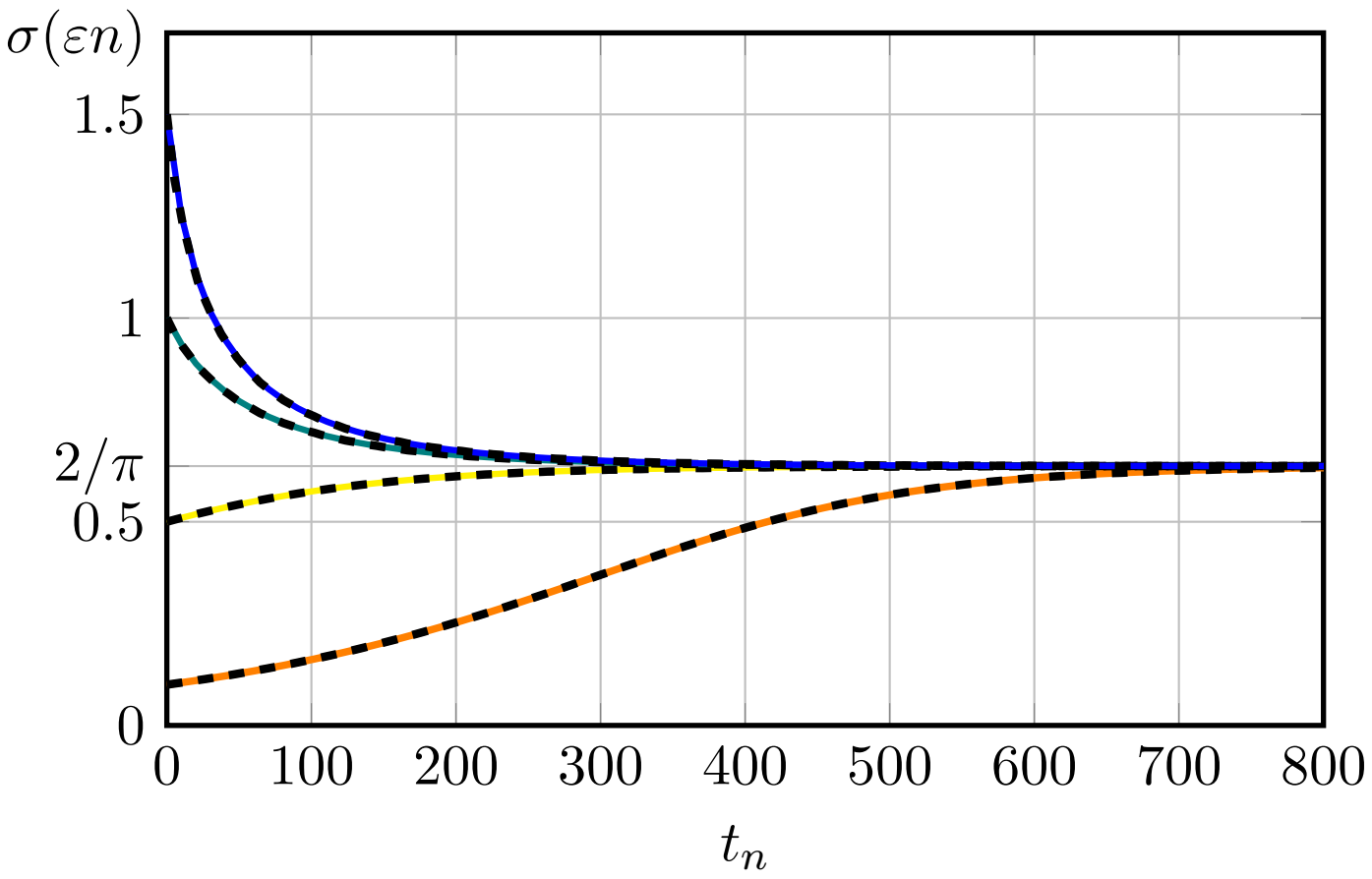

\Cref{fig:rayleigh_amplitude_evolution_odte} compares the discrete MTS amplitudes with $\sigma_{\mathrm{RK4}}$. The curves approach the stable MTS amplitude $2\Dt/\sin(\wom\Dt)\approx2/\pi$. The MTS phase remains constant and is therefore not shown.

\begin{figure}[H]
	\centering
	\begin{tikzpicture}[spy using outlines={rectangle,connect spies}]
		\begin{axis}[
			width=7cm,
			height=5cm,
			xlabel={$t_n$},
			ylabel={$u_0(n)$},
			ylabel style={rotate=-90},
			ytick={0,0.25,-0.25,0.63662,-0.63662},
			yticklabels={$0$,$0.25$,$-0.25$,${2}/{\pi}$,$-{2}/{\pi}$},
			xmin=0,
			xmax=800,
			ymin=-0.7,
			ymax=0.7,
			grid=both,
			clip=false
			]
			
			\addplot[orange,line width=0.1pt,line join=round,no marks]
			table[x index=0,y index=1,header=false]
			{figures/rayleigh_ode/Rayleigh_ode_u_1.dat};
			
			\coordinate (spypoint) at (axis cs:150,0);
			
			\coordinate (spyviewer) at (axis description cs:1.45,0.35);
			
			\spy[
			width=3cm,
			height=3cm,
			lens={xscale=50,yscale=2.5}
			] on (spypoint)
			in node[
			fill=white,
			draw
			] at (spyviewer);
			
		\end{axis}
	\end{tikzpicture}
	\caption{Reconstructed leading-order displacement $u_0(n)$ of the Rayleigh oscillator, with a magnified view of the fast oscillations.}
	\label{fig:rayleigh_reconstructed_state}
\end{figure}
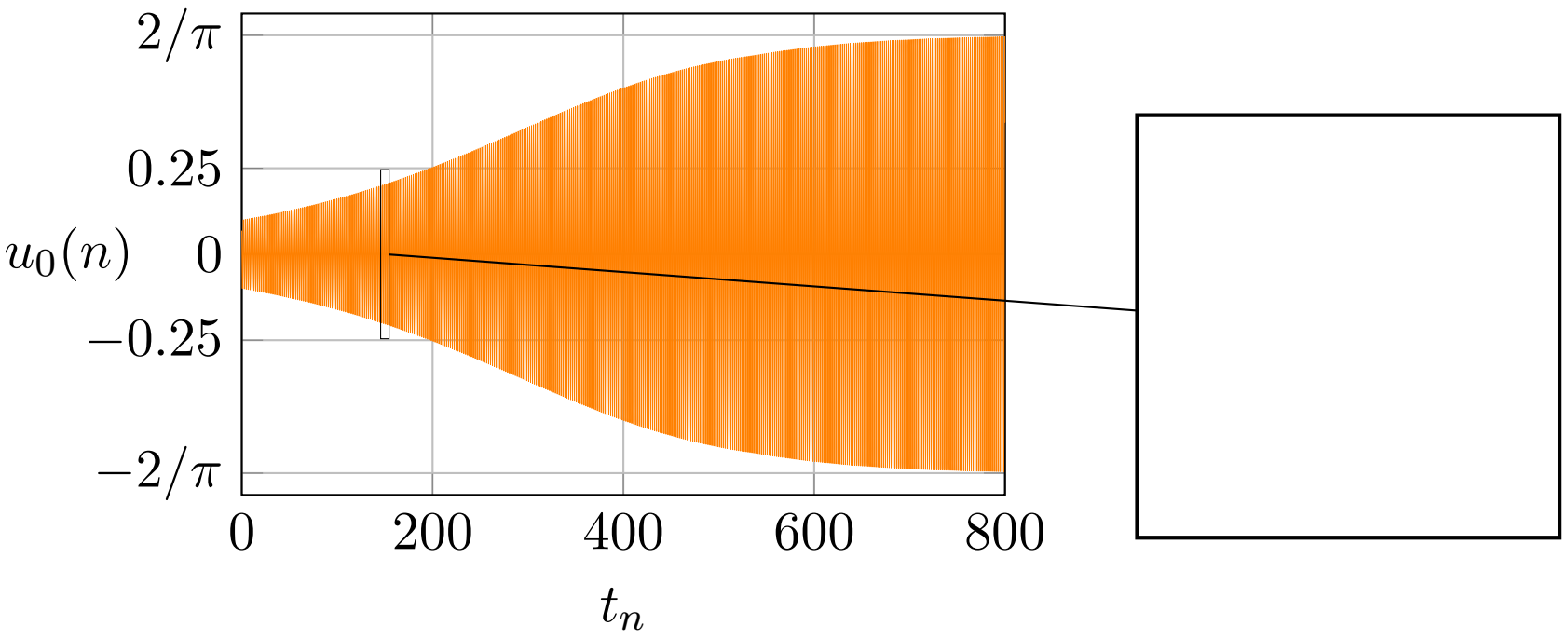

\begin{figure}[H]
	\centering
	\begin{tikzpicture}
		\begin{loglogaxis}[
			width=0.5\textwidth,height=0.3\textwidth,
			xlabel={$\Delta t$},
			ylabel={$E_{\max}$},
			ylabel style={rotate=-90,at={(axis description cs:0.02,0.96)},anchor=south west},
			grid=both,
			major grid style={line width=0.3pt,draw=gray!50},
			minor grid style={line width=0.2pt,draw=gray!20},
			axis background/.style={fill=white},
			axis line style={black!70},
			tick label style={font=\small},
			label style={font=\small},
			]
			
			\addplot[line width=0.7pt,color=blue,mark=*,mark size=1.2pt,mark options={solid},line join=round] table[x index=0,y index=1]{figures/rayleigh_ode/Rayleigh_cont_max_amp_difference.dat};
			\label{curve:rayleigh_cont_error}
			
			\addplot[line width=0.7pt,color=red,dashed,mark=square*,mark size=1.2pt,mark options={solid},line join=round] table[x index=0,y index=1]{figures/rayleigh_ode/Rayleigh_disc_max_amp_difference.dat};
			\label{curve:rayleigh_disc_error}
			
		\end{loglogaxis}
	\end{tikzpicture}
	\caption{Maximum amplitude difference $E_{\max}:=\max_{0\leq t_n\leq800}|{\sigma}_{\mathrm{MTS}}(t_n)-{\sigma}_{\mathrm{RK4}}(t_n)|$ for $({\sigma}(0),\beta(0))=(0.1,\pi/4)$, $\varepsilon=0.01$, and reference step $\Dt^{*}=10^{-5}$. Curves~\ref{curve:rayleigh_cont_error} and~\ref{curve:rayleigh_disc_error} correspond to the continuous (\cref{rayleigh_example_ode}) and discrete (\cref{rayleigh_example_de}) approximations, respectively.}
	\label{fig:rayleigh_max_amplitude_difference}
\end{figure}
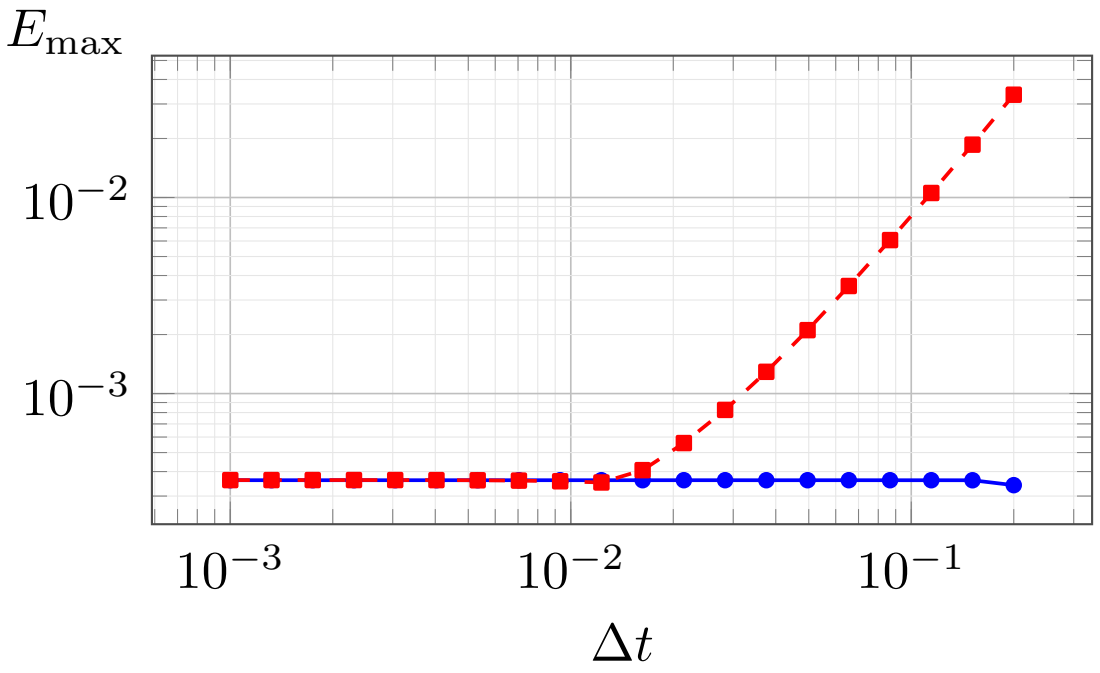

For $({\sigma}(0),\beta(0))=(0.1,\pi/4)$, \cref{fig:rayleigh_reconstructed_state} shows the reconstructed displacement $$u_0(n)=\be_1^\top\cR\cM^n\cc(\eps n),$$ obtained from \eqref{reconstruction_de}, with a magnified view of the fast oscillations.
\Cref{fig:rayleigh_max_amplitude_difference} shows the maximum amplitude differences as $\Dt$ varies, with $\Dt^{*}=10^{-5}$ fixed. The discrete result approaches the continuous MTS difference of about $3.6\times10^{-4}$ as $\Dt$ decreases, illustrating the continuous-discrete correspondence. The discrete comparison includes both the MTS and time-discretization errors.

\subsection{Klein-Gordon equation with weak Rayleigh nonlinearity}\label{sec:app_kg}
This example applies the fully discrete framework to a spatially discretized partial differential equation, $d=2N$, with the Rayleigh nonlinearity of \cref{sec:app_rayleigh}. We consider
\eqn{\dt^2u-\dx^2u+u=\eps\qty(\dt u-\tfrac{1}{3}(\dt u)^3),\qquad u(0,t)=u(1,t)=0,\label{kg_pde}}
with initial displacement $u(x,0)$ and velocity $\dt u(x,0)$ known. Related weakly nonlinear Klein-Gordon problems have been studied with asymptotic methods, see, for example, \cite{kellerAsymptoticSolutionsInitial1970}.

On the grids $\Dx=1/(N+1)$, $x_i=i\Dx$, $i=1,\dots,N$, and $t_n=n\Dt$, with $u(i,n):=u(x_i,t_n)$, centered differences in space and time give
\seqn{\tfrac{u(i,n+1)-2u(i,n)+u(i,n-1)}{(\Dt)^2}-\tfrac{u(i+1,n)-2u(i,n)+u(i-1,n)}{\Dx^2}+u(i,n)\\
	=\eps\qty(\tfrac{u(i,n+1)-u(i,n-1)}{2\Dt}-\tfrac{1}{3}\qty(\tfrac{u(i,n+1)-u(i,n-1)}{2\Dt})^3),\label{discretized_pde_rayleigh}}
for $i=1,\dots,N$, with $u(0,n)=u(N+1,n)=0$. Defining $\bu(n):=\bmat{u(1,n)&\dots&u(N,n)}^\top\in\Rn^N$, $\bG=\bI$ and
${\bK:=\tfrac{1}{\Dx^2}\operatorname{tridiag}(-1,2,-1)+\bI,}$
and after shifting the time index by one, \eqref{discretized_pde_rayleigh} has the form \eqref{general_form_secon_ord_difference_eq},
\eqn{\tfrac{\Dn^2\bu(n)}{(\Dt)^2}+\bK\En\bu(n)=\eps\qty(\tfrac{\qty(\Dn^2+2\Dn)\bu(n)}{2\Dt}-\tfrac{1}{3}\qty(\tfrac{\qty(\Dn^2+2\Dn)\bu(n)}{2\Dt})^{\circ3}).\label{initial_form_discrete_eqn}}
This system has been studied with classical MTS in \cite{korogluMultipleScalesPerturbation2026}.
The generalized eigenvalues and orthonormal eigenvectors are available in closed form,
\eqn{\lm_j=\tfrac{4}{\Dx^2}\sin^2\qty(\tfrac{j\pi\Dx}{2})+1,\qquad (\bphi_j)_i=\sqrt{2\Dx}\sin(j\pi x_i),\qquad \bphi_j^\top\bphi_k=\delta_{jk},\label{kg_eigenpairs}}
for $i,j,k=1,\dots,N$. The first-order form is \eqref{second_order_first_order_de_perturbed} with $d=2N$, and $\bB$ is given by \eqref{B_de_second_order}. As in \cref{rayleigh_example_de}, the centered velocity is expressed at leading order through $\bC:=\tfrac{1}{2\Dt}\bmat{\bO&\bO\\\bI&\bO}(\bA^2-\bI)$ (\cref{rem:stencil,app:discretisation}), so that \cref{ass:multilinear} holds with
\eqn{\bg_1(\bx)=(\Dt)^2\bC\bx,\qquad \bg_3(\bx,\by,\bz)=-\tfrac{(\Dt)^2}{3}\qty(\bC\bx)\circ\qty(\bC\by)\circ\qty(\bC\bz),}
and only the degrees $s\in\{1,3\}$ occur. 

\begin{figure}[H]
	\centering
	\begin{tikzpicture}
		\begin{axis}[
			width=0.8\textwidth,
			height=0.4\textwidth,
			xlabel={$t$},
			ylabel={$\sigma_m(t)$},
			ylabel style={
				rotate=-90,
				at={(axis description cs:0.01,0.96)},
				anchor=south west
			},
			xmin=0,
			xmax=5000,
			ymin=0,
			grid=both,
			axis background/.style={fill=white},
			line width=1pt
			]
			\def\ICid{8}
			\edef\MTSfile{figures/klein_gordon_mts/8_modes_mts_data_150_\ICid.dat}
			\edef\CDfile{figures/direct_solver/9_modes_CD_data_300_\ICid.dat}
			\addplot[line width=1.2pt,color=red!50!black,line join=round] table [x index=0,y index=1]{\MTSfile}; \label{r_1}
			\addplot[line width=1.2pt,color=red,line join=round] table [x index=0,y index=2]{\MTSfile}; \label{r_2}
			\addplot[line width=1.2pt,color=orange,line join=round] table [x index=0,y index=3]{\MTSfile}; \label{r_3}
			\addplot[line width=1.2pt,color=yellow,line join=round] table [x index=0,y index=4]{\MTSfile}; \label{r_4}
			\addplot[line width=1.2pt,color=green!60!black,line join=round] table [x index=0,y index=5]{\MTSfile}; \label{r_5}
			\addplot[line width=1.2pt,color=cyan,line join=round] table [x index=0,y index=6]{\MTSfile}; \label{r_6}
			\addplot[line width=1.2pt,color=blue,line join=round] table [x index=0,y index=7]{\MTSfile}; \label{r_8}
			\addplot[line width=1.2pt,color=violet,line join=round] table [x index=0,y index=8]{\MTSfile}; \label{r_9}
			
			\addplot[line width=1pt,color=black,dashed,line join=round] table [x index=0,y index=1]{\CDfile}; \label{DC_r_i}
			\addplot[line width=1pt,color=black,dashed,line join=round] table [x index=0,y index=2]{\CDfile};
			\addplot[line width=1pt,color=black,dashed,line join=round] table [x index=0,y index=3]{\CDfile};
			\addplot[line width=1pt,color=black,dashed,line join=round] table [x index=0,y index=4]{\CDfile};
			\addplot[line width=1pt,color=black,dashed,line join=round] table [x index=0,y index=5]{\CDfile};
			\addplot[line width=1pt,color=black,dashed,line join=round] table [x index=0,y index=6]{\CDfile};
			\addplot[line width=1pt,color=black,dashed,line join=round] table [x index=0,y index=8]{\CDfile};
			\addplot[line width=1pt,color=black,dashed,line join=round] table [x index=0,y index=9]{\CDfile};
		\end{axis}
	\end{tikzpicture}
	\caption{Modal amplitude evolution for initial data exciting the
		first three spatial modes. Colored solid curves: $\sigma_1$ \ref{r_1}, $\sigma_2$ \ref{r_2}, $\sigma_3$ \ref{r_3}, $\sigma_4$ \ref{r_4}, $\sigma_5$ \ref{r_5}, $\sigma_6$ \ref{r_6}, $\sigma_8$ \ref{r_8}, and $\sigma_9$ \ref{r_9} show the MTS
		approximation, and black dashed curves \ref{DC_r_i} show direct integration of
		\eqref{initial_form_discrete_eqn}.}
	\label{fig:kg_three_modes}
\end{figure}
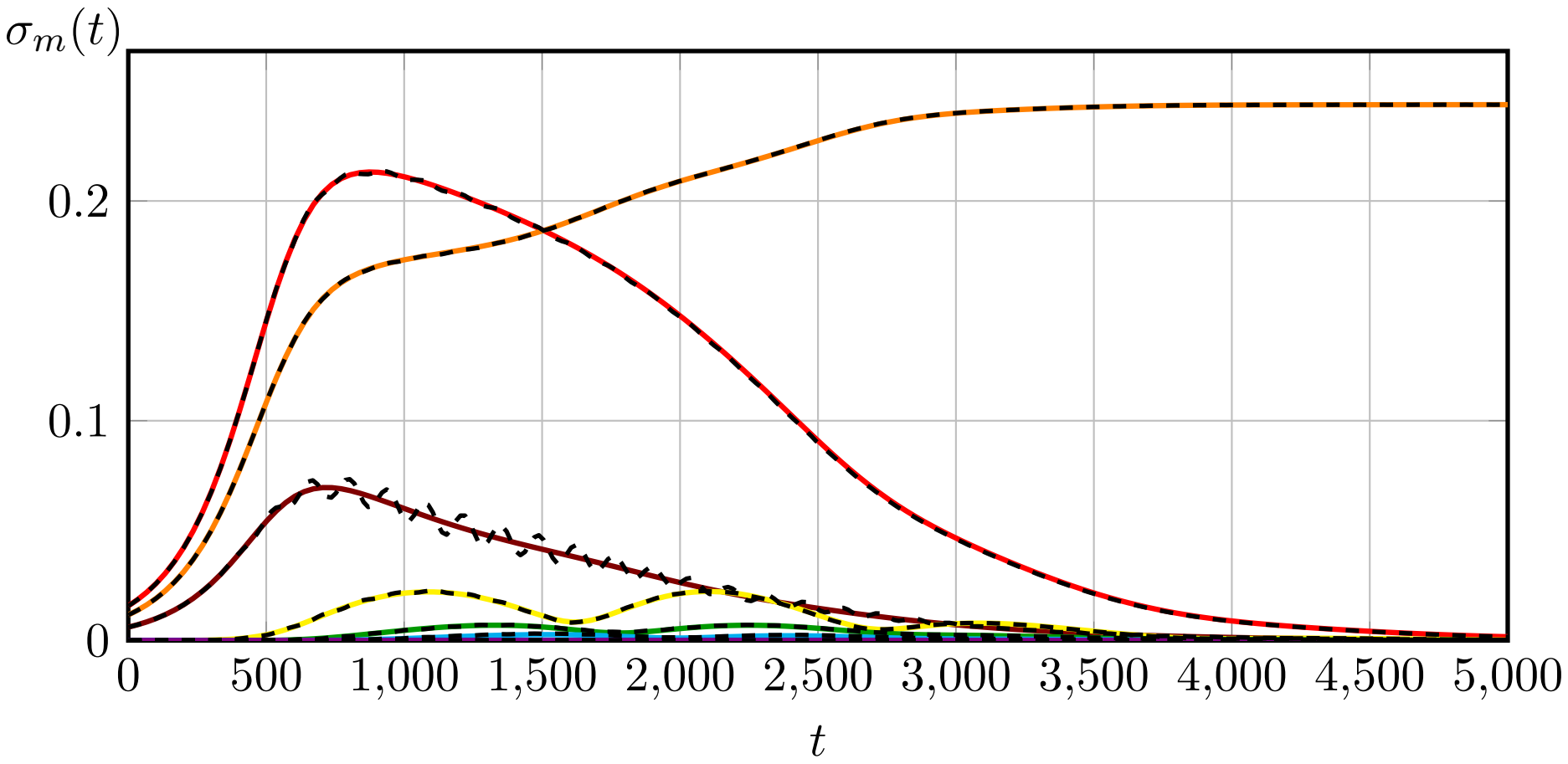

The parameters are $\Dx=0.02$, $\Dt=0.01$, $\eps=0.01$, $\kappa=0.01$. These spatial and temporal step sizes satisfy $0<\lm_j(\Dt)^2<4$, so that \cref{ass_A_spectrum} holds by \cref{prop:eigenpairs_de}. The reference solution is obtained by direct integration of \cref{initial_form_discrete_eqn}.
The dashed envelopes (\ref{DC_r_i}) are the modal amplitudes $\sigma_m(n)=2\abs{\bl_m^\top\bw(n)}$ of the directly integrated solution $\bw(n)=\bmat{\bu(n)&\bu(n+1)}^\top$. Since $\abs{\mu_m}=1$, the modulus removes the fast factor $\mu_m^n$.

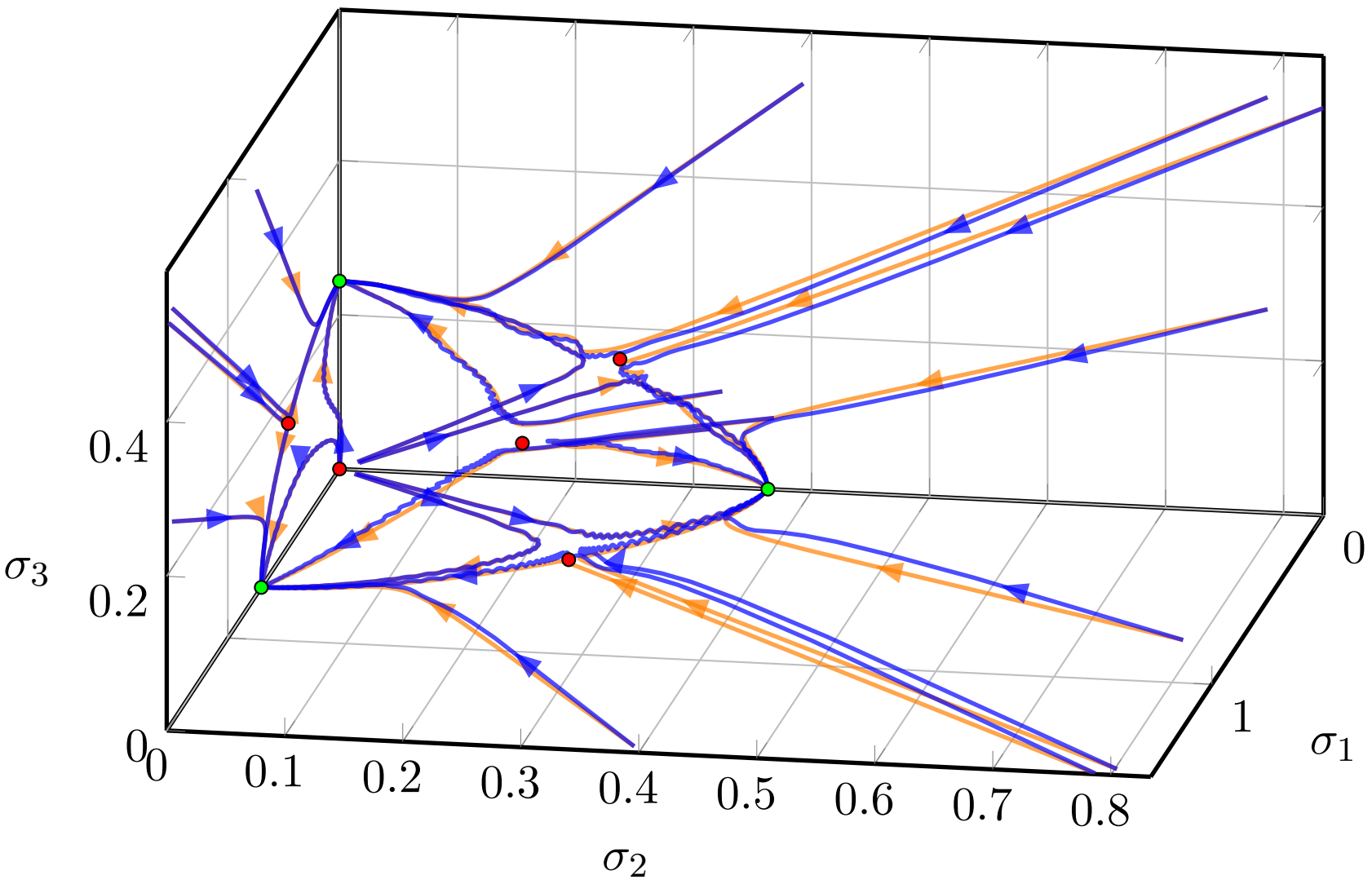
\begin{figure}[H]
	\centering
	\begin{tikzpicture}
		\begin{axis}[
			width=0.7\textwidth,
			height=0.5\textwidth,
			xlabel={$\sigma_1$},
			ylabel={$\sigma_2$},
			zlabel={$\sigma_3$},
			zlabel style={rotate=-90,},
			view={100}{30},
			xmin=0,
			ymin=0,
			zmin=0,
			grid=both,
			axis background/.style={fill=white},
			line width=1pt
			]
			\addplot3[only marks,mark=*,mark size=1.5pt,mark options={fill=red,draw=black,line width=0.4pt,}]
			coordinates {(0,0,0)};
			\addplot3[only marks,mark=*,mark size=1.5pt,mark options={fill=red,draw=black,line width=0.4pt,}]
			coordinates {({4/(sqrt(7) * sqrt(1+pi^2))},{4/(sqrt(7) * sqrt(1+pi^2*4))},0)};
			\addplot3[only marks,mark=*,mark size=1.5pt,mark options={fill=red,draw=black,line width=0.4pt,}]
			coordinates {({4/(sqrt(7) * sqrt(1+pi^2))},0,{4/(sqrt(7) * sqrt(1+pi^2*9))})};
			\addplot3[only marks,mark=*,mark size=1.5pt,mark options={fill=red,draw=black,line width=0.4pt,}]
			coordinates {(0,{4/(sqrt(7) * sqrt(1+pi^2*4))},{4/(sqrt(7) * sqrt(1+pi^2*9))})};
			
			
			\pgfplotsinvokeforeach{1,2,3,7,8,9}{
				\addplot3[line width=1pt,color=orange,line join=round,opacity=0.7,phase arrow=0.8,]
				table [x index=1,y index=2,z index=3]
				{figures/klein_gordon_mts/8_modes_mts_data_150_#1.dat};
			}\label{mts_curve}
			
			\addplot3[only marks,mark=*,mark size=1.5pt,mark options={fill=red,draw=black,line width=0.4pt,}]
			coordinates {({4/(sqrt(11) * sqrt(1+pi^2))},{4/(sqrt(11) * sqrt(1+pi^2 *4))},{4/(sqrt(11) * sqrt(1+pi^2*9))})};\label{unstable_eqb}

			\pgfplotsinvokeforeach{16,...,30}{
				\addplot3[line width=1pt,color=orange,line join=round,opacity=0.7,phase arrow=0.6]
				table [x index=1,y index=2,z index=3]
				{figures/klein_gordon_mts/8_modes_mts_data_150_#1.dat};
			}
			\pgfplotsinvokeforeach{1,2,3}{
				\addplot3[line width=1pt,color=blue,line join=round,opacity=0.7,phase arrow=0.865]
				table [x index=1,y index=2,z index=3]
				{figures/direct_solver/9_modes_CD_data_300_#1.dat}; 
			}
			\pgfplotsinvokeforeach{7,8,9}{
				\addplot3[line width=1pt,color=blue,line join=round,opacity=0.7,phase arrow=0.4] table [x index=1,y index=2,z index=3] {figures/direct_solver/9_modes_CD_data_300_#1.dat};  
			}
			\pgfplotsinvokeforeach{16,...,18}{
				\addplot3[line width=1pt,color=blue,line join=round,opacity=0.7,phase arrow=0.2] table [x index=1,y index=2,z index=3] {figures/direct_solver/9_modes_CD_data_300_#1.dat};
			}
			\pgfplotsinvokeforeach{19,...,20}{
				\addplot3[line width=1pt,color=blue,line join=round,opacity=0.7,phase arrow=0.8] table [x index=1,y index=2,z index=3] {figures/direct_solver/9_modes_CD_data_300_#1.dat};
			}	\label{rk4_curve}
			\pgfplotsinvokeforeach{21,...,22}{
				\addplot3[line width=1pt,color=blue,line join=round,opacity=0.7,phase arrow=0.4] table [x index=1,y index=2,z index=3] {figures/direct_solver/9_modes_CD_data_300_#1.dat};
			}
			\pgfplotsinvokeforeach{23,...,30}{
				\addplot3[line width=1pt,color=blue,line join=round,opacity=0.7,phase arrow=0.35] table [x index=1,y index=2,z index=3] {figures/direct_solver/9_modes_CD_data_300_#1.dat};
			}	
			\addplot3[only marks,mark=*,mark size=1.5pt,mark options={fill=green,draw=black,line width=0.4pt,}]
			coordinates {({4/(sqrt(3) * sqrt(1+pi^2))},0,0)};
			\addplot3[only marks,mark=*,mark size=1.5pt,mark options={fill=green,draw=black,line width=0.4pt,}]
			coordinates {(0,{4/(sqrt(3) * sqrt(1+pi^2*4))},0)};
			\addplot3[only marks,mark=*,mark size=1.5pt,mark options={fill=green,draw=black,line width=0.4pt,}]
			coordinates {(0,0,{4/(sqrt(3) * sqrt(1+pi^2*9))})}; \label{stable_eqb}
		\end{axis}
	\end{tikzpicture}
	\caption{Trajectories projected onto the first three spatial-mode amplitudes: MTS approximation \ref{mts_curve} and direct integration \ref{rk4_curve}. The green \ref{stable_eqb} and red \ref{unstable_eqb} markers denote stable and unstable equilibria of the continuous pure-resonant three-mode reference system.}
	\label{fig:kg_phase_portrait}
\end{figure}

\begin{figure}[H]
	\centering
	\begin{tikzpicture}
		\begin{axis}[
			width=0.8\textwidth,
			height=0.4\textwidth,
			xlabel={$t$},
			xlabel={$t$},
			ylabel={${\sigma}_m(t)$},
			ylabel style={rotate=-90, 
				at={(axis description cs:0.01,0.92)},
				anchor=south west,},
			xmin=0,
			xmax=5000,
			ymin=-0.02,
			ymax=0.29,
			grid=both,
			axis background/.style={fill=white},
			line width=1pt,
			]
\addplot[line width=1.2pt,color=red!45!black,line join=round] table [x index=0,y index=1]{figures/6_modes_mts_data_150_1.dat};\label{rr_1}
\addplot[line width=1.2pt,color=red,line join=round] table [x index=0,y index=2]{figures/6_modes_mts_data_150_1.dat};\label{rr_2}
\addplot[line width=1.2pt,color=orange,line join=round] table [x index=0,y index=3]{figures/6_modes_mts_data_150_1.dat};\label{rr_3}
\addplot[line width=1.2pt,color=yellow,line join=round] table [x index=0,y index=4]{figures/6_modes_mts_data_150_1.dat};\label{rr_4}
\addplot[line width=1.2pt,color=green!65!black,line join=round] table [x index=0,y index=5]{figures/6_modes_mts_data_150_1.dat};\label{rr_5}
\addplot[line width=1.2pt,color=cyan,line join=round] table [x index=0,y index=6]{figures/6_modes_mts_data_150_1.dat};\label{rr_6}
\addplot[line width=1.2pt,color=blue,line join=round] table [x index=0,y index=7]{figures/6_modes_mts_data_150_1.dat};\label{rr_8}
\addplot[line width=1.2pt,color=blue!50!black,line join=round] table [x index=0,y index=8]{figures/6_modes_mts_data_150_1.dat};\label{rr_9}

\addplot[line width=1pt,color=black, dashed, line join=round] table [x index=0,y index=1]{figures/9_modes_CD_six_mode_IC_data_300_1.dat}; \label{DC_rr_i}
\addplot[line width=1pt,color=black, dashed, line join=round] table [x index=0,y index=2]{figures/9_modes_CD_six_mode_IC_data_300_1.dat}; 
\addplot[line width=1pt,color=black, dashed, line join=round] table [x index=0,y index=3]{figures/9_modes_CD_six_mode_IC_data_300_1.dat}; 
\addplot[line width=1pt,color=black, dashed, line join=round] table [x index=0,y index=4]{figures/9_modes_CD_six_mode_IC_data_300_1.dat};
\addplot[line width=1pt,color=black, dashed, line join=round] table [x index=0,y index=5]{figures/9_modes_CD_six_mode_IC_data_300_1.dat};
\addplot[line width=1pt,color=black, dashed, line join=round] table [x index=0,y index=6]{figures/9_modes_CD_six_mode_IC_data_300_1.dat};
\addplot[line width=1pt,color=black, dashed, line join=round] table [x index=0,y index=8]{figures/9_modes_CD_six_mode_IC_data_300_1.dat};
\addplot[line width=1pt,color=black, dashed, line join=round] table [x index=0,y index=9]{figures/9_modes_CD_six_mode_IC_data_300_1.dat};
		\end{axis}
	\end{tikzpicture}
	\caption{Modal amplitude evolution for initial data exciting the
	first six spatial modes. Colored solid curves: $\sigma_1$ \ref{rr_1}, $\sigma_2$ \ref{rr_2}, $\sigma_3$ \ref{rr_3}, $\sigma_4$ \ref{rr_4}, $\sigma_5$ \ref{rr_5}, $\sigma_6$ \ref{rr_6}, $\sigma_8$ \ref{rr_8}, and $\sigma_9$ \ref{rr_9} show the MTS
	approximation, and black dashed curves \ref{DC_rr_i} show direct integration of
	\eqref{initial_form_discrete_eqn}.}
	\label{fig:kg_six_modes}
\end{figure}
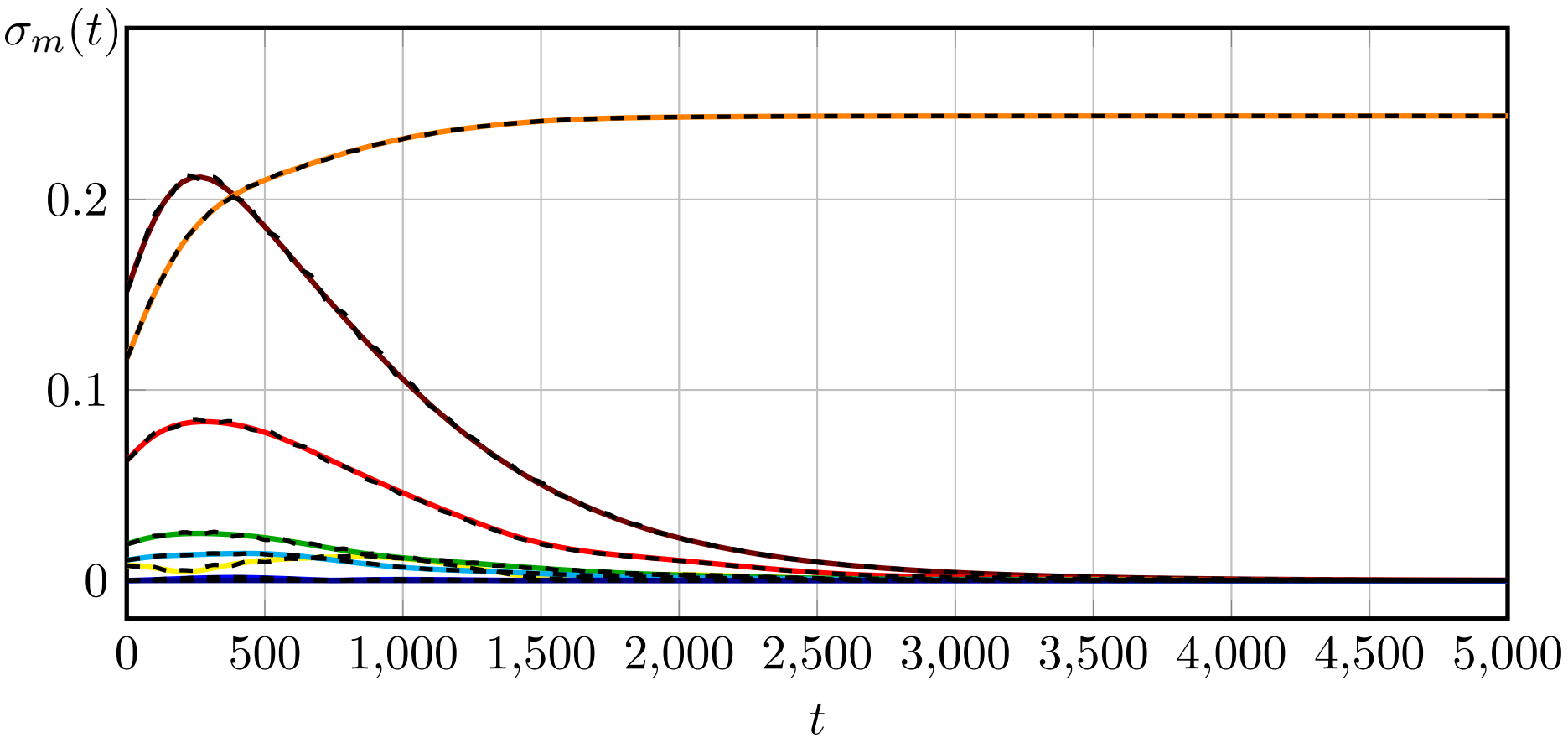

We consider initial excitation of the first three (see \cref{fig:kg_phase_portrait} and \cref{fig:kg_three_modes}) and the first six spatial modes (see \cref{fig:kg_six_modes}), and display selected modal amplitudes of the resulting slow systems. In all cases, we study initial conditions satisfying $\bu(1)=\bu(0)$.
\paragraph{Initial energy only in first three modes}\label{3_mode_ex}
We consider initial conditions only on the spatial modes $p\in\{1,2,3\}$, with varying amplitudes. With consecutive numbering of complex conjugate eigenvalue pairs, spatial mode $p$ corresponds to spectral indices $\{2p-1, 2p\}$. Hence, the initially excited eigenmodes form the initial guess for the master set $\M_0=\{1,2,\dots, 6\}$, while the full spectral index set is $ \{1,2,\dots ,98\}$.

Following \cref{def:master_set_construction}, we test cubic interactions satisfying $\abs{\mu_{j_1}\mu_{j_2}\mu_{j_3}/\mu_m-1}\leq\kappa\eps=10^{-4}$. \Cref{tab:kg_master_set} lists the successive additions and the smallest omitted residual at the stopping stage.
\begin{table}[htbp]
	\centering
	\small
	\setlength{\tabcolsep}{5pt}
	\begin{tabular}{cccccc}
		\toprule
		\shortstack{Stage\\ $\ell$} & \shortstack{Spatial\\mode} & \shortstack{Spectral indices\\added}
		& $(j_1,j_2,j_3)\to m$ & $\qty|\tfrac{\mu_{j_1}\mu_{j_2}\mu_{j_3}}{\mu_m}-1|$ & \shortstack{Resonance\\type} \\
		\midrule
		0 & $1,2,3$ & $\{1,\ldots,6\}$ & within $\M_0$ & $0$ & $\Ps$ \\
		1 & $4$ & $\{7,8\}$   & $(4,5,5)\to7$   & $6.0094\times10^{-5}$ & $\Ds$ \\
		2 & $5$ & $\{9,10\}$  & $(4,5,7)\to9$   & $1.9262\times10^{-5}$ & $\Ds$ \\
		3 & $6$ & $\{11,12\}$ & $(4,5,9)\to11$  & $7.1260\times10^{-5}$ & $\Ds$ \\
		4 & $8$ & $\{15,16\}$ & $(2,5,11)\to15$ & $9.4398\times10^{-5}$ & $\Ds$ \\
		5 & $9$ & $\{17,18\}$ & $(2,3,15)\to17$ & $7.9821\times10^{-5}$ & $\Ds$ \\
		\midrule
		6 (stop) & $7$ & $\varnothing$ & $(1,4,15)\to13$ & $1.0233\times10^{-4}$ & $\Ns$ \\
		\bottomrule
	\end{tabular}
	\caption{Master-set construction from $\M_0$. One representative interaction is shown per conjugate pair. The final row gives the smallest omitted residual.}
	\label{tab:kg_master_set}
\end{table}

The resulting master set is $\M=\{1,\ldots,12\}\cup\{15,\ldots,18\}$, corresponding to the eight spatial modes $\{1,2,3,4,5,6,8,9\}$. Each additional conjugate pair is admitted through a detuned interaction. The enlarged system permits excitation of initially unexcited modes through these retained interactions. The omitted mode $7$ has residual just above $\kappa\eps$ (see stage $6$ in \cref{tab:kg_master_set}). The amplitudes decrease with the stage at which a mode is admitted: modes $4,5,6$ reach $2.6\times10^{-2}$, whereas modes $8$ and $9$, as well as the omitted mode $7$, remain below $2\times10^{-3}$ in the direct solution, against $0.24$ to $1.5$ for modes $1,2,3$. Hence modes admitted at later stages, near the cutoff $\kappa\eps$, have little effect on the dynamics of the leading modes.

The reduced slow system retains eight spatial modes and has dimension $16$, compared with $98$ in the full spectral form. \Cref{fig:kg_phase_portrait} projects its trajectories onto $(\sigma_1,\sigma_2,\sigma_3)$. The green \ref{stable_eqb} and red \ref{unstable_eqb} markers are stable and unstable equilibria, respectively, of the continuous pure-resonant three-mode reference system in \cite{korogluMultipleScalesPerturbation2026}.

The projected trajectories show competition between the initially excited modes and approach states dominated by one mode. The reference equilibria help interpret this pattern. Invariant separatrices of the detuned system are not inferred from the projection.

\Cref{fig:kg_three_modes} compares the retained MTS modal amplitudes (colored solid curves) with direct integration of \eqref{initial_form_discrete_eqn} (black dashed curves \ref{DC_r_i}). Only spatial modes $1,2,3$ are initially excited. The retained detuned interactions excite modes $4,5,6,8,9$. Over the displayed interval, $\sigma_3$ \ref{r_3} approaches a nonzero equilibrium while the other retained amplitudes decay to zero.

The pure-resonant modal amplitude systems derived in \cite[\S~4.1-4.2, Eqs.~(87) and~(137)]{korogluMultipleScalesPerturbation2026} provide reference dynamics for this example. Similar calculations for the continuous Klein-Gordon equation have been presented in \cite{kellerAsymptoticSolutionsInitial1970}. Their derivation in the classical MTS framework requires detailed modal projection and algebraic reduction of the cubic nonlinear terms. In particular, the classification in \cite[Appx.~A, Props.~1-2]{korogluMultipleScalesPerturbation2026} identifies the exact resonances under the stated frequency assumptions. In the resulting amplitude equations, each right-hand side contains the receiving amplitude as a factor, so initially zero amplitudes remain zero. These reduced systems do not retain the additional detuned interactions considered here.

The master-set construction in \cref{tab:kg_master_set} illustrates how retaining detuned interactions enlarges the reduced system beyond the initially excited modes. The number and structure of these interactions depend on the discrete spectrum, the initially excited modes, and the inclusion threshold. As the retained set grows, explicitly expanding every slow difference equation and analyzing the resulting coupled amplitude and phase dynamics by hand becomes increasingly cumbersome.

\paragraph{Initial energy only in first six modes}\label{6_mode_ex}
Here the initially excited spatial modes are $\{1,\dots,6\}$, so the initial spectral master set is $\M_0=\{1,\dots,12\}$. The final spectral set is again $\M=\{1,\ldots,12\}\cup\{15,\ldots,18\}$, corresponding to spatial modes $\{1,2,3,4,5,6,8,9\}$. Detuned interactions add spatial modes $8$ and $9$. \Cref{fig:kg_six_modes} shows a mode-3-dominated state over the displayed interval, with the other amplitudes decaying.

\subsection{Weakly nonlinear oscillator network on a lattice}\label{sec:app_network}
\begin{figure}[H]
	\centering
	\begin{tikzpicture}[
		node/.style={circle,draw,fill=white,minimum size=4.0mm,inner sep=0pt,font=\tiny},
		line width=0.7pt,
		x=0.85cm,
		y=0.85cm
		]
		
		\foreach \j in {1,...,3}{
			\foreach \i in {1,...,6}{
				\pgfmathtruncatemacro{\n}{6*(\j-1)+\i}
				\node[node] (v-\i-\j) at ({\i-1},{\j-1}) {$\n$};
			}
		}
		
		\foreach \j in {4,...,6}{
			\foreach \i in {1,...,3}{
				\pgfmathtruncatemacro{\n}{18+3*(\j-4)+\i}
				\node[node] (v-\i-\j) at ({\i-1},{\j-1}) {$\n$};
			}
		}
		
		\foreach \j in {1,...,3}{
			\foreach \i [
			evaluate=\i as \ip using int(\i+1)
			] in {1,...,5}{
				\draw (v-\i-\j) -- (v-\ip-\j);
			}
		}
		
		\foreach \j in {4,...,6}{
			\foreach \i [
			evaluate=\i as \ip using int(\i+1)
			] in {1,2}{
				\draw (v-\i-\j) -- (v-\ip-\j);
			}
		}
		
		\foreach \i in {1,...,6}{
			\foreach \j [
			evaluate=\j as \jp using int(\j+1)
			] in {1,2}{
				\draw (v-\i-\j) -- (v-\i-\jp);
			}
		}
		
		\foreach \i in {1,...,3}{
			\draw (v-\i-3) -- (v-\i-4);
		}
		
		\foreach \i in {1,...,3}{
			\foreach \j [
			evaluate=\j as \jp using int(\j+1)
			] in {4,5}{
				\draw (v-\i-\j) -- (v-\i-\jp);
			}
		}
		
	\end{tikzpicture}
	\caption{The $L$-shaped network $\{1,\ldots,6\}^{2}\setminus\{4,\ldots,6\}^{2}$ with $N=27$ lexicographically numbered nodes and $42$ connecting lines.}
	\label{fig:L_network}
\end{figure}
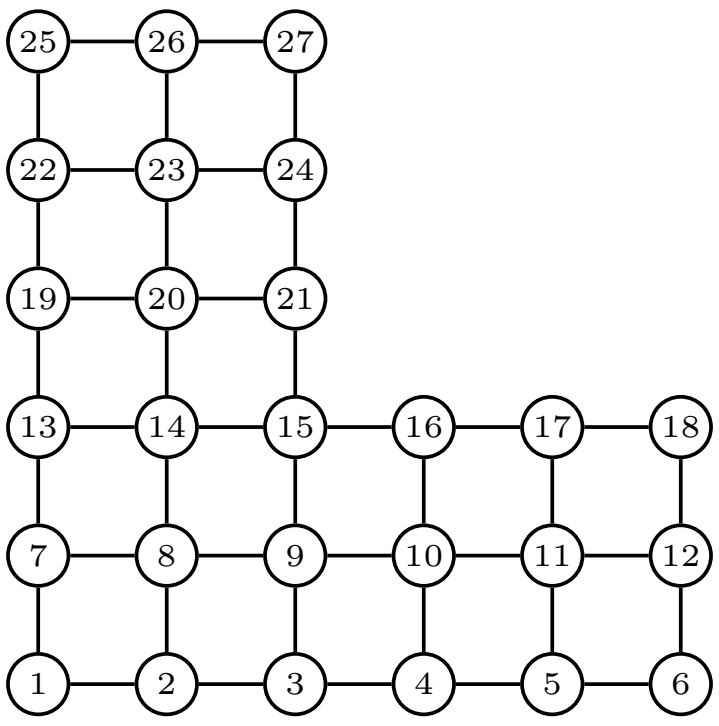

This example considers a network of coupled oscillators on the $L$-shaped lattice shown in \cref{fig:L_network}. In a simplified power-network interpretation, each node has a phase angle $\theta_i$, and connected nodes interact through their phase-angle differences. This example illustrates the framework for a system whose spectrum is computed numerically and whose stiffness matrix is positive semidefinite.
For example, node 21 is connected to nodes 15, 20, and 24, so its equation of motion is
\eqn{G_{21}\ddot{\theta}_{21}+\eps\zeta_{21}\dot{\theta}_{21}=k\sum_{j\in\{15,20,24\}}\sin(\theta_j-\theta_{21}).}

We represent the network by the graph $(V,L)$ with node set $V$ and set $L$ of transmission lines, with $N=|V|=27$ and $|L|=42$. Assigning an arbitrary orientation to each line, the incidence matrix $\bC\in\Rn^{42\times27}$ has the rows
\eqn{C_{\ell m}=\begin{cases}1,&m=i,\\-1,&m=j,\\ 0,&\text{otherwise},\end{cases}}
for a line $\ell\in L$ oriented from node $i$ to node $j$. With the nodal phases $\bth=\bmat{\theta_1&\cdots&\theta_N}^{\top}$, $\bC\bth$ collects the phase differences across the lines.

Let $\bG=g\bI$ and $\bSg=\zeta\bI$ be the inertia and damping matrices of identical nodes, and let $k>0$ be the common coupling strength. With zero power injection, the phase dynamics are
\eqn{\bG\ddot{\bth}+\eps\bSg\dot{\bth}+k\bC^{\top}\sin\qty(\bC\bth)=\bO,\label{grid_eqn_sin}}
where functions and powers of vectors act componentwise. For small phase differences, $\bth=\sqrt{\eps}\,\bu$, and
\eqn{\sin\qty(\sqrt{\eps}\,\bC\bu)=\sqrt{\eps}\,\bC\bu-\frac{\eps^{3/2}}{6}\qty(\bC\bu)^{\circ3}+\order{\eps^{5/2}}.}
Dividing by $\sqrt{\eps}$ and neglecting terms of order $\eps^2$ gives, with $\bK:=k\bC^{\top}\bC$, the weakly nonlinear network model
\eqn{\bG\ddot{\bu}+\bK\bu=\eps\qty(-\bSg\dot{\bu}+\frac{k}{6}\bC^{\top}\qty(\bC\bu)^{\circ3}),\label{grid_eqn_cubic}}
whose nonlinearity is the multilinear form of \cref{rem:hadamard}. The small-phase assumption is what makes the model weakly nonlinear.

\begin{figure}[H]
	\centering
	\begin{tikzpicture}
		\begin{groupplot}[
			group style={
				group size=3 by 2,
				horizontal sep=1cm,
				vertical sep=1cm,
			},
			width=0.3\textwidth,
			height=0.3\textwidth,
			tick label style={font=\tiny},
			label style={font=\scriptsize},
			view={-25}{55},
			xlabel={$i$},
			ylabel={$j$},
			zlabel={$\phi_m(i,j)$},
			xmin=1,
			xmax=6,
			ymin=1,
			ymax=6,
			zmin=-0.5,
			zmax=0.5,
			point meta min=-0.5,
			point meta max=0.5,
			colormap={height}{rgb255(0cm)=(0,0,255);rgb255(1cm)=(250,250,250);rgb255(2cm)=(255,0,0)},
			grid=both,
			axis background/.style={fill=white},
			]
			
			\nextgroupplot[zlabel={$\phi_{1}(i,j)$},zlabel style={rotate=-90,at={(axis description cs:0.2,1)}}]
			\addplot3[line width=0.7pt,color=black!50,line join=round] table[x index=0,y index=1,z index=2]{figures/edges_mode_1.dat};
			\addplot3[only marks,scatter,scatter src=explicit,mark=*,mark size=1.5pt,mark options={draw=black,line width=0.3pt}] table[x index=0,y index=1,z index=2,meta index=2]{figures/nodes_mode_1.dat};
			
			\nextgroupplot[zlabel={$\phi_{2}(i,j)$},zlabel style={rotate=-90,at={(axis description cs:0.2,1)}}]
			\addplot3[line width=0.7pt,color=black!50,line join=round] table[x index=0,y index=1,z index=2]{figures/edges_mode_2.dat};
			\addplot3[only marks,scatter,scatter src=explicit,mark=*,mark size=1.5pt,mark options={draw=black,line width=0.3pt}] table[x index=0,y index=1,z index=2,meta index=2]{figures/nodes_mode_2.dat};
			
			\nextgroupplot[zlabel={$\phi_{3}(i,j)$},zlabel style={rotate=-90,at={(axis description cs:0.2,1)}}]
			\addplot3[line width=0.7pt,color=black!50,line join=round] table[x index=0,y index=1,z index=2]{figures/edges_mode_3.dat};
			\addplot3[only marks,scatter,scatter src=explicit,mark=*,mark size=1.5pt,mark options={draw=black,line width=0.3pt}] table[x index=0,y index=1,z index=2,meta index=2]{figures/nodes_mode_3.dat};
			
			\nextgroupplot[zlabel={$\phi_{4}(i,j)$},zlabel style={rotate=-90,at={(axis description cs:0.2,1)}}]
			\addplot3[line width=0.7pt,color=black!50,line join=round] table[x index=0,y index=1,z index=2]{figures/edges_mode_4.dat};
			\addplot3[only marks,scatter,scatter src=explicit,mark=*,mark size=1.5pt,mark options={draw=black,line width=0.3pt}] table[x index=0,y index=1,z index=2,meta index=2]{figures/nodes_mode_4.dat};
			
			\nextgroupplot[zlabel={$\phi_{5}(i,j)$},zlabel style={rotate=-90,at={(axis description cs:0.2,1)}}]
			\addplot3[line width=0.7pt,color=black!50,line join=round] table[x index=0,y index=1,z index=2]{figures/edges_mode_5.dat};
			\addplot3[only marks,scatter,scatter src=explicit,mark=*,mark size=1.5pt,mark options={draw=black,line width=0.3pt}] table[x index=0,y index=1,z index=2,meta index=2]{figures/nodes_mode_5.dat};
			
			\nextgroupplot[zlabel={$\phi_{6}(i,j)$},zlabel style={rotate=-90,at={(axis description cs:0.2,1)}}]
			\addplot3[line width=0.7pt,color=black!50,line join=round] table[x index=0,y index=1,z index=2]{figures/edges_mode_6.dat};
			\addplot3[only marks,scatter,scatter src=explicit,mark=*,mark size=1.5pt,mark options={draw=black,line width=0.3pt}] table[x index=0,y index=1,z index=2,meta index=2]{figures/nodes_mode_6.dat};
			
		\end{groupplot}
	\end{tikzpicture}
	\caption{First six oscillatory eigenmodes $\bphi_j$ of the $L$-shaped network satisfying $k\bC^{\top}\bC\bphi_j=\lm_j\bG\bphi_j$.}
	\label{fig:lattice_6_modes}
\end{figure}
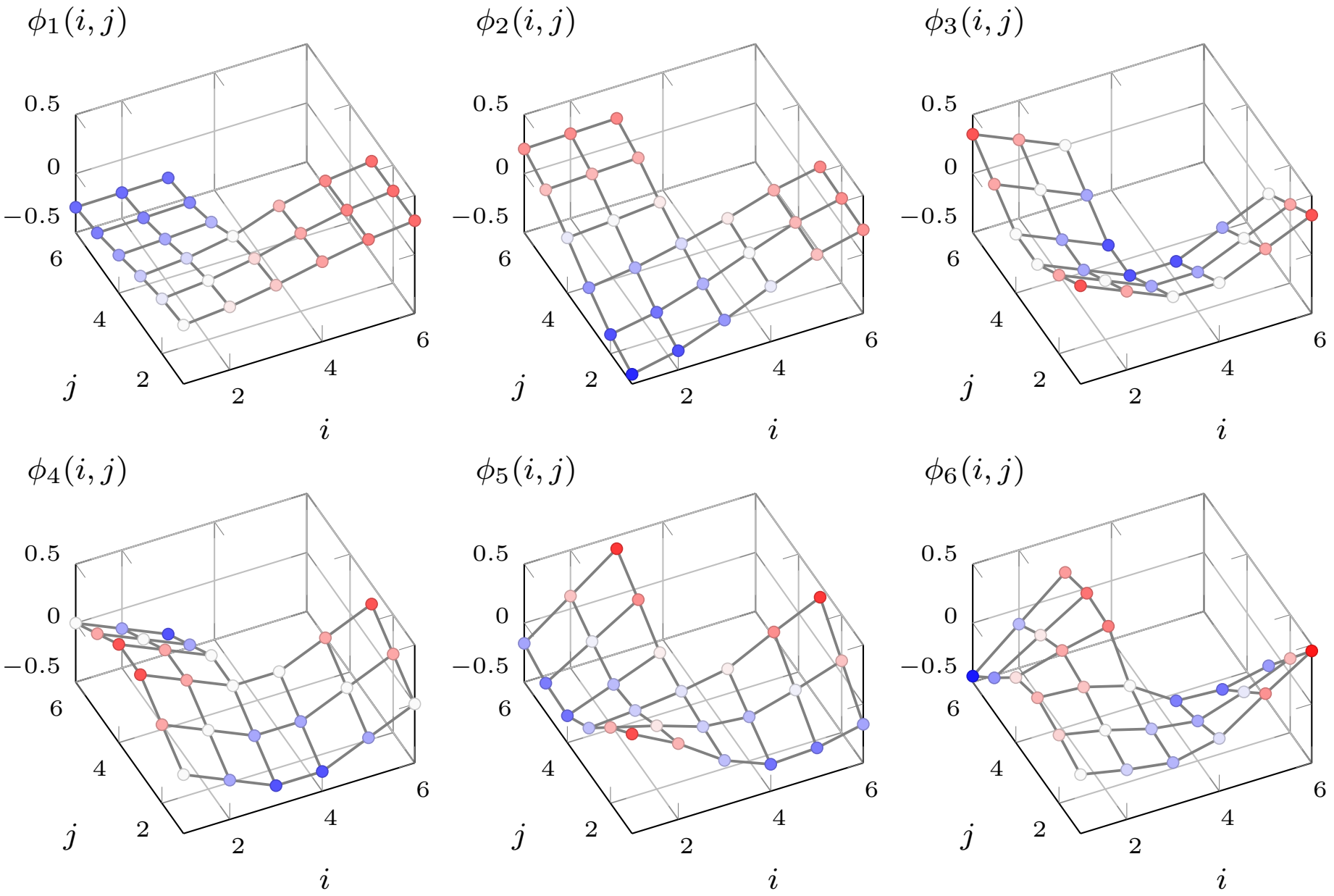

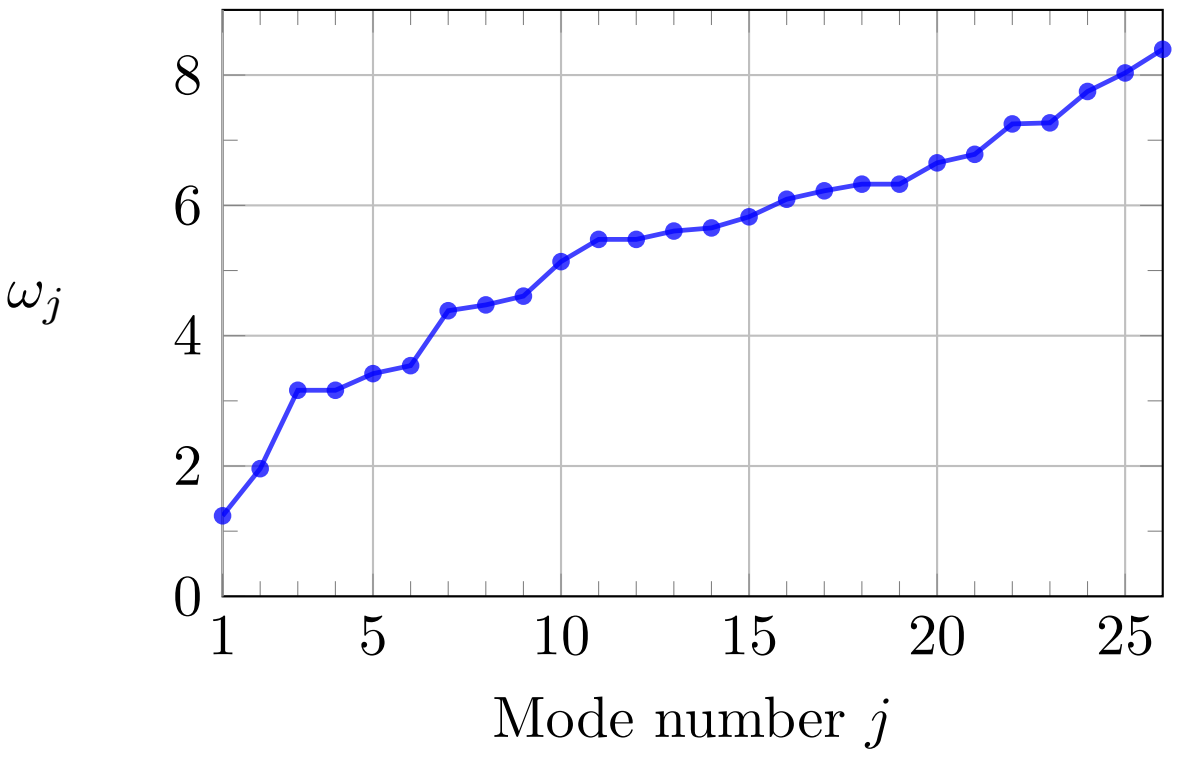
\begin{figure}[H]
	\centering
	\begin{tikzpicture}
		\begin{axis}[
			width=0.5\textwidth,
			height=0.35\textwidth,
			xlabel={Mode number $j$},
			xtick distance=5,
			extra x ticks={1},
			extra x tick labels={1},
			minor x tick num=4,
			minor y tick num=1,
			xmajorgrids,
			ymajorgrids,
			ymin = 0,
			ymax = 9,
			xmax = 26,
			xmin = 1,
			ylabel={$\om_j$},
			ylabel style={rotate=-90},
			]
			\addplot[color=blue,opacity=0.75,mark=*,mark size=1.2pt,line width=0.9pt] table[x index=0,y index=1] {figures/network/linear_eigenfrequencies.dat}; 
		\end{axis}
	\end{tikzpicture}
	\caption{Oscillatory eigenfrequencies $\om_j=\sqrt{\lm_j}$ of the $L$-shaped network for $j=1,\ldots,26$.}\label{fig:lattice_26_frequencies}
\end{figure}

The linear modes follow from $k\bC^{\top}\bC\bphi_j=\lm_j\bG\bphi_j$. Since the network is connected, $\bC^{\top}\bC$ has a simple zero eigenvalue with $\bphi_0\propto\boldsymbol{1}$, the uniform phase shift. The zero-mean subspace $\boldsymbol{1}^{\top}\bu=\boldsymbol{1}^{\top}\dot{\bu}=0$ is invariant under \eqref{grid_eqn_cubic}, since $\boldsymbol{1}^{\top}\bC^{\top}=\bO$ and $\bSg=\zeta\bI$, and the framework is applied on this subspace, on which \cref{ass_A_spectrum} holds. The remaining $26$ oscillatory modes are indexed by $j=1,\dots,26$, so $d=52$. The first six modes and the frequencies $\om_j=\sqrt{\lm_j}$ are shown in \cref{fig:lattice_6_modes,fig:lattice_26_frequencies}.

Centered differences applied to \eqref{grid_eqn_cubic}, with stiffness and nonlinear coupling evaluated at the central time level, give
\eqn{\bG\frac{\Dn^2\bu(n)}{(\Dt)^2}+\bK\En\bu(n)=\eps\qty(-\bSg\frac{(\Dn^2+2\Dn)\bu(n)}{2\Dt}+\frac{k}{6}\bC^\top\qty(\bC\En\bu(n))^{\circ3}).\label{network_cd_recurrence}}
We use $g=1$, $\zeta=0$, $k=10$, and $\Dt=0.01$, with $N_t=10^4$ steps over $0\leq t\leq100$ for both MTS and direct integration of \eqref{network_cd_recurrence}.

\paragraph{Backbone curves.} For a selected mode $m$, the initial modal amplitude ${\sigma}_m(0)$ and phase $\beta_m(0)=0$ are prescribed, and all other modes are initially unexcited, so that \cref{initial_data} holds with $\mathcal{M}_0=\{m^+,m^-\}$. With $\mu_m^+$ the eigenvalue of the discrete linear map with positive argument, the discrete linear frequency is
\eqn{\wom_m=\frac{\arg(\mu_m^+)}{\Dt}=\frac{2}{\Dt}\arcsin\qty(\frac{\Dt\sqrt{\lm_m}}{2}).}
With the modal coordinates $q_j(n):=\bphi_j^\top\bG\bu(n)$, the initial data are $q_m(0)=\sigma_m(0)$ and $q_m(1)=\sigma_m(0)\cos\qty(\arg(\mu_m^+))$, with $q_j(0)=q_j(1)=0$ for $j\neq m$, matching the initial state of the discrete MTS construction. For real solutions $c_m^-=\overline{c_m^+}$, where $c_m^\pm$ are the components of the slow modal amplitude vector $\cc$ in \eqref{de_leading_order}, computed from \eqref{amplitude_equations_de}. As in \cref{rayleigh_example_de}, the modal amplitude and phase are
\eqn{{\sigma}_m(n)=2\abs{c_m^+(\eps n)},\qquad \beta_m(n)=\arg\qty(c_m^+(\eps n)),}
the phase being unwrapped numerically. The MTS approximation $\om_m^{\mathrm{MTS}}$ of the nonlinear frequency $\om_m^{\mathrm{NL}}$, the oscillation frequency of mode $m$ at amplitude $\sigma_m(0)$, follows from the slow phase drift over $N_t$ iterations,
\eqn{\om_m^{\mathrm{MTS}}=\wom_m+\frac{\beta_m(N_t)-\beta_m(0)}{N_t\Dt}.}
Repeating this for several ${\sigma}_m(0)$ gives the backbone curve $\qty(\om_m^{\mathrm{MTS}},{\sigma}_m(0))$. 

We consider initial excitation along each of the spatial eigenvectors $\bphi_1$, $\bphi_2$ and $\bphi_3$ separately. For $\eps=0.01$ and $\kappa=0.01$, the resulting master sets are $\{1,2\}$, $\{3,4\}$ and $\{5,6,7,8\}$, respectively. For excitation along $\bphi_3$, the $\bphi_4$ direction is retained because the two eigenfrequencies are equal (see \cref{fig:lattice_26_frequencies}). However, in the eigenbasis used here, mode $4$ remains unexcited.

These master sets contain no detuned interactions. The plotted MTS sweep uses the full spectral form with pure-resonant cubic terms, which for these initial data gives the same amplitudes as the master-set form, since initially zero amplitudes remain zero.

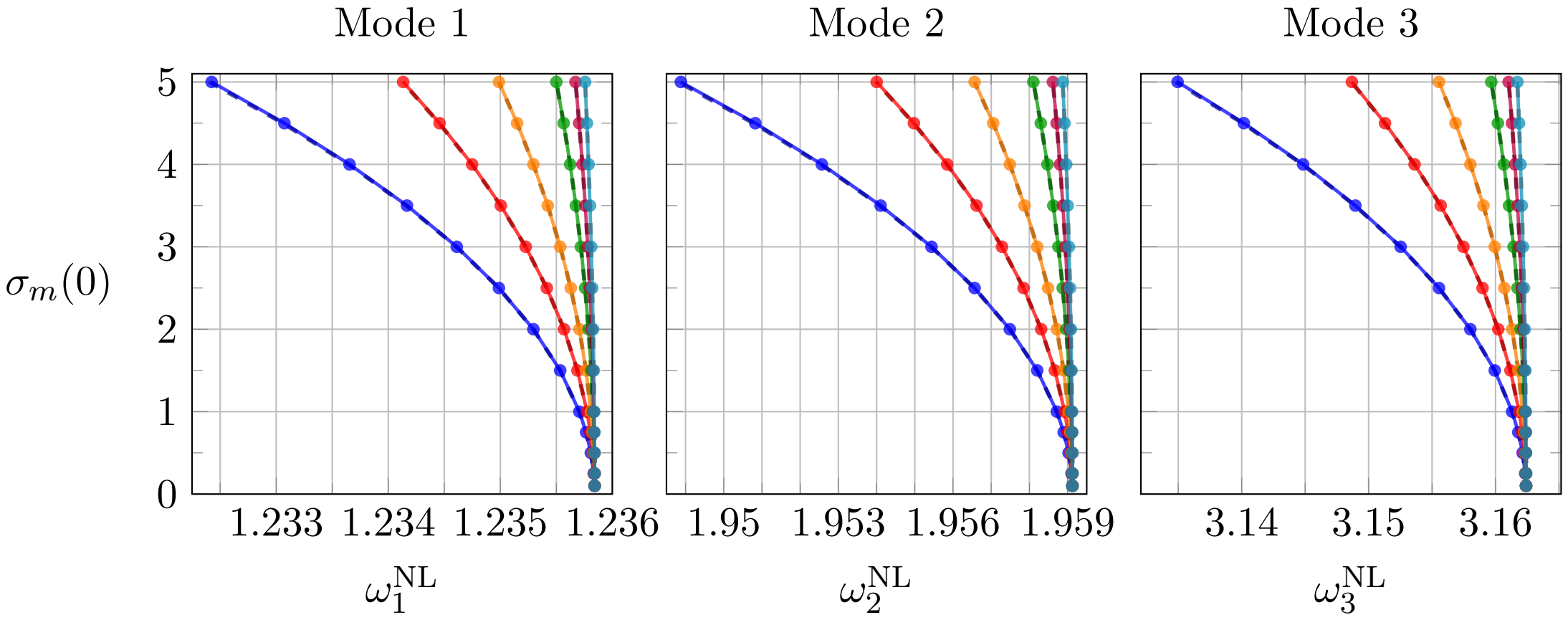
\begin{figure}[H]
	\centering
	\begin{tikzpicture}
		\begin{groupplot}[
			group style={
				group size=3 by 1,
				horizontal sep=0.5cm
			},
			width=0.35\textwidth,
			height=0.35\textwidth,
			scaled x ticks=false,
			xticklabel style={/pgf/number format/fixed,/pgf/number format/precision=4},
			xmajorgrids,
			xminorgrids,
			ymajorgrids,
			ymin=0,
			ymax=5.1
			]
			
			
			\nextgroupplot[
			xlabel={$\omega_1^{\mathrm{NL}}$},
			xtick distance=0.001,
			minor x tick num=1,
			ytick distance=1,
			minor y tick num=1,
			xmin=1.23225,
			xmax=1.236,
			ylabel={${\sigma}_m(0)$},
			ylabel style={rotate=-90},
			title={Mode 1}
			]
			
			\addplot[color=blue,opacity=0.75,mark=*,mark size=1.2pt,line width=0.9pt] table[x index=0,y index=1] {figures/network/backbone_mode1_MTS_eps_0p2.dat}; \label{crv:mts02}
			\addplot[color=blue!60!black,opacity=0.7,dashed,mark=none,line width=1.1pt] table[x index=0,y index=1] {figures/network/backbone_mode1_DIRECT_eps_0p2.dat}; \label{crv:rk402}
			
			\addplot[color=red,opacity=0.75,mark=*,mark size=1.2pt,line width=0.9pt] table[x index=0,y index=1] {figures/network/backbone_mode1_MTS_eps_0p1.dat}; \label{crv:mts01}
			\addplot[color=red!60!black,opacity=0.7,dashed,mark=none,line width=1.1pt] table[x index=0,y index=1] {figures/network/backbone_mode1_DIRECT_eps_0p1.dat}; \label{crv:rk401}
			
			\addplot[color=orange,opacity=0.75,mark=*,mark size=1.2pt,line width=0.9pt] table[x index=0,y index=1] {figures/network/backbone_mode1_MTS_eps_0p05.dat}; \label{crv:mts005}
			\addplot[color=orange!70!black,opacity=0.7,dashed,mark=none,line width=1.1pt] table[x index=0,y index=1] {figures/network/backbone_mode1_DIRECT_eps_0p05.dat}; \label{crv:rk4005}
			
			\addplot[color=green!60!black,opacity=0.75,mark=*,mark size=1.2pt,line width=0.9pt] table[x index=0,y index=1] {figures/network/backbone_mode1_MTS_eps_0p02.dat}; \label{crv:mts002}
			\addplot[color=green!30!black,opacity=0.7,dashed,mark=none,line width=1.1pt] table[x index=0,y index=1] {figures/network/backbone_mode1_DIRECT_eps_0p02.dat}; \label{crv:rk4002}
			
			\addplot[color=purple,opacity=0.75,mark=*,mark size=1.2pt,line width=0.9pt] table[x index=0,y index=1] {figures/network/backbone_mode1_MTS_eps_0p01.dat}; \label{crv:mts001}
			\addplot[color=purple!60!black,opacity=0.7,dashed,mark=none,line width=1.1pt] table[x index=0,y index=1] {figures/network/backbone_mode1_DIRECT_eps_0p01.dat}; \label{crv:rk4001}
			
			\addplot[color=cyan!70!black,opacity=0.75,mark=*,mark size=1.2pt,line width=0.9pt] table[x index=0,y index=1] {figures/network/backbone_mode1_MTS_eps_0p005.dat}; \label{crv:mts0005}
			\addplot[color=cyan!40!black,opacity=0.7,dashed,mark=none,line width=1.1pt] table[x index=0,y index=1] {figures/network/backbone_mode1_DIRECT_eps_0p005.dat}; \label{crv:rk40005}
			
			
			\nextgroupplot[
			xlabel={$\omega_2^{\mathrm{NL}}$},
			xtick distance=0.003,
			minor x tick num=2,
			ytick distance=1,
			minor y tick num=1,
			xmin=1.9485,
			xmax=1.9595,
			yticklabels={},
			title={Mode 2}
			]
			
			\addplot[color=blue,opacity=0.75,mark=*,mark size=1.2pt,line width=0.9pt] table[x index=0,y index=1] {figures/network/backbone_mode2_MTS_eps_0p2.dat};
			\addplot[color=blue!60!black,opacity=0.7,dashed,mark=none,line width=1.1pt] table[x index=0,y index=1] {figures/network/backbone_mode2_DIRECT_eps_0p2.dat};
			
			\addplot[color=red,opacity=0.75,mark=*,mark size=1.2pt,line width=0.9pt] table[x index=0,y index=1] {figures/network/backbone_mode2_MTS_eps_0p1.dat};
			\addplot[color=red!60!black,opacity=0.7,dashed,mark=none,line width=1.1pt] table[x index=0,y index=1] {figures/network/backbone_mode2_DIRECT_eps_0p1.dat};
			
			\addplot[color=orange,opacity=0.75,mark=*,mark size=1.2pt,line width=0.9pt] table[x index=0,y index=1] {figures/network/backbone_mode2_MTS_eps_0p05.dat};
			\addplot[color=orange!70!black,opacity=0.7,dashed,mark=none,line width=1.1pt] table[x index=0,y index=1] {figures/network/backbone_mode2_DIRECT_eps_0p05.dat};
			
			\addplot[color=green!60!black,opacity=0.75,mark=*,mark size=1.2pt,line width=0.9pt] table[x index=0,y index=1] {figures/network/backbone_mode2_MTS_eps_0p02.dat};
			\addplot[color=green!30!black,opacity=0.7,dashed,mark=none,line width=1.1pt] table[x index=0,y index=1] {figures/network/backbone_mode2_DIRECT_eps_0p02.dat};
			
			\addplot[color=purple,opacity=0.75,mark=*,mark size=1.2pt,line width=0.9pt] table[x index=0,y index=1] {figures/network/backbone_mode2_MTS_eps_0p01.dat};
			\addplot[color=purple!60!black,opacity=0.7,dashed,mark=none,line width=1.1pt] table[x index=0,y index=1] {figures/network/backbone_mode2_DIRECT_eps_0p01.dat};
			
			\addplot[color=cyan!70!black,opacity=0.75,mark=*,mark size=1.2pt,line width=0.9pt] table[x index=0,y index=1] {figures/network/backbone_mode2_MTS_eps_0p005.dat};
			\addplot[color=cyan!40!black,opacity=0.7,dashed,mark=none,line width=1.1pt] table[x index=0,y index=1] {figures/network/backbone_mode2_DIRECT_eps_0p005.dat};
			
			
			\nextgroupplot[
			xlabel={$\omega_3^{\mathrm{NL}}$},
			xtick distance=0.01,
			minor x tick num=1,
			ytick distance=1,
			minor y tick num=1,
			yticklabels={},
			title={Mode 3}
			]
			
			\addplot[color=blue,opacity=0.75,mark=*,mark size=1.2pt,line width=0.9pt] table[x index=0,y index=1] {figures/network/backbone_mode3_MTS_eps_0p2.dat};
			\addplot[color=blue!60!black,opacity=0.7,dashed,mark=none,line width=1.1pt] table[x index=0,y index=1] {figures/network/backbone_mode3_DIRECT_eps_0p2.dat};
			
			\addplot[color=red,opacity=0.75,mark=*,mark size=1.2pt,line width=0.9pt] table[x index=0,y index=1] {figures/network/backbone_mode3_MTS_eps_0p1.dat};
			\addplot[color=red!60!black,opacity=0.7,dashed,mark=none,line width=1.1pt] table[x index=0,y index=1] {figures/network/backbone_mode3_DIRECT_eps_0p1.dat};
			
			\addplot[color=orange,opacity=0.75,mark=*,mark size=1.2pt,line width=0.9pt] table[x index=0,y index=1] {figures/network/backbone_mode3_MTS_eps_0p05.dat};
			\addplot[color=orange!70!black,opacity=0.7,dashed,mark=none,line width=1.1pt] table[x index=0,y index=1] {figures/network/backbone_mode3_DIRECT_eps_0p05.dat};
			
			\addplot[color=green!60!black,opacity=0.75,mark=*,mark size=1.2pt,line width=0.9pt] table[x index=0,y index=1] {figures/network/backbone_mode3_MTS_eps_0p02.dat};
			\addplot[color=green!30!black,opacity=0.7,dashed,mark=none,line width=1.1pt] table[x index=0,y index=1] {figures/network/backbone_mode3_DIRECT_eps_0p02.dat};
			
			\addplot[color=purple,opacity=0.75,mark=*,mark size=1.2pt,line width=0.9pt] table[x index=0,y index=1] {figures/network/backbone_mode3_MTS_eps_0p01.dat};
			\addplot[color=purple!60!black,opacity=0.7,dashed,mark=none,line width=1.1pt] table[x index=0,y index=1] {figures/network/backbone_mode3_DIRECT_eps_0p01.dat};
			
			\addplot[color=cyan!70!black,opacity=0.75,mark=*,mark size=1.2pt,line width=0.9pt] table[x index=0,y index=1] {figures/network/backbone_mode3_MTS_eps_0p005.dat};
			\addplot[color=cyan!40!black,opacity=0.7,dashed,mark=none,line width=1.1pt] table[x index=0,y index=1] {figures/network/backbone_mode3_DIRECT_eps_0p005.dat};
			
		\end{groupplot}
	\end{tikzpicture}
	\caption{Backbone curves of the first three modes for different values of $\varepsilon$. The solid curves \ref{crv:mts02}, \ref{crv:mts01}, \ref{crv:mts005}, \ref{crv:mts002}, \ref{crv:mts001}, and \ref{crv:mts0005} correspond to the MTS approximations for $\varepsilon=0.2,0.1,0.05,0.02,0.01$, and $0.005$, respectively. The dashed curves \ref{crv:rk402}, \ref{crv:rk401}, \ref{crv:rk4005}, \ref{crv:rk4002}, \ref{crv:rk4001}, and \ref{crv:rk40005} denote the corresponding solutions obtained by direct integration of \eqref{network_cd_recurrence}. The same curve convention is used for all three modes.}
	\label{fig:backbone_modes_123}
\end{figure}

\begin{figure}[H]
	\centering
	\begin{tikzpicture}
		\begin{groupplot}[
			group style={
				group size=3 by 1,
				horizontal sep=0.5cm,
				y descriptions at=edge left
			},
			width=0.35\textwidth,
			height=0.35\textwidth,
			ymode=log,
			log basis y=10,
			ymin=3e-11, 
			ymax=2e-4,    
			xmajorgrids,
			ymajorgrids,
			yminorgrids,
			xlabel style={font=\scriptsize},
			ylabel style={font=\scriptsize},
			xtick distance=1,
			minor x tick num=1,
			xmin=0,
			xmax=5.1
			]
			
			\nextgroupplot[
			xlabel={$\sigma_1(0)$},
			ylabel={$\abs{\om_j^{\mathrm{MTS}}-\om_j^{\mathrm{DIR}}}$},
			ylabel style={rotate=-90},
			title={Mode 1}
			]
			\addplot[color=blue,opacity=0.75,mark=*,mark size=1.2pt,line width=0.9pt] table[x index=1,y index=0] {figures/network/backbone_mode1_ERR_eps_0p2.dat}; \label{crv:err02_vs_amp}
			\addplot[color=red,opacity=0.75,mark=*,mark size=1.2pt,line width=0.9pt] table[x index=1,y index=0] {figures/network/backbone_mode1_ERR_eps_0p1.dat}; \label{crv:err01_vs_amp}
			\addplot[color=orange,opacity=0.75,mark=*,mark size=1.2pt,line width=0.9pt] table[x index=1,y index=0] {figures/network/backbone_mode1_ERR_eps_0p05.dat}; \label{crv:err005_vs_amp}
			\addplot[color=green!60!black,opacity=0.75,mark=*,mark size=1.2pt,line width=0.9pt] table[x index=1,y index=0] {figures/network/backbone_mode1_ERR_eps_0p02.dat}; \label{crv:err002_vs_amp}
			\addplot[color=purple,opacity=0.75,mark=*,mark size=1.2pt,line width=0.9pt] table[x index=1,y index=0] {figures/network/backbone_mode1_ERR_eps_0p01.dat}; \label{crv:err001_vs_amp}
			\addplot[color=cyan!70!black,opacity=0.75,mark=*,mark size=1.2pt,line width=0.9pt] table[x index=1,y index=0] {figures/network/backbone_mode1_ERR_eps_0p005.dat}; \label{crv:err0005_vs_amp}
			
			\nextgroupplot[
			xlabel={$\sigma_2(0)$},
			title={Mode 2}
			]
			\addplot[color=blue,opacity=0.75,mark=*,mark size=1.2pt,line width=0.9pt] table[x index=1,y index=0] {figures/network/backbone_mode2_ERR_eps_0p2.dat};
			\addplot[color=red,opacity=0.75,mark=*,mark size=1.2pt,line width=0.9pt] table[x index=1,y index=0] {figures/network/backbone_mode2_ERR_eps_0p1.dat};
			\addplot[color=orange,opacity=0.75,mark=*,mark size=1.2pt,line width=0.9pt] table[x index=1,y index=0] {figures/network/backbone_mode2_ERR_eps_0p05.dat};
			\addplot[color=green!60!black,opacity=0.75,mark=*,mark size=1.2pt,line width=0.9pt] table[x index=1,y index=0] {figures/network/backbone_mode2_ERR_eps_0p02.dat};
			\addplot[color=purple,opacity=0.75,mark=*,mark size=1.2pt,line width=0.9pt] table[x index=1,y index=0] {figures/network/backbone_mode2_ERR_eps_0p01.dat};
			\addplot[color=cyan!70!black,opacity=0.75,mark=*,mark size=1.2pt,line width=0.9pt] table[x index=1,y index=0] {figures/network/backbone_mode2_ERR_eps_0p005.dat};
			
			\nextgroupplot[
			xlabel={$\sigma_3(0)$},
			title={Mode 3}
			]
			\addplot[color=blue,opacity=0.75,mark=*,mark size=1.2pt,line width=0.9pt] table[x index=1,y index=0] {figures/network/backbone_mode3_ERR_eps_0p2.dat};
			\addplot[color=red,opacity=0.75,mark=*,mark size=1.2pt,line width=0.9pt] table[x index=1,y index=0] {figures/network/backbone_mode3_ERR_eps_0p1.dat};
			\addplot[color=orange,opacity=0.75,mark=*,mark size=1.2pt,line width=0.9pt] table[x index=1,y index=0] {figures/network/backbone_mode3_ERR_eps_0p05.dat};
			\addplot[color=green!60!black,opacity=0.75,mark=*,mark size=1.2pt,line width=0.9pt] table[x index=1,y index=0] {figures/network/backbone_mode3_ERR_eps_0p02.dat};
			\addplot[color=purple,opacity=0.75,mark=*,mark size=1.2pt,line width=0.9pt] table[x index=1,y index=0] {figures/network/backbone_mode3_ERR_eps_0p01.dat};
			\addplot[color=cyan!70!black,opacity=0.75,mark=*,mark size=1.2pt,line width=0.9pt] table[x index=1,y index=0] {figures/network/backbone_mode3_ERR_eps_0p005.dat};
		\end{groupplot}
	\end{tikzpicture}
	\caption{Absolute differences between the nonlinear frequencies obtained from the MTS approximation and the corresponding solutions obtained by direct integration of \eqref{network_cd_recurrence}, as functions of the initial modal amplitude for the first three modes. The curves \ref{crv:err02_vs_amp}, \ref{crv:err01_vs_amp}, \ref{crv:err005_vs_amp}, \ref{crv:err002_vs_amp}, \ref{crv:err001_vs_amp}, and \ref{crv:err0005_vs_amp} correspond to $\eps=0.2,0.1,0.05,0.02,0.01$, and $0.005$, respectively. The same curve convention is used for all three modes.}
	\label{fig:backbone_error_vs_amplitude}
\end{figure}
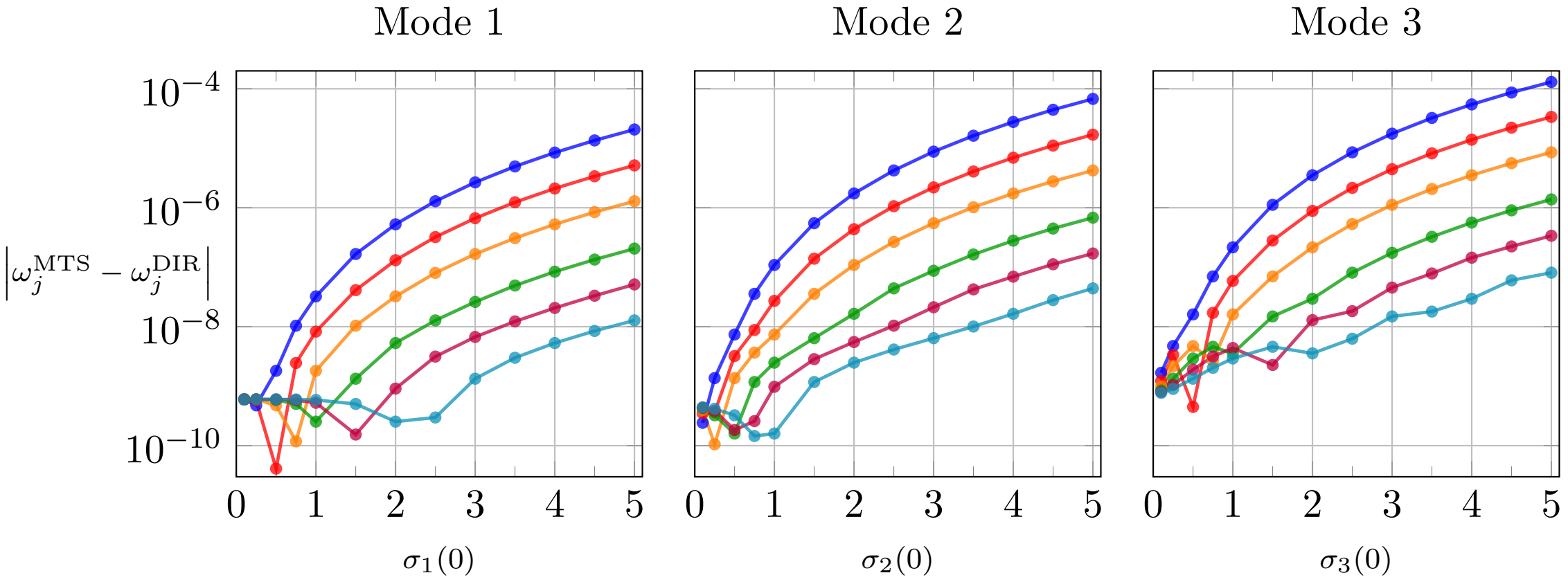

For comparison, \eqref{network_cd_recurrence} is integrated directly from the same initial data, and the direct-integration approximation $\om_m^{\mathrm{DIR}}$ of $\om_m^{\mathrm{NL}}$ is $2\pi$ divided by the mean period of $q_m$ over $0\leq t\leq100$. \Cref{fig:backbone_modes_123} compares the first three backbone curves. The nonlinear frequencies decrease as the initial amplitude increases, indicating softening, and the MTS results agree well with direct integration. \Cref{fig:backbone_error_vs_amplitude} shows $\abs{\om_m^{\mathrm{MTS}}-\om_m^{\mathrm{DIR}}}$, which remains below approximately $10^{-4}$ for the first three modes and decreases as $\eps$ decreases, as expected.

\section{Conclusion}\label{sec:conclusion}
This paper has presented an algorithmic formulation of the method of multiple time scales for large systems of weakly nonlinear differential and difference equations. The formulation applies to systems with an oscillatory linear part, including discretizations of problems whose eigenpairs are not available in closed form. The resonant interactions are identified from the eigenvalues of the linear part. The slow amplitude equations require eigenvectors only for the modes retained in the master set, which is constructed from the initial excitation, the eigenvalues and the polynomial degrees present in the nonlinearity. The procedure is developed for both continuous and discrete systems, and second-order systems are treated through their first-order form.

The proposed procedure formalizes the fast and slow solution ansatz. For the retained modes, it constructs the fast modal fundamental solution, which describes their fast oscillations. The secularity conditions determine the slow modal amplitude equations: first-order nonlinear differential equations in continuous time and explicit difference equations in discrete time. The discrete slow system is explicit even when the original scheme is implicit. Pure-resonant interactions give autonomous contributions, while detuned interactions introduce explicit slow-time dependence. The slow modal amplitude systems can then be analyzed qualitatively by studying their equilibria, stability and bifurcation properties.

The computational advantage depends on $\abs{\mathcal{M}}/d$. A small master set reduces the dimension and the number of modal interactions, although runtime savings are not measured here. When the spectrum is dense in resonances, the master set may include all modes, and the full spectral form is recovered.

For the Rayleigh oscillator, the algorithm reproduces the amplitude equations and limit-cycle amplitudes of classical continuous and discrete MTS. The slow modal amplitudes agree with the RK4 reference, and the reconstructed state describes the fast oscillations with a slowly varying envelope.

For the discretized Klein-Gordon equation, initial excitation of the first three spatial modes gives the master set corresponding to $\{1,2,3,4,5,6,8,9\}$, reducing the slow-system dimension from $98$ to $16$. The additional modes $\{4,5,6,8,9\}$ are admitted through detuned interactions. Previous studies of this problem analyzed the pure-resonant modal amplitude systems, whose interactions were obtained through algebraic calculations involving the eigenfrequencies and nonlinear terms. The present example illustrates how the algorithm identifies additional detuned interactions without deriving them individually by hand, a task that becomes increasingly cumbersome as the number of modes grows. The associated slow equations are constructed using only the retained eigenvectors.

The method is also applied to a power network on an $L$-shaped lattice (\cref{sec:app_network}), whose eigenpairs are computed numerically. The computations use the full $52$-dimensional spectral form and determine the backbone curves of the first three oscillatory modes for different values of $\eps$. These curves show softening as the initial modal amplitude increases. The MTS backbone curves agree closely with those obtained from direct integration of the discrete network equation over the range of modal amplitudes considered.

Restricting the eigenvalue computation to part of the spectrum for model reduction, computing the $\ordeps$ correction to the MTS approximation (\cref{rem:order_eps_correction}), and the systematic qualitative analysis of the slow systems are left for future work. A practical criterion for choosing $\kappa$ also remains open, for example based on the distribution of the resonance residuals and on how $\M$ and the retained amplitudes change as $\kappa$ varies.

\section*{Acknowledgments}
The authors thank Wim T. van Horssen for his careful reading of the manuscript and his helpful comments.

\section*{Author Declarations}
\subsection*{Conflict of Interest}
The authors have no conflicts to disclose.

\subsection*{Author Contributions}
\begin{itemize}
	\item \textbf{Ege Koroglu:} Conceptualization; Methodology; Software; Writing -- original draft.
	\item \textbf{Shobhit Jain:} Conceptualization; Methodology; Supervision; Writing -- review \& editing.
\end{itemize}

\section*{Data Availability}
The code that supports the findings of this study is openly available in GitHub at \url{https://github.com/egekoeroglu/computable-multiple-time-scales}, Ref.~\cite{koroglu_code_2026}.

\appendix
\section{Eigenpairs of the second-order first-order forms}\label{app:eigenpairs}

\subsection{Differential equations}\label{app:eigenpairs_ode}
\begin{proof}[Proof of \cref{prop:eigenpairs_ode}]
	By \eqref{eq:generalized_evp}, $\bG^{-1}\bK\cPhi=\cPhi\cLm$ and $\cPsi^\top\bK=\cLm\cPsi^\top\bG$, and $\cLm=-\cMp^2=-\cMm^2$. Hence
	\eqn{\bA\cR=\bmat{\cPhi\cMp&\cPhi\cMm\\-\cPhi\cLm&-\cPhi\cLm}=\bmat{\cPhi\cMp&\cPhi\cMm\\\cPhi\cMp^2&\cPhi\cMm^2}=\cR\cM.}
	Similarly, the first block row of $\cL^\top\bA$ is
	\eqn{\frac12\bmat{-\cMp^{-1}\cPsi^\top\bK&\cPsi^\top\bG}=\frac12\bmat{\cMp\cPsi^\top\bG&\cPsi^\top\bG},\nonumber}
	which is $\cMp$ times the first block row of $\cL^\top$. The second block row follows with $\cMm$. Hence $\cL^\top\bA=\cM\cL^\top$. Finally, with $\cPsi^\top\bG\cPhi=\bI$ and $\cMp^{-1}\cMm=\cMm^{-1}\cMp=-\bI$,
	\eqn{\cL^\top\cR=\frac12\bmat{\bI+\bI&\bI-\bI\\\bI-\bI&\bI+\bI}=\bI.}
\end{proof}

\subsection{Difference equations}\label{app:eigenpairs_de}
\begin{proof}[Proof of \cref{prop:eigenpairs_de}]
	\emph{Eigenvalues.} For $\bphi_j$ with $\bG^{-1}\bK\bphi_j=\lm_j\bphi_j$ and $\br=\bmat{\bphi_j^\top&\mu\bphi_j^\top}^\top$, $\bA\br=\bmat{\mu\bphi_j^\top&(-1+\mu(2-(\Dt)^2\lm_j))\bphi_j^\top}^\top$, so $\bA\br=\mu\br$ if and only if $\mu^2-(2-(\Dt)^2\lm_j)\mu+1=0$. For $0<\lm_j<4/(\Dt)^2$, the discriminant is negative, the roots $\mu_j^\pm$ are complex conjugate, $\mu_j^+\mu_j^-=1$ gives $\abs{\mu_j^\pm}=1$, and $\mu_j^\pm\neq\pm1$.
	
	\emph{Right eigenvectors.} With $\bG^{-1}\bK\cPhi=\cPhi\cLm$ and $\cM_\pm^2=(2\bI-(\Dt)^2\cLm)\cM_\pm-\bI$,
	\eqn{\bA\cR=\bmat{\cPhi\cMp&\cPhi\cMm\\\cPhi\qty(-\bI+(2\bI-(\Dt)^2\cLm)\cMp)&\cPhi\qty(-\bI+(2\bI-(\Dt)^2\cLm)\cMm)}=\cR\cM.}
	
	\emph{Left eigenvectors.} With $\cPsi^\top\bK=\cLm\cPsi^\top\bG$, $\cMp+\cMm=2\bI-(\Dt)^2\cLm$ and $\cMp\cMm=\bI$,
	\seqn{\bmat{-\cMm\cPsi^\top\bG&\cPsi^\top\bG}\bA=&\bmat{-\cPsi^\top\bG&\cMp\cPsi^\top\bG}=\cMp\bmat{-\cMm\cPsi^\top\bG&\cPsi^\top\bG},\\
		\bmat{\cMp\cPsi^\top\bG&-\cPsi^\top\bG}\bA=&\bmat{\cPsi^\top\bG&-\cMm\cPsi^\top\bG}=\cMm\bmat{\cMp\cPsi^\top\bG&-\cPsi^\top\bG}.}
	Since $\cS^{-1}$ is diagonal, $\cL^\top\bA=\cM\cL^\top$.
	
	\emph{Biorthonormality.} With $\cPsi^\top\bG\cPhi=\bI$,
	\eqn{\cL^\top\cR=\bmat{\cS^{-1}&\bO\\\bO&\cS^{-1}}\bmat{\cMp-\cMm&\cMm-\cMm\\\cMp-\cMp&\cMp-\cMm}=\bI.}
	For $\mathcal{M}=\{1,\dots,2N\}$, $\bL^\top\bR=\bI$ shows that the $2N$ eigenvectors are linearly independent, so $\bA$ is diagonalizable with $\abs{\mu_j^\pm}=1$, which is \cref{ass_A_spectrum}.
\end{proof}

\section{Slow evolution coefficient matrix for second-order states}\label{app:slow_term}

\subsection{Differential equations: derivation of \texorpdfstring{$\bB$}{B}}\label{app:slow_term_ode}
For the first-order system \eqref{second_order_first_order_ode_perturbed}, the fast and slow time scales are applied to the first component of the state,
\eqn{\bu(t)=\bu_0(t_0,t_1)+\eps\bu_1(t_0,t_1)+\ordepsq.}
Because the second component of $\bw$ is the time derivative of the first,
\eqn{\dot\bu=\dto\bu_0+\eps\qty(\dto\bu_1+\dti\bu_0)+\ordepsq,\nonumber}
and the state is expanded as
\seqn{\bw=\bmat{\bu\\\dot\bu}=&\bmat{\bu_0\\\dto\bu_0}+\eps\bmat{\bu_1\\\dto\bu_1}+\eps\bmat{\bO\\\dti\bu_0}+\ordepsq\\
	=&\ub{\bwo}_{=\ordone}+\ub{\eps\bwi}_{=\ordeps}+\ub{\bdi}_{=\ordeps}+\ordepsq,}
with the correction
\eqn{\bdi:=\bmat{\bO\\\dti\bu_0}=\bmat{\bO&\bO\\\bI&\bO}\dti\bwo.}
Substituting into \eqref{second_order_first_order_ode_perturbed} with $\frac{d}{dt}\mapsto\dto+\eps\dti$ and matching orders gives $(\dto-\bA)\bwo=\bO$ and
\eqn{(\dto-\bA)\bwi=-\dti\bwo-(\dto-\bA)\bdi+\bg\qty[\bwo].}
Since $\dto\bwo=\bA\bwo$, $(\dto-\bA)\bdi=\qty(\bmat{\bO&\bO\\\bI&\bO}\bA-\bA\bmat{\bO&\bO\\\bI&\bO})\dti\bwo$, and therefore \eqref{ode_expansion_second_order} holds with
\eqn{\bB=\bI+\bmat{\bO&\bO\\\bI&\bO}\bA-\bA\bmat{\bO&\bO\\\bI&\bO}=\bI+\bmat{\bO&\bO\\\bO&\bI}-\bmat{\bI&\bO\\\bO&\bO}=\bmat{\bO&\bO\\\bO&2\bI}=\bmat{\bO&\bO\\2\bI&\bO}\bA.}

\subsection{Difference equations: derivation of \texorpdfstring{$\bB$}{B}}\label{app:slow_term_de}
For the first-order system \eqref{second_order_first_order_de_perturbed}, the fast and slow iteration scales are applied to the first component of the state,
\eqn{\bv(n)=\bv_0(n_0,n_1)+\eps\bv_1(n_0,n_1)+\ordepsq.}
Because the second component of $\bw$ is the shift of the first, $\bv(n+1)=\En\bv(n)=\Eno\Eni\bv(n)$, and with $\Eni=\I+\Dni$,
\seqn{\bw(n)=\bmat{\bv(n)\\\En\bv(n)}=&\bmat{\bv_0(n_0,n_1)\\\bv_0(n_0+1,n_1)}+\eps\bmat{\bv_1(n_0,n_1)\\\bv_1(n_0+1,n_1)}+\bmat{\bO\\\Dni\bv_0(n_0+1,n_1)}+\ordepsq\\
	=&\ub{\bwo}_{=\ordone}+\ub{\eps\bwi}_{=\ordeps}+\ub{ \bdi}_{=\ordeps}+\ordepsq,}
with the correction
\eqn{\bdi:=\bmat{\bO\\\Dni\bv_0(n_0+1,n_1)}=\bmat{\bO&\bO\\\bO&\bI}\Dni\bwo.}
Substituting $\bw(n+1)=\Eno\Eni\bw(n)$ into \eqref{second_order_first_order_de_perturbed} and matching orders gives $(\Eno-\bA)\bwo=\bO$ and
\eqn{\eps(\Eno-\bA)\bwi=-\Eno\Dni\bwo-(\Eno-\bA)\bdi+\eps\bg\qty[\bwo].}
By \cref{lem:operators}(i) and $\Eno\bwo=\bA\bwo$, $\Eno\Dni\bwo=\bA\Dni\bwo$ and $\Eno\bdi=\bmat{\bO&\bO\\\bO&\bI}\bA\Dni\bwo$. Therefore \eqref{de_ord_eps} holds with
\eqn{\bB=\bA+\bmat{\bO&\bO\\\bO&\bI}\bA-\bA\bmat{\bO&\bO\\\bO&\bI}=\bmat{\bO&\bO\\-2\bI&2\bI-(\Dt)^2\bG^{-1}\bK}=\bmat{\bO&\bO\\\bI&\bO}\qty(\bA^2-\bI).}

\subsection{Proofs of the lemmas on the slow evolution coefficient matrix}\label{app:slow_term_lemma}
\begin{proof}[Proof of \cref{lem:slow_term_ode}]
	By \eqref{eigenpairs_ode_second_order}, $\bB\cR=\bmat{\bO&\bO\\2\bI&\bO}\bA\cR=\bmat{\bO&\bO\\2\bI&\bO}\cR\cM=\bmat{\bO&\bO\\2\cPhi\cMp&2\cPhi\cMm}$. Only the second block column of $\cL^\top$ contributes, and with $\cPsi^\top\bG\cPhi=\bI$,
	\eqn{\cL^\top\bB\cR=\bmat{\cMp^{-1}\cMp&\cMp^{-1}\cMm\\\cMm^{-1}\cMp&\cMm^{-1}\cMm}=\bmat{\bI&-\bI\\-\bI&\bI},}
	which is \eqref{slow_term_matrix_ode_second_order}. Hence
	\eqn{e^{-\cM t_0}\cL^\top\bB\cR e^{\cM t_0}=\bmat{\bI&-e^{-2\cMp t_0}\\-e^{2\cMp t_0}&\bI}.}
	The diagonal blocks are constant. The off-diagonal entries are the interactions $(j^\pm,1,j^\mp)$ with $\abs{\rho}=2\sqrt{\lm_j}>0$, independent of $\eps$. By \cref{ass:gap} they belong to $\Ns$. Hence $\cD=\Proj\qty[e^{-\cM t_0}\cL^\top\bB\cR e^{\cM t_0}]=\bI$.
\end{proof}
\begin{proof}[Proof of \cref{lem:slow_term_de}]
	By \eqref{eigenpairs_de_second_order}, $(\bA^2-\bI)\cR=\cR(\cM^2-\bI)$, so
	\eqn{\bB\cR=\bmat{\bO&\bO\\\cPhi(\cMp^2-\bI)&\cPhi(\cMm^2-\bI)}.\nonumber} Since $\cMm=\cMp^{-1}$, $\cMp^2-\bI=\cMp\cS$ and $\cMm^2-\bI=-\cMm\cS$. Only the second block column of $\cL^\top$ contributes, and with $\cPsi^\top\bG\cPhi=\bI$,
	\eqn{\cL^\top\bB\cR=\bmat{\cS^{-1}\cMp\cS&-\cS^{-1}\cMm\cS\\-\cS^{-1}\cMp\cS&\cS^{-1}\cMm\cS}=\bmat{\cMp&-\cMm\\-\cMp&\cMm},}
	which is \eqref{slow_term_matrix_de_second_order}. Hence
	\eqn{\cM^{-(n_0+1)}\cL^\top\bB\cR\cM^{n_0}=\bmat{\bI&-\cMm^{2n_0+2}\\-\cMp^{2n_0+2}&\bI}.}
	The diagonal blocks are constant. The off-diagonal entries are the interactions $(j^\pm,1,j^\mp)$ with $\rho=(\mu_j^\mp)^2$. Since $\mu_j^\pm\neq\pm1$, $\abs{1-\rho}>0$ is independent of $\eps$, and by \cref{ass:gap} they belong to $\Ns$. Hence $\cD=\Proj\qty[\cM^{-(n_0+1)}\cL^\top\bB\cR\cM^{n_0}]=\bI$.
\end{proof}
\section{Proofs}\label{app:proofs}

\subsection{Variation of constants on the master set}\label{app:proofs_voc}
\paragraph{Differential equations.} By \eqref{master_set_eigenpairs}, $\cL^\top$ applied to \eqref{ode_ord_eps} gives
	\eqn{(\dto-\cM)\cL^\top\bwi=\cL^\top\bh.\nonumber}
	Since $\cM$ is diagonal, these are $\abs{\mathcal{M}}$ decoupled scalar equations. Multiplying by $e^{-\cM t_0}$ gives $\dto\qty(e^{-\cM t_0}\cL^\top\bwi)=e^{-\cM t_0}\cL^\top\bh$, and integration over $[0,t_0]$ yields \eqref{voc_ode}.

\paragraph{Difference equations.} Multiplying \eqref{de_ord_eps} by $\cL^\top$ and using $\cL^\top\bA=\cM\cL^\top$ gives $\cL^\top\bwi(n_0+1)=\cM\cL^\top\bwi(n_0)+\cL^\top\bh(n_0)$, with $n_1$ fixed. Multiplying by $\cM^{-(n_0+1)}$,
	\eqn{\cM^{-(n_0+1)}\cL^\top\bwi(n_0+1)-\cM^{-n_0}\cL^\top\bwi(n_0)=\cM^{-(n_0+1)}\cL^\top\bh(n_0).}
	Summing over $0,\dots,n_0-1$ telescopes the left-hand side and yields \eqref{voc_de}.

\subsection{Detuned interactions in difference equations}\label{app:proofs_accumulation}
For $(k,s,\bj)\in\Ds$, $\rho=1+\eps\theta$ with $\theta=\ordone$, and
\eqn{\rho^{n_0}=e^{n_0\ln(1+\eps\theta)}=e^{\theta n_1+\ordeps}=e^{\theta n_1}+\ordeps\qquad\text{for } n_1=\eps n_0=\ordone,\nonumber}
so that the sum \eqref{accumulation_de} equals $(e^{\theta n_1}-1)/(\eps\theta)+\ordone=\ordoneeps$.

\subsection{Proof of the amplitude equations for differential equations}\label{app:proofs_theorem_ode}
\begin{proof}[Proof of \cref{thm:amplitude_ode}]
	\emph{Step 1: equivalence.} By \eqref{harmonic_expansion_ode}, every term in row $k$ of $e^{-\cM t_0}\cL^\top\bh$ carries the factor $e^{\rho t_0}$ of an interaction, which by \cref{ass:gap} lies in $\Rs$ or in $\Ns$. Since $d\cc/dt_1$ does not depend on $t_0$, by \eqref{slow_term_condition_ode},
	\eqn{\Proj\qty[-e^{-\cM t_0}\cL^\top\bB\cR e^{\cM t_0}\frac{d\cc}{dt_1}]=-\cD\frac{d\cc}{dt_1}.}
	For the nonlinear terms, $\Proj$ retains in row $k$ the terms with $(k,s,\bj)\in\Ps$, which are independent of $t_0$, and those with $(k,s,\bj)\in\Ds$, which carry the factor $e^{\theta t_1}$ (\cref{def:classes_ode}) and are therefore also independent of $t_0$. Hence $\Proj\qty[e^{-\cM t_0}\cL^\top\bh]=-\cD\,d\cc/dt_1+\cF(\cc,t_1)$, and \eqref{secularity_ode} is equivalent to \eqref{amplitude_equations_ode}.

	\emph{Step 2: components on $\mathcal{M}$.} If \eqref{amplitude_equations_ode} holds, then $e^{-\cM\tau}\cL^\top\bh=(\bI-\Proj)\qty[e^{-\cM\tau}\cL^\top\bh]$ consists of finitely many terms $e^{\rho\tau}$ with $\abs{\rho}\geq\gamma$, whose coefficients are polynomial in $\cc$ and linear in $d\cc/dt_1$, hence bounded on $0\leq t_1\leq T$. By \eqref{accumulation_ode}, each term contributes at most $2/\gamma$ times its coefficient to the integral in \eqref{voc_ode}. Hence $\cL^\top\bwi$ is bounded uniformly for $0\leq t_0\leq T/\eps$.

	\emph{Step 3: components outside $\mathcal{M}$.} By \cref{lem:outside_master_set_ode}, $(\bI-\Pm)\bwi$ is bounded uniformly in $t_0$, with coefficients $\bp_\nu$ bounded on $0\leq t_1\leq T$ by the same argument. Since $\bwi=\cR\cL^\top\bwi+(\bI-\Pm)\bwi$, $\bwi$ is bounded uniformly for $0\leq t_0\leq T/\eps$.

	\emph{Step 4: initial data.} At $t=0$, $\bw(0)=\cR\cc(0)+\eps\bwi(0,0)+\ordepsq$. With $\cc(0)=\cL^\top\bw(0)$, $\cL^\top\bwi(0,0)=\bO$ at this order, and $(\bI-\Pm)\bwi(0,0)=\eps^{-1}(\bI-\Pm)\bw(0)$, which is bounded under \cref{ass:initial_data}. Since the $t_1$-dependence of the homogeneous part is fixed only at $\ordepsq$, we choose $\bwi(0,t_1):=\bwi(0,0)$ for all $t_1$. The homogeneous part is then $e^{\bA t_0}\bwi(0,0)$, which is bounded by \cref{ass_A_spectrum} and independent of $t_1$, as required in Step 5.

	\emph{Step 5: residual.} Step 2 applies equally to $\dti\bwi$, since $\cc$ is twice continuously differentiable, so $\bwi$ and $\dti\bwi$ are bounded for $0\leq t_0\leq T/\eps$. Let $\widetilde\bw(t):=\bwo(t,\eps t)+\eps\bwi(t,\eps t)$ for the first-order system ($\bB=\bI$). For second-order systems, the correction $\bdi$ of \cref{app:slow_term_ode} is added. The representation of detuned interactions in \cref{def:classes_ode} changes the forcing only away from $t_1=\eps t_0$ and does not affect $\widetilde\bw$. By \eqref{ode_expansion}, $d\widetilde\bw/dt=\bA\widetilde\bw+\eps\bg\qty[\bwo]+\eps^2\dti\bwi+\eps\dti\bdi$, where the last term, $\eps^2(\bO,\dti^2\bu_0)$, occurs for second-order systems only, so the residual
	\eqn{\boldsymbol{q}(t):=\frac{d\widetilde\bw}{dt}-\bA\widetilde\bw-\eps\bg\qty[\widetilde\bw]=\eps\qty(\bg\qty[\bwo]-\bg\qty[\widetilde\bw])+\eps^2\dti\bwi+\eps\dti\bdi\nonumber}
	satisfies $\norm{\boldsymbol{q}(t)}\leq c_1\eps^2$ for $0\leq t\leq T/\eps$, since $\bg$ is locally Lipschitz on bounded sets.
\end{proof}
\begin{proof}[Proof of \cref{rem:validity_ode}]
	Let $\be:=\bw-\widetilde\bw$, with $\widetilde\bw$ and $\boldsymbol{q}$ from Step 5 of the proof of \cref{thm:amplitude_ode}. Then $d\be/dt=\bA\be+\eps\qty(\bg\qty[\bw]-\bg\qty[\widetilde\bw])-\boldsymbol{q}$, and by \cref{ass_A_spectrum}, $\norm{e^{\bA t}}\leq\norm{\bR}\norm{\bL^\top}=:c_2$ for all $t$. As long as $\bw$ remains in a bounded neighborhood of the bounded function $\widetilde\bw$, on which $\bg$ has a Lipschitz constant $c_3$, variation of constants gives
	\eqn{\norm{\be(t)}\leq c_2\qty(\norm{\be(0)}+c_1\eps^2t)+c_2c_3\eps\int_0^t\norm{\be(\tau)}\,d\tau.\nonumber}
	By Gronwall's inequality, $\norm{\be(t)}\leq c_2\qty(\norm{\be(0)}+c_1\eps T)e^{c_2c_3T}$ for $0\leq t\leq T/\eps$. With $\norm{\be(0)}=\ordeps$ (Step 4), $\be=\ordeps$. In particular, $\bw$ remains in the neighborhood for $\eps$ sufficiently small, which justifies the Lipschitz bound on the whole interval. Since $\widetilde\bw-\cR e^{\cM t}\cc(\eps t)=\eps\bwi$ (plus $\bdi=\ordeps$ for second-order systems), \eqref{validity_ode} follows.
\end{proof}

\subsection{Proof of the amplitude equations for difference equations}\label{app:proofs_theorem_de}
\begin{proof}[Proof of \cref{thm:amplitude_de}]
	The steps are those of the proof of \cref{thm:amplitude_ode}, with sums in place of integrals.
	
	\emph{Step 1: equivalence.} By \eqref{harmonic_expansion_de}, every term in row $k$ of $\cM^{-(n_0+1)}\cL^\top\bh$ carries the factor $\rho^{n_0}$ of an interaction, which lies in $\Rs$ or $\Ns$ by \cref{ass:gap}. Since $\Dni\cc$ does not depend on $n_0$, by \eqref{slow_term_condition_de}, $\Proj\qty[-\eps^{-1}\cM^{-(n_0+1)}\cL^\top\bB\cR\cM^{n_0}\Dni\cc]=-\eps^{-1}\cD\Dni\cc$. For the nonlinear terms, $\Proj$ retains the terms in $\Ps$, independent of $n_0$, and those in $\Ds$, which carry the factor $e^{\theta n_1}$ (\cref{def:classes_de}) and are therefore also independent of $n_0$. This representation changes the forcing by $\ordeps$, which enters the residual at $\ordepsq$ (\cref{rem:validity_de}). Hence \eqref{secularity_de} reads $-\eps^{-1}\cD\Dni\cc+\cM^{-1}\cF(\cc,n_1)=\bO$, which is \eqref{amplitude_equations_de}.
	
	\emph{Step 2: components on $\mathcal{M}$.} If \eqref{amplitude_equations_de} holds, the sum in \eqref{voc_de} contains only terms $\rho^m$ with $\abs{1-\rho}\geq\gamma$, whose coefficients are polynomial in $\cc$ and linear in $\eps^{-1}\Dni\cc$, hence bounded on $0\leq n_1\leq T$. By \eqref{accumulation_de}, each contributes at most $2/\gamma$ times its coefficient, and $\cL^\top\bwi$ is bounded uniformly for $0\leq n_0\leq T/\eps$.
	
	\emph{Step 3: components outside $\mathcal{M}$.} By \cref{lem:outside_master_set_de}, $(\bI-\Pm)\bwi$ is bounded uniformly in $n_0$.
	
	\emph{Step 4: initial data.} As in the proof of \cref{thm:amplitude_ode}, $\cc(0)=\cL^\top\bw(0)$, and $(\bI-\Pm)\bwi(0,0)=\eps^{-1}(\bI-\Pm)\bw(0)$ is bounded under \cref{ass:initial_data}.
	
	\emph{Step 5: validity.} By \eqref{amplitude_equations_de}, $\eps^{-1}\Dni\cc=\order{1}$ and $\Dni\qty(\eps^{-1}\Dni\cc)=\ordeps$. Hence $\Dni^2\bwo=\ordepsq$, and Steps 2 and 3 give $\Dni\bwi=\ordeps$ for the constructed $\bwi$. Its piecewise linear interpolation in $n_1$ is Lipschitz, so $\bwi$ is slowly varying, as required in \cref{ass:two_scale}. Validity then follows as in \cref{rem:validity_de}.
\end{proof}

\subsection{Components outside the master set}\label{app:proofs_outside}
\begin{proof}[Proof of \cref{lem:outside_master_set_ode}]
	\emph{Completion of the eigenpairs.} Since $\mathcal{M}$ satisfies \eqref{admissibility}, no $m\notin\mathcal{M}$ shares an eigenvalue with a mode in $\mathcal{M}$ (\cref{def:admissible}, $s=1$). Left and right eigenvectors of distinct eigenvalues are orthogonal, so $\bl_m^\top\br_k=0$ and $\bl_k^\top\br_m=0$ for $m\notin\mathcal{M}$, $k\in\mathcal{M}$. By \cref{ass_A_spectrum}, the eigenvectors outside $\mathcal{M}$ can be chosen biorthonormal among themselves. This gives $\bR$, $\bL$ with $\bL^\top\bR=\bI$ whose columns in $\mathcal{M}$ are those of $\cR,\cL$, and $\bI-\Pm=\sum_{m\notin\mathcal{M}}\br_m\bl_m^\top$.

	\emph{Modal equations outside $\mathcal{M}$.} Let $\bv:=(\bI-\Pm)\bwi$. Since $\Pm$ commutes with $\bA$, $(\dto-\bA)\bv=(\bI-\Pm)\bh$. For $m\notin\mathcal{M}$, $y_m:=\bl_m^\top\bv$ satisfies $\dto y_m=\mu_my_m+\sum_\nu\bl_m^\top\bp_\nu e^{\nu t_0}$, hence
	\eqn{y_m(t_0)=e^{\mu_m t_0}y_m(0)+\sum_\nu\bl_m^\top\bp_\nu\,\frac{e^{\nu t_0}-e^{\mu_m t_0}}{\nu-\mu_m}.}

	\emph{Bound.} Each $\nu$ has the form $\mu_{j_1}+\dots+\mu_{j_s}$ with $\bj\in\mathcal{M}^s$, so $\abs{\nu-\mu_m}\geq\gamma$ by \eqref{admissibility}. Since $\nu,\mu_m\in\mathrm{i}\Rn$, $\abs{e^{\nu t_0}-e^{\mu_m t_0}}\leq2$. Hence $\abs{y_m(t_0)}\leq\abs{y_m(0)}+\frac2\gamma\sum_\nu\abs{\bl_m^\top\bp_\nu}$. Collecting $\by:=(y_m)_{m\notin\mathcal{M}}$, using $\bv=\sum_{m\notin\mathcal{M}}\br_my_m$, $\norm{\by}=\norm{\bL^\top\bv}$ and $\bl_m^\top\bp_\nu=\bl_m^\top(\bI-\Pm)\bp_\nu$,
	\eqn{\norm{\bv(t_0)}\leq\norm{\bR}\norm{\by(t_0)}\leq\norm{\bR}\norm{\bL^\top}\qty(\norm{\bv(0)}+\frac2\gamma\sum_\nu\norm{(\bI-\Pm)\bp_\nu}),}
	which is \eqref{outside_bound_ode}.
\end{proof}
\begin{proof}[Proof of \cref{lem:outside_master_set_de}]
	The completion of the eigenpairs and the modal equations are as in the proof of \cref{lem:outside_master_set_ode}, with \eqref{admissibility_de} in place of \eqref{admissibility}. For $m\notin\mathcal{M}$, $y_m(n_0+1)=\mu_my_m(n_0)+\sum_\nu\bl_m^\top\bp_\nu\nu^{n_0}$, hence
	\eqn{y_m(n_0)=\mu_m^{n_0}y_m(0)+\sum_\nu\bl_m^\top\bp_\nu\,\frac{\nu^{n_0}-\mu_m^{n_0}}{\nu-\mu_m}.}
	By \eqref{admissibility_de}, $\abs{\nu-\mu_m}\geq\gamma$, and $\abs{\nu^{n_0}-\mu_m^{n_0}}\leq2$ since $\abs{\nu}=\abs{\mu_m}=1$. The bound follows as in the continuous case.
\end{proof}
\section{Worked examples in full}\label{app:examples}
This appendix collects the classical MTS derivations for the Rayleigh oscillator, the time discretization used in \cref{sec:second_order_setting,rayleigh_example_de}, and a step-by-step comparison of the classical derivation with the algorithm.

\subsection{Classical continuous derivation for the Rayleigh oscillator}\label{app:classical_continuous}
With $t_0=t$, $t_1=\eps t$, $\dt=\dto+\eps\dti$, $\dt^2=\dto^2+2\eps\dto\dti+\ordepsq$ and $u=u_0+\eps u_1+\ordepsq$, \eqref{rayleigh_ode} gives
\eqns{\ordone:&\quad \dto^2u_0+\pi^2u_0=0,\label{rayleign_oscillator_ode_ord_one_problem}\\
	\ordeps:&\quad \dto^2u_1+\pi^2u_1=-2\dto\dti u_0+\dto u_0-\tfrac{1}{3}\qty(\dto u_0)^3.\label{rayleign_oscillator_ode_ord_eps_problem}}{rayleign_oscillator_ode_leading_ord_problems}
The $\ordone$ problem has the solution $u_0=A(t_1)\cos(\pi t_0)+B(t_1)\sin(\pi t_0)$. Substituting into \eqref{rayleign_oscillator_ode_ord_eps_problem} and retaining the terms in the kernel $\operatorname{span}\{\cos(\pi t_0),\sin(\pi t_0)\}$ gives
\seqn{\dto^2u_1+\pi^2u_1=&\pi\cos(\pi t_0)\qty(-2\dti B+B-\tfrac{\pi^2B}{4}\qty(A^2+B^2))\\
	&+\pi\sin(\pi t_0)\qty(2\dti A-A+\tfrac{\pi^2A}{4}\qty(A^2+B^2))+\text{n.r.t.}}
Setting the coefficients of the kernel terms to zero and writing $A={\sigma}\cos\beta$, $B=-{\sigma}\sin\beta$, so that $u_0={\sigma}\cos(\pi t_0+\beta)$, gives
\eqn{\frac{d\sigma}{dt_1}=\frac{{\sigma}}{2}-\frac{\pi^2{\sigma}^3}{8},\qquad \frac{d\beta}{dt_1}=0,}
with the unstable equilibrium ${\sigma}=0$ and the stable limit-cycle amplitude ${\sigma}=2/\pi$, as in \cref{rayleigh_example_ode}.

\subsection{Time discretization}\label{app:discretisation}
\paragraph{Second-order systems.} Central differences centered at $t_{n+1}$ applied to \eqref{discrete_second_order_problem_1} give \eqref{general_form_secon_ord_difference_eq}. Solving for $\bv(n+2)$,
\eqn{\bv(n+2)=-\bv(n)+\qty(2\bI-(\Dt)^2\bG^{-1}\bK)\bv(n+1)+\eps(\Dt)^2\bG^{-1}\f(\bv)(n),}
so that the state \eqref{state_vector_form} satisfies $\bw(n+1)=\bmat{\bv(n+1)&\bv(n+2)}^\top=\bA\bw(n)+\eps\bg\qty[\bw(n)]$ with $\bA$ and $\bg$ of \eqref{general_form_first_ord_difference_eq}.

\paragraph{Rayleigh oscillator.} In \eqref{rayleigh_odte}, the centered velocity $(u(n+2)-u(n))/(2\Dt)$ involves $u(n+2)$, the second component of $\bw(n+1)$. Since the first row of $\bA$ in \eqref{A_example} is $\bmat{0&1}$, the first component of $\bA^2\bw(n)$ is the second component of $\bA\bw(n)$, which is $u(n+2)+\ordeps$. Hence
\eqn{\tfrac{1}{2\Dt}\bmat{0&0\\1&0}\qty(\bA^2-\bI)\bw(n)=\bmat{0\\\tfrac{u(n+2)-u(n)}{2\Dt}}+\ordeps.}
This is the form of $\bC^{[s,q]}$ in \cref{rayleigh_example_1} with $\En$ replaced by $\bA$ at leading order (\cref{sec:de_expansion}), as used in the coefficients of \cref{rayleigh_example_de}.

\subsection{Classical discrete derivation for the Rayleigh oscillator}\label{app:classical_discrete}
By \cref{lem:operators}(iii) and the estimate $\Dni^2\bwo=\ordepsq$ in \cref{ass:two_scale},
\eqn{\Dn^2=\Dno^2+2\Dni\Dno\qty(\Dno+\I)+\ordepsq.\label{second_difference}}

Substituting $u(n)=u_0(n_0,n_1)+\eps u_1(n_0,n_1)$ into \eqref{rayleigh_odte}, written with $u(n+2)-2u(n+1)+u(n)=\Dn^2u(n)$, $u(n+1)=(\Dn+\I)u(n)$ and $u(n+2)-u(n)=(\Dn^2+2\Dn)u(n)$, and using \eqref{second_difference}, gives
\eqns{\ordone:&\quad \Dno^2u_0+\pi^2(\Dt)^2\qty(\Dno+\I)u_0=0,\label{rayleign_oscillator_odte_ord_one_problem}\\
	\begin{split}
		\ordeps:&\quad \eps\qty(\Dno^2u_1+\pi^2(\Dt)^2\qty(\Dno+\I)u_1)=-\Dni\qty(\Dno^2+2\Dno)u_0\\
		&\quad+\eps(\Dt)^2\qty(\tfrac{\qty(\Dno^2+2\Dno)u_0}{2\Dt}-\tfrac{1}{3}\qty(\tfrac{\qty(\Dno^2+2\Dno)u_0}{2\Dt})^3).
		\label{rayleign_oscillator_odte_ord_eps_problem}
\end{split}}{rayleign_oscillator_odte_leading_ord_problems}
The leading-order solution is $u_0=A(n_1)\cos(\wom\Dt n_0)+B(n_1)\sin(\wom\Dt n_0)$, with $\cos(\wom\Dt)=1-\pi^2(\Dt)^2/2$. To identify the resonant terms, we write
\eqn{\qty(\Dno^2+2\Dno)u_0=F(n_1)\cos(\wom\Dt n_0)+G(n_1)\sin(\wom\Dt n_0),}
\seqn{F:=&A\cos(2\wom\Dt)+B\sin(2\wom\Dt)-A,\\
	G:=&B\cos(2\wom\Dt)-A\sin(2\wom\Dt)-B,}
that is, $F+\mathrm{i}G=\qty(e^{-2\mathrm{i}\wom\Dt}-1)(A+\mathrm{i}B)$. Eliminating the resonant terms gives \cite[Eqs.~(133)-(137)]{korogluMultipleScalesPerturbation2026}
\eqn{\Dni\qty(F+\mathrm{i}G)=\eps\qty(\frac{\Dt}{2}-\frac{F^2+G^2}{32\Dt})\qty(F+\mathrm{i}G).}
With $A={\sigma}\cos\beta$, $B=-{\sigma}\sin\beta$, so that $u_0={\sigma}\cos(\wom\Dt n_0+\beta)$, $F+\mathrm{i}G$ is a fixed complex multiple of ${\sigma}e^{-\mathrm{i}\beta}$ and $F^2+G^2=4\sin^2(\wom\Dt)\,{\sigma}^2$. The factor on the right-hand side is real, so the phase is constant and
\eqn{\Dni {\sigma}=\eps\qty(\frac{\Dt}{2}{\sigma}-\frac{\sin^2(\wom\Dt)}{8\Dt}{\sigma}^3),\qquad \Dni\beta=0,}
which is the amplitude equation of \cref{rayleigh_example_de}. Its stable amplitude ${\sigma}=2\Dt/\sin(\wom\Dt)$ tends to $2/\pi$ as $\Dt\downarrow0$.

\subsection{Comparison of the classical derivation with the algorithm}\label{app:comparison}
The two derivations of the discrete Rayleigh amplitude equation identify the same resonances. The correspondence is as follows.
\begin{enumerate}
	\item \emph{Leading order.} In complex form, $u_0=c_1\mu_1^{n_0}+c_2\mu_2^{n_0}$ with $\mu_{1,2}=e^{\pm\mathrm{i}\wom\Dt}$, which is the first row of \eqref{de_leading_order} with $\cR$ of \eqref{eigenpairs_de_second_order} ($\cPhi=1$). The kernel of the $\ordone$ operator in \eqref{rayleign_oscillator_odte_ord_one_problem} is $\operatorname{span}\{\mu_1^{n_0},\mu_2^{n_0}\}$.
	\item \emph{Velocity factor.} $\qty(\Dno^2+2\Dno)u_0=(\mu_1^2-1)c_1\mu_1^{n_0}+(\mu_2^2-1)c_2\mu_2^{n_0}$. The factors $(\mu_j^2-1)/(2\Dt)$ are the entries of $\bC^{[1,1]}\br_j$ in \cref{rayleigh_example_de}.
	\item \emph{Linear terms.} The linear Rayleigh term in \eqref{rayleign_oscillator_odte_ord_eps_problem} contains only terms with the fast dependence $\mu_1^{n_0}$ and $\mu_2^{n_0}$ of the leading-order modal solutions. In the algorithm these are the interactions $(1,1,1),(2,1,2)\in\Ps$, with $\rho=\mu_j/\mu_k=1$ (\cref{def:classes_de}).
	\item \emph{Cubic terms.} Expanding the cube,
	\seqn{\qty(\qty(\Dno^2+2\Dno)u_0)^3=&(\mu_1^2-1)^3c_1^3\mu_1^{3n_0}+3(\mu_1^2-1)^2(\mu_2^2-1)c_1^2c_2\mu_1^{2n_0}\mu_2^{n_0}\\
		&+3(\mu_1^2-1)(\mu_2^2-1)^2c_1c_2^2\mu_1^{n_0}\mu_2^{2n_0}+(\mu_2^2-1)^3c_2^3\mu_2^{3n_0}.}
	Since $\mu_1\mu_2=1$, the mixed terms have the same fast-iteration dependence as the leading-order modal solutions, $\mu_1^{n_0}$ and $\mu_2^{n_0}$. They correspond to the interactions $(1,3,\bj)$ with $\bj$ a permutation of $(1,1,2)$ and $(2,3,\bj)$ with $\bj$ a permutation of $(1,2,2)$, and the factor $3$ is the number of permutations (\cref{rem:symmetry}). The cubic terms $\mu_1^{3n_0}$ and $\mu_2^{3n_0}$ have $\rho\in\{\mu_1^{\pm2},\mu_1^{\pm4}\}$ and are nonresonant under the conditions $\mu_1^2\neq1$, $\mu_1^4\neq1$ of \cref{rayleigh_example_de}.
	\item \emph{Slow evolution term.} $-\Dni\qty(\Dno^2+2\Dno)u_0$ has the same fast-iteration dependence and is canceled together with the resonant terms. In the algorithm this is the resonant projection of the slow term, $\cD=\bI$ (\cref{lem:slow_term_de}).
\end{enumerate}
Classical identification of resonant terms and the resonant projection therefore select the same linear and cubic interactions.

\bibliographystyle{plain}
\bibliography{references_updated_2,github}

\begin{thebibliography}{10}

\bibitem{binatariMultipleTimescalesPerturbation2024}
N.~Binatari, W.~T. Van~Horssen, P.~Verstraten, F.~{Adi-Kusumo}, and L.~Aryati.
\newblock On the multiple time-scales perturbation method for
  differential-delay equations.
\newblock {\em Nonlinear Dynamics}, 112(10):8431--8451, 2024.

\bibitem{boertjensAsymptoticTheoryWeakly2000}
G.~J. Boertjens and W.~T. Van~Horssen.
\newblock An {{Asymptotic Theory}} for a {{Weakly Nonlinear Beam Equation}}
  with a {{Quadratic Perturbation}}.
\newblock {\em SIAM Journal on Applied Mathematics}, 60(2):602--632, January
  2000.

\bibitem{cohenModulatedFourierExpansions2003}
David Cohen, Ernst Hairer, and Christian Lubich.
\newblock Modulated {{Fourier Expansions}} of {{Highly Oscillatory Differential
  Equations}}.
\newblock {\em Foundations of Computational Mathematics}, 3(4):327--345,
  October 2003.

\bibitem{hairerModulatedFourierExpansions2012a}
E.~Hairer and {\relax Ch}.~Lubich.
\newblock Modulated {{Fourier Expansions}} for {{Continuous}} and {{Discrete
  Oscillatory Systems}}.
\newblock In Felipe Cucker, Teresa Krick, Allan Pinkus, and Agnes Szanto,
  editors, {\em Foundations of {{Computational Mathematics}}, {{Budapest}}
  2011}, pages 113--128. Cambridge University Press, 1 edition, November 2012.

\bibitem{holmesIntroductionPerturbationMethods2013}
Mark~H. Holmes.
\newblock {\em Introduction to {{Perturbation Methods}}}, volume~20 of {\em
  Texts in {{Applied Mathematics}}}.
\newblock Springer New York, New York, NY, 2013.

\bibitem{hoppensteadtMultitimeMethodsSystems1977}
Frank~C. Hoppensteadt and Willard~L. Miranker.
\newblock Multitime {{Methods}} for {{Systems}} of {{Difference Equations}}.
\newblock {\em Studies in Applied Mathematics}, 56(3):273--289, 1977.

\bibitem{hustonKrylovBogoljubovMethod1970}
Ronald~L. Huston.
\newblock Krylov--{{Bogoljubov Method}} for {{Difference Equations}}.
\newblock {\em SIAM Journal on Applied Mathematics}, 19(2):334--339, 1970.

\bibitem{hyattMultipleScalesAnalysis2025}
Benjamin~A. Hyatt, Daniel Lecoanet, Evan~H. Anders, and Keaton~J. Burns.
\newblock Multiple scales analysis of a nonlinear timestepping instability in
  simulations of solitons.
\newblock {\em Journal of Computational Physics}, 531:113923, June 2025.

\bibitem{jainHowComputeInvariant2022}
Shobhit Jain and George Haller.
\newblock How to compute invariant manifolds and their reduced dynamics in
  high-dimensional finite element models.
\newblock {\em Nonlinear Dynamics}, 107(2):1417--1450, January 2022.

\bibitem{jainComputingParameterdependentInvariant2026}
Shobhit Jain and Mingwu Li.
\newblock Computing parameter-dependent invariant manifolds for data-free
  nonlinear model reduction.
\newblock {\em Nonlinear Dynamics}, 114(15):1012, August 2026.

\bibitem{kellerAsymptoticSolutionsInitial1970}
Joseph~B. Keller and Stanley Kogelman.
\newblock Asymptotic {{Solutions}} of {{Initial Value Problems}} for
  {{Nonlinear Partial Differential Equations}}.
\newblock {\em SIAM Journal on Applied Mathematics}, 18(4):748--758, 1970.

\bibitem{kevorkianMultipleScaleSingular1996}
J.~Kevorkian and J.~D. Cole.
\newblock {\em Multiple {{Scale}} and {{Singular Perturbation Methods}}},
  volume 114 of {\em Applied {{Mathematical Sciences}}}.
\newblock Springer New York, New York, NY, 1996.

\bibitem{koroglu_code_2026}
Ege Koroglu.
\newblock computable-multiple-time-scales: {MATLAB} codes for the numerical
  examples.
\newblock \url{https://github.com/egekoeroglu/computable-multiple-time-scales},
  2026.

\bibitem{korogluInternalResonancesPipes2025a}
Ege K{\"o}ro{\u g}lu and Wim~T. Van~Horssen.
\newblock On internal resonances in pipes conveying pulsating fluid for beam,
  stretched-beam, and string models.
\newblock {\em Nonlinear Dynamics}, 113(22):30731--30768, November 2025.

\bibitem{korogluMultipleScalesPerturbation2026}
Ege Koroglu and Wim~T. {van Horssen}.
\newblock On a multiple scales perturbation method for partial difference
  equations.
\newblock {\em Nonlinear Dynamics}, 114(8):569, April 2026.

\bibitem{kosevichSelflocalizationVibrationsOnedimensional1975}
A.~M. Kosevich and A.~S. Kovalev.
\newblock Self-localization of vibrations in a one-dimensional anharmonic
  chain.
\newblock {\em Soviet Journal of Experimental and Theoretical Physics}, 40:891,
  1975.

\bibitem{kosevichCrystalLatticePhonons2005}
Arnold~M. Kosevich.
\newblock {\em The {{Crystal Lattice}}: {{Phonons}}, {{Solitons}},
  {{Dislocations}}, {{Superlattices}}}.
\newblock Wiley, 1 edition, 2005.

\bibitem{kryloffIntroductionNonLinearMechanics1943}
Nikolai~Mitrofanovich Kryloff and Nikolai~Nikolaevich Bogoliuboff.
\newblock {\em Introduction to {{Non-Linear Mechanics}}}.
\newblock Princeton University Press, 1943.

\bibitem{leonMultiscaleAnalysisDiscrete1999}
J~Leon and M~Manna.
\newblock Multiscale analysis of discrete nonlinear evolution equations.
\newblock {\em Journal of Physics A: Mathematical and General},
  32(15):2845--2869, April 1999.

\bibitem{leviMultiplescaleAnalysisDiscrete2005}
D~Levi.
\newblock Multiple-scale analysis of discrete nonlinear partial difference
  equations: The reduction of the lattice potential {{KdV}}.
\newblock {\em Journal of Physics A: Mathematical and General},
  38(35):7677--7689, September 2005.

\bibitem{leviMultiscaleAnalysisDiscrete2005}
Decio Levi and Rafael~Hernandez Heredero.
\newblock Multiscale {{Analysis}} of {{Discrete Nonlinear Evolution
  Equations}}: {{The Reduction}} of the {{dNLS}}:.
\newblock {\em Journal of Nonlinear Mathematical Physics}, 12(Supplement
  1):440, 2005.

\bibitem{liNonlinearAnalysisForced2022}
Mingwu Li, Shobhit Jain, and George Haller.
\newblock Nonlinear analysis of forced mechanical systemswith internal
  resonance using spectral submanifolds, {{Part I}}: {{Periodic}} response and
  forced response curve.
\newblock {\em Nonlinear Dynamics}, 110(2):1005--1043, October 2022.

\bibitem{nayfehPerturbationMethods2000}
Ali~Hasan Nayfeh.
\newblock {\em Perturbation {{Methods}}}.
\newblock Wiley, 1 edition, 2000.

\bibitem{sandersAveragingMethodsNonlinear2007}
Jan~A. Sanders, Ferdinand Verhulst, and James Murdock.
\newblock {\em Averaging {{Methods}} in {{Nonlinear Dynamical Systems}}},
  volume~59 of {\em Applied {{Mathematical Sciences}}}.
\newblock Springer New York, New York, NY, 2007.

\bibitem{subramanianNonlinearDiscreteTime1979}
R.~Subramanian and A.~Krishnan.
\newblock Non-linear discrete time systems analysis by multiple time
  perturbation techniques.
\newblock {\em Journal of Sound and Vibration}, 63(3):325--335, 1979.

\bibitem{torngSecondorderNonlinearDifference1960}
H.C. Torng.
\newblock Second-order non-linear difference equations containing small
  parameters.
\newblock {\em Journal of the Franklin Institute}, 269(2):97--104, 1960.

\bibitem{vanhorssenMultipleScalesPerturbation2009}
W.~T. Van~Horssen and M.~C. Ter~Brake.
\newblock On the multiple scales perturbation method for difference equations.
\newblock {\em Nonlinear Dynamics}, 55(4):401--418, 2009.

\bibitem{verhulstMethodsApplicationsSingular2005}
Ferdinand Verhulst.
\newblock {\em Methods and {{Applications}} of {{Singular Perturbations}}},
  volume~50 of {\em Texts in {{Applied Mathematics}}}.
\newblock Springer New York, New York, NY, 2005.

\end{thebibliography}

\end{document}